\documentclass[12pt,reqno,a4paper]{amsart}

\usepackage{amsfonts,amsmath,amssymb,amsthm}
\usepackage{mathtools}
\usepackage{xcolor}

\usepackage{a4wide}
\allowdisplaybreaks[4]
\usepackage{enumitem}
\usepackage{ytableau}
\usepackage{tikz}
\usetikzlibrary{arrows.meta,decorations.pathreplacing}

\usepackage[english]{babel}
\usepackage[backref=page]{hyperref}
\hypersetup{
  colorlinks=true,
  linkcolor=blue,
  citecolor=magenta,
  urlcolor=cyan,
  pdftitle={Shiftification, vertex operators, and spin charge for spin Hall--Littlewood functions},
  pdfauthor={Naihuan Jing and Ning Liu},
  pdfkeywords={spin Kostka polynomials, spin Hall--Littlewood functions, vertex operators, shiftification, spin charge, shifted tableaux, mixed insertion, spin Macdonald polynomials, odd Green polynomials}
}

\theoremstyle{plain}
\newtheorem{theorem}{Theorem}[section]
\newtheorem{mainthm}{Theorem}
\newtheorem{maincor}[mainthm]{Corollary}
\newtheorem{definition}[theorem]{Definition}
\newtheorem{proposition}[theorem]{Proposition}
\newtheorem{corollary}[theorem]{Corollary}
\newtheorem{example}[theorem]{Example}
\newtheorem{lemma}[theorem]{Lemma}
\newtheorem{observation}[theorem]{Observation}
\newtheorem{remark}[theorem]{Remark}

\numberwithin{equation}{section}

\newcommand{\Par}{\mathcal{P}}
\newcommand{\SP}{\mathcal S}
\newcommand{\OP}{\mathcal O}
\newcommand{\SYT}{\mathrm{SYT}}
\newcommand{\SSYT}{\mathrm{SSYT}}
\newcommand{\ShTab}{\mathrm{ShTab}}
\newcommand{\ShSYT}{\mathrm{ShSYT}}

\newcommand{\qbinomial}[2]{\genfrac{[}{]}{0pt}{}{#1}{#2}}
\DeclareMathOperator{\charge}{ch}
\DeclareMathOperator{\spincharge}{sch}
\DeclareMathOperator{\RSK}{RSK}
\DeclareMathOperator{\MI}{MI}
\newcommand{\sh}{\mathsf{sh}}
\newcommand{\Frobch}{\mathop{\mathbf{ch}}\nolimits}
\newcommand{\SpinFrobch}{\mathop{\mathbf{ch}^{-}}\nolimits}

\title[Shiftification, vertex operators, and spin charge]
{Shiftification, vertex operators, and spin charge for spin Hall--Littlewood functions}
\author{Naihuan Jing}
\address{Department of Mathematics, North Carolina State University, Raleigh, NC 27695, USA}
\email{jing@ncsu.edu}
\author{Ning Liu}
\address{School of Mathematics, Hefei University of Technology, Hefei, Anhui 230009, China}
\email{mathliu123@outlook.com}



\begin{document}

\begin{abstract}
We study the spin Hall--Littlewood functions \(Q^-_\lambda(X;t)\) and the spin
Kostka polynomials \(K^-_{\xi\mu}(t)\) introduced by Wan--Wang.  Our starting
point is Wan--Wang's identity
\(Q^-_\mu(X;t)=\mathsf{sh}(Q'_\mu(X;t))\), where \(\mathsf{sh}\) kills even
power sums and doubles odd power sums.  Following Stanley, we call \(\mathsf{sh}\) the shiftification map.  We apply this
identity to three standard realizations of transformed Hall--Littlewood functions.
\textup{(i)} On the operator side, the vertex operator realization of Hall--Littlewood functions gives that of the spin version \(Q^-_\lambda(X;t)\), together with normal-ordered and raising-operator
formulas; this yields an inverse Pieri rule, a triangular iteration for spin
Kostka polynomials, and a Gelfand--Tsetlin expansion.  \textup{(ii)} On the Schur-expansion
side, \(\mathsf{sh}\) gives a graded Schur-to-\(Q\) transformation.  Applying this
transformation to the Lascoux--Sch\"utzenberger charge formula and using
Haiman's mixed insertion together with Serrano's shifted-plactic comparison,
we formulate a spin charge statistic on
\(Q\)-marked shifted tableaux whose generating function is the spin Kostka
polynomial \(K^-_{\xi\mu}(t)\).
Further consequences include a direct double-reading formula for the spin charge, a reciprocity criterion with an
explicit counterexample, and two-parameter spin Kostka models obtained from
Schur-positive Macdonald cases when \(\mu_2\le2\).  \textup{(iii)} On the power-sum side, \(\mathsf{sh}\) realizes the Green polynomials indexed by odd partitions, which we call odd Green polynomials, as normalized graded spin class values of the induced \(\mathcal H_n\)-module
\(C_n\otimes H^\bullet(\mathcal B_\mu)\). We also provide some  corresponding
combinatorial and recursive formulas for the odd Green polynomials. In particular, these results
settle three questions of Wan--Wang (2013) concerning vertex operators, spin charge,
and reciprocal symmetry.
\end{abstract}

\maketitle

\setcounter{tocdepth}{1}
\tableofcontents

\section{Introduction}
\label{sec:introduction}

\subsection{Background}

Hall–Littlewood functions occupy a central position in algebraic combinatorics and representation theory. They provide a rich interpolation between Schur functions and monomial symmetric functions, arise naturally as spherical functions of the general linear group over a local field, and play a fundamental role in the theory of Green polynomials. Moreover, the transition coefficients between Hall–Littlewood and Schur functions are given by the Kostka–Foulkes polynomials, further highlighting their significance and their deep connections across these areas.
Let \(s_\lambda(X)\) and \(P_\mu(X;t)\) denote the Schur and
Hall--Littlewood functions, respectively.  The Kostka--Foulkes polynomials are
the transition coefficients determined by
\begin{equation}\label{eq:intro-kostka-foulkes-definition}
        s_\lambda(X)
        =
        \sum_{\mu\vdash |\lambda|}K_{\lambda\mu}(t)P_\mu(X;t).
\end{equation}
At \(t=1\), \(K_{\lambda\mu}(t)\) specializes to the classical Kostka number
introduced by Kostka \cite{Kos82}; it counts semistandard Young tableaux of
shape \(\lambda\) and content \(\mu\), and also gives the weight multiplicity of
weight \(\mu\) in the irreducible polynomial \(GL_N\)-module of highest weight
\(\lambda\), for \(N\) large enough.  This one-parameter analogue is related to Lusztig's
\(q\)-analogue of weight multiplicity, Springer fibers, and graded
\(\mathfrak S_n\)-modules \cite{Lus83,Bry89,GP92}.  In the Springer picture,
Kostka--Foulkes polynomials and Green polynomials record two complementary
pieces of the same graded representation: the former give graded multiplicities
of irreducible \(\mathfrak S_n\)-modules, while the latter give the corresponding graded
character values on conjugacy classes.  Equivalently, the Green polynomials are
the Frobenius-normalized power-sum coefficients of transformed
Hall--Littlewood functions; see also
the vertex operator approach in \cite{JL22Green}.  The charge formula of Lascoux and
Sch\"utzenberger \cite{LS78,Mac95} gives a positive tableau model for
\(K_{\lambda\mu}(t)\) (see also \cite{But94}), while the vertex operator realization given by Jing \cite{J91} provides a Rodrigues-type formula for the Hall--Littlewood \(Q\)-functions.  These two
viewpoints, one operator theoretic and one combinatorial, are closely
intertwined.

The specialization of the Hall-Littlewood function at $t=-1$ is the Schur
\(Q\)-functions introduced by Schur \cite{Sch11} in his pioneering work on projective characters of the symmetric group $\mathfrak S_n$.
Let \(\Gamma\) be the subring generated by the odd power sums $p_1, p_3, \cdots$.  The Schur
\(Q\)-functions \(Q_\xi\), indexed by strict partitions $\xi\in \SP$, form a distinguished
basis of \(\Gamma\), and enjoy many favorable features as the ordinary Schur functions. For instance they are the combinatorial generating functions of
shifted tableaux 
\cite{Mac95,Ste89}. Wan and Wang introduced the {\it spin Kostka polynomials} $K^-_{\xi\mu}(t)$ by
\begin{equation}\label{eq:intro-spin-kostka-definition}
        Q_\xi(X)=\sum_{\mu}K^-_{\xi\mu}(t)P_\mu(X;t),
        \qquad \xi\in\SP,
\end{equation}
and then defined the {\it spin Hall--Littlewood functions} $Q^-_\mu(X;t)$ by
\begin{equation}\label{eq:intro-spin-HL-definition}
        Q^-_\mu(X;t)=
        \sum_{\xi\in\SP}2^{-\ell(\xi)}
        K^-_{\xi\mu}(t)Q_\xi(X).
\end{equation}
They established several structural properties of these polynomials and
functions, including their interpretation in the representation theory of the
queer Lie superalgebra, the spin symmetric groups, and the Hecke--Clifford algebras
\cite{WW13,WW13b}.  We write
\(\mathcal H_n=C_n\rtimes\mathbb C\mathfrak S_n\) for the Hecke--Clifford
(Sergeev) algebra, where \(C_n\) is the Clifford algebra.  Tudose and Zabrocki
had earlier introduced a different
Hall--Littlewood-type family in \(\Gamma\), together with raising-operator and
vertex-operator formulas and the associated \(Q\)-Kostka polynomials
\cite{TZ03}.  As Wan and Wang noted \cite[Section~4]{WW13}, that family does
not coincide with \(Q^-_\mu(X;t)\).  Wan and Wang also asked for
three further explanations: a spin charge formula for \(K^-_{\xi\mu}(t)\)
\cite[Question~4.7]{WW13}, a
vertex operator formulation of \(Q^-_\mu(X;t)\) \cite[Question~4.9]{WW13},
and a possible reciprocal symmetry for \(K^-_{\xi\mu}(t)\)
\cite[Question~4.10]{WW13}.

\subsection{Goals and method}

The paper is motivated by these aforementioned questions.  We start from
Wan--Wang's identity \cite[Theorem~4.4(1)]{WW13}
\[
        Q^-_\mu(X;t)=\sh\bigl(Q'_\mu(X;t)\bigr).
\]
We apply it in three classical realizations of transformed
Hall--Littlewood functions:
\[
\left.
\begin{array}{c}
\text{vertex-operator realization}\\[1.5mm]
\text{Schur expansion}\\[1.5mm]
\text{power-sum expansion}
\end{array}
\right\}
\quad\xRightarrow{\hspace{1.2em}\sh\hspace{1.2em}}\quad
\left\{
\begin{array}{c}
\text{spin vertex operators}\\[1.5mm]
\text{shiftification and spin charge}\\[1.5mm]
\text{odd Green polynomials}
\end{array}
\right.
\]

On the vertex-operator side, the construction applies the plethystic shift
\(X\mapsto X/(1-t)\) to the Jing operator for Hall--Littlewood functions and
projects the result to the spin ring by the homomorphism
\begin{equation}\label{eq:intro-spin-homomorphism}
        \sh(p_r)=
        \begin{cases}
        2p_r, & r \text{ odd},\\
        0, & r \text{ even}.
        \end{cases}
\end{equation}
After normal ordering, the formula becomes an explicit coefficient formula in
the one-row Schur \(Q\)-generating series
\begin{equation}\label{eq:intro-q-generating-series}
        q(z)=
        \exp\left(
        2\sum_{\substack{r\ge1\\ r\ {\rm odd}}}\frac{p_rz^r}{r}
        \right).
\end{equation}
The same operator formula also gives an inverse Pieri rule for
\(Q^-_\mu(X;t)\).  Pairing this rule with Schur \(Q\)-functions then yields a new
iteration for spin Kostka polynomials.

On the Schur-expansion side, the same homomorphism has a direct combinatorial
meaning.  Following Stanley \cite{Sta24}, we call \(\sh\) the
\emph{shiftification map}.  If a homogeneous
symmetric function has a Schur expansion
\[
        F(X;\mathbf u)=
        \sum_{\lambda\vdash n}f_\lambda(\mathbf u)s_\lambda(X),
\]
then \(\sh(F)\) has a Schur \(Q\)-expansion
\[
        \sh(F)=
        \sum_{\xi\in\SP_n}
        \left(
        \sum_{\lambda\vdash n}g_{\xi\lambda}f_\lambda(\mathbf u)
        \right)Q_\xi(X),
\]
where \(g_{\xi\lambda}\) counts ordinary standard tableaux of shape \(\lambda\)
whose shifted rectification is a fixed standard shifted tableau of shape
\(\xi\).  Thus \(\sh\) preserves the grading parameters and redistributes Schur
shapes according to shifted rectification.

Applying this transfer to the ordinary Lascoux--Sch\"utzenberger charge formula
gives triples consisting of an ordinary
semistandard tableau, a shifted rectification datum, and a diagonal marking.
Mixed insertion identifies these triples with \(Q\)-marked shifted tableaux.
More explicitly, let \(\ShTab^Q(\xi,\mu)\) denote the set of
\(Q\)-marked shifted tableaux of shape \(\xi\) and weight \(\mu\), namely marked
shifted tableaux in which diagonal entries are also allowed to be primed.  For
\(A\in\ShTab^Q(\xi,\mu)\) the resulting statistic can be computed by the
following procedure:
\[
\begin{tikzpicture}[baseline=(current bounding box.center),>=Stealth]
        \node[font=\large] (A) at (-1,0) {$A$};
        \node[font=\large] (Af) at (4,0) {$A^\flat$};
        \node[font=\large] (w) at (9.5,0) {$w_A$};
        \node[font=\large] (T) at (11.5,0) {$T_A$};
        \node[font=\large] (sch) at (13.5,0) {$\spincharge(A)$};
        \draw[->] (A) -- node[above,font=\small] {unprime diagonal entries} (Af);
        \draw[->] (Af) -- node[above,font=\small] {mixed-insertion preimage} (w);
        \draw[->] (w) -- node[above,font=\small] {\(\RSK\)} (T);
        \draw[->] (T) -- node[above,font=\small] {\(\charge\)} (sch);
\end{tikzpicture}
\]
Here \(A^\flat\) is obtained by removing the diagonal markings, \(w_A\) is any
word with \(P_{\mathrm{mix}}(w_A)=A^\flat\), and
\(T_A=P_{\mathrm{RSK}}(w_A)\).  Serrano's shifted plactic theory shows that
\(T_A\), and hence \(\charge(T_A)\), is independent of the choice of \(w_A\).
Using Haiman's symmetric-tableau construction \cite{Hai89}, we prove the following direct
description: the ordinary charge of the unprimed row-reading word of the
associated \(2|\xi|\)-cell doubled tableau equals \(\spincharge(A)\).  This
double-reading formula is developed in
Subsection~\ref{subsec:computation-spin-charge}.
The diagonal markings that distinguish \(Q\)-marked shifted tableaux from
ordinary mixed-insertion tableaux do not affect the statistic; they account for
the Schur \(P/Q\)-normalization factor \(Q_\xi=2^{\ell(\xi)}P_\xi\).  This
gives a spin analogue of the Lascoux--Sch\"utzenberger charge formula.  The
reciprocity question is then equivalent to symmetry of the spin charge
distribution.

On the power-sum side, applying \(\sh\) to the expansion of \(Q'_\mu(X;t)\)
kills every term indexed by a partition having an even part.  The surviving
Frobenius-normalized coefficients are the odd Green polynomials, and they are
normalized graded spin class values of the induced \(\mathcal H_n\)-modules
\(C_n\otimes H^\bullet(\mathcal B_\mu)\).

\subsection{Main results}

We now state the principal results and the main consequences, first
for operators, then for Schur expansions, and finally for power sums.

\subsubsection{The operator side}

The first result answers
\cite[Question~4.9]{WW13}.

Set
\begin{equation}\label{eq:intro-shifted-jing-operator}
        \widetilde H(z)=
        \exp\left(\sum_{r\ge1}\frac{p_rz^r}{r}\right)
        \exp\left(-\sum_{r\ge1}(1-t^r)
        \frac{\partial}{\partial p_r}z^{-r}\right)
        =
        \sum_{m\in\mathbb Z}\widetilde H_mz^m.
\end{equation}
For the raising-operator form, write \(q_r=Q_{(r)}(X)\) for the one-row Schur
\(Q\)-function, set \(q_\lambda=q_{\lambda_1}\cdots q_{\lambda_\ell}\), with
\(q_r=0\) for \(r<0\), and let \(R_{ij}q_\alpha=q_{\alpha+e_i-e_j}\), where
\(e_i\) is the \(i\)th standard basis vector.

\begin{mainthm}[Vertex operator formula]
\label{thm:intro-vertex-operator}
For every partition \(\lambda=(\lambda_1,\ldots,\lambda_\ell)\),
\begin{equation}\label{eq:intro-vertex-operator-formula}
        Q^-_{\lambda}(X;t)
        =
        \sh\circ\widetilde H_{\lambda_1}\circ
        \widetilde H_{\lambda_2}\circ\cdots\circ
        \widetilde H_{\lambda_\ell}\cdot 1.
\end{equation}
Here \(1\) denotes the vacuum vector.
Moreover in terms of raising operators,
\begin{equation}\label{eq:intro-raising-operator-formula}
        Q^-_{\lambda}(X;t)
        =
        \prod_{1\le i<j\le\ell}
        \frac{1-R_{ij}}{1-tR_{ij}}\,q_\lambda.
\end{equation}
\end{mainthm}

The raising-operator form in Theorem~\ref{thm:intro-vertex-operator} makes the
Schur \(Q\)-side explicit.  We will also record the
normal-ordered coefficient formula and prove the
nonexistence of fixed row-creation operators on \(\Gamma\) that produce all
\(Q^-_\lambda(X;t)\).

The next result gives a triangular iteration for the spin Kostka polynomials.
Unlike the earlier vertex-operator recurrence \cite{JL23}, it separates the
\(\mu\)- and \(\xi\)-data and contains no auxiliary straightening
coefficients.  For
partitions
\(\nu\subseteq\lambda\), put
\[
        \mathcal C_{\lambda/\nu}(t):=Q_{\lambda/\nu}[-1;t].
\]
The coefficient \(\mathcal C_{\lambda/\nu}(t)\) admits the compact product
formula \eqref{eq:compact-HL-skew-minus-one} in terms of the columns of
\(\lambda/\nu\).

\begin{mainthm}[Iteration for spin Kostka polynomials]
\label{thm:intro-iteration}
Let \(\mu\ne\emptyset\) be a partition and let \(\xi\in\SP\) satisfy
\(|\xi|=|\mu|\).  Then
\begin{equation}\label{eq:intro-spin-kostka-iteration}
        K^-_{\xi\mu}(t)
        =
        \sum_{\nu\subseteq\mu^{[1]}}
        \mathcal C_{\mu^{[1]}/\nu}(t)
        \sum_{\substack{\eta\in\SP,\ \eta\subseteq\xi\\
        |\xi|-|\eta|=|\mu|-|\nu|\\
        \xi/\eta\text{ is a shifted horizontal strip}}}
        2^{N(\xi/\eta)}K^-_{\eta\nu}(t).
\end{equation}
Together with \(K^-_{\emptyset,\emptyset}(t)=1\), this determines the spin
Kostka polynomials recursively.
\end{mainthm}

Further consequences of this iteration include a formula indexed by a
GT-pattern on the \(\mu\)-side and a \(Q\)-marked shifted tableau on the
\(\xi\)-side.  This
description gives a short proof of the dominance condition for spin Kostka
polynomials and recovers the one-row and one-column specializations from
\cite[Theorem~A]{WW13}.

\subsubsection{The Schur-expansion side}

On the Schur-expansion side, \(\sh\) gives the spin charge formula.  This
answers \cite[Question~4.7]{WW13}.

\begin{mainthm}[Spin charge formula]
\label{thm:intro-spin-charge}
Let \(\xi\in\SP\) and \(\mu\in\Par\) with \(|\xi|=|\mu|\).  There is a
spin charge statistic \(\spincharge\) on \(Q\)-marked shifted tableaux
such that
\begin{equation}\label{eq:intro-spin-charge-formula}
        K^-_{\xi\mu}(t)
        =
        \sum_{A\in\ShTab^{Q}(\xi,\mu)}
        t^{\spincharge(A)}.
\end{equation}
The statistic is obtained by applying ordinary charge after passing from the
mixed-insertion tableau to the corresponding ordinary RSK insertion tableau.
It also admits the direct double-reading formula
\[
 \spincharge(A)
 =
 \charge(w_{\mathrm{dbl}}(A)).
\]
Here \(w_{\mathrm{dbl}}(A)\) is obtained by reading the unprimed part of the
\(2|\xi|\)-cell doubled tableau associated with \(A^\flat\) in Haiman's
construction.
\end{mainthm}

The proof of Theorem~\ref{thm:intro-spin-charge} applies the Schur-to-\(Q\)
transfer to the ordinary charge formula for Kostka--Foulkes polynomials.
Haiman's mixed insertion and Serrano's comparison between mixed insertion and
shifted jeu de taquin identify the
resulting transferred triples with \(Q\)-marked shifted tableaux.

As a consequence, the reciprocal symmetry asked for in
\cite[Question~4.10]{WW13} can be tested purely on the spin charge distribution.
More precisely, assume that \(K^-_{\xi\mu}(t)\ne0\), and put
\[
        e_{\xi\mu}
        :=\min\{\spincharge(A)\mid A\in\ShTab^Q(\xi,\mu)\},
        \qquad d_{\xi\mu}:=n(\mu)-n(\xi).
\]
For \(r\in\mathbb Z\), let \(m_{\xi\mu}(r)\) be the number of tableaux in
\(\ShTab^Q(\xi,\mu)\) having spin charge \(r\).  Then reciprocity is equivalent
to
\begin{equation}\label{eq:intro-reciprocity-criterion}
        m_{\xi\mu}(r)
        =m_{\xi\mu}(e_{\xi\mu}+d_{\xi\mu}-r)
        \qquad(r\in\mathbb Z).
\end{equation}
This criterion gives an explicit counterexample, namely
\begin{equation}\label{eq:intro-reciprocity-counterexample}
        K^-_{(4,2),(3,2,1)}(t)
        =
        4(2+3t+t^2),
\end{equation}
so the reciprocal symmetry does not hold in general.

The map \(\sh\) also applies to the two-parameter spin
Macdonald polynomials introduced by Wan--Wang.  If
\[
        H_\mu(X;q,t)=\sum_{\lambda\vdash n}
        K_{\lambda\mu}(q,t)s_\lambda(X),
        \qquad
        H^-_\mu(X;q,t)=\sh(H_\mu(X;q,t)),
\]
then
\begin{equation}\label{eq:intro-spin-Macdonald-transfer}
        K^-_{\xi\mu}(q,t)
        =
        2^{\ell(\xi)}
        \sum_{\lambda\vdash n}
        g_{\xi\lambda}K_{\lambda\mu}(q,t).
\end{equation}
When the ordinary Kostka--Macdonald coefficients \(K_{\lambda,\mu}(t)\) have a Schur-positive
combinatorial formula, \eqref{eq:intro-spin-Macdonald-transfer} produces a spin
model after the shifted-rectification reindexing described below.  For the
family \(\mu_2\le2\), the ordinary input has
two parts: Assaf's formula applies when \(\mu_1\ge3\), while the
Haglund--Haiman--Loehr formula supplies the remaining two-column case
\(\mu_1\le2\) \cite{Ass18,HHL05}.  In
Section~\ref{subsec:two-parameter-spin-kostka},
Proposition~\ref{prop:published-Schur-coefficient-formula} puts these two
formulas in a common diagram convention, and the transfer formula
\eqref{eq:intro-spin-Macdonald-transfer} then gives
\[
        K^-_{\xi\mu}(q,t)
        =
        \sum_{A\in\ShTab^Q(\xi,(1^n))}
        q^{\operatorname{sinv}_\mu(A)}
        t^{\,n(\mu)-\operatorname{smaj}_\mu(A)}.
\]
The indexing set in this formula is independent of \(\mu\); its dependence on
\(\mu\) is carried by the two statistics.  Here \(A\) is a \(Q\)-marked
shifted standard tableau, and
\(\operatorname{sinv}_\mu,\operatorname{smaj}_\mu\) transfer the corresponding
English-diagram statistics through mixed insertion.

More generally, any Schur-positive Macdonald-type symmetric function admits
the same shifted-rectification transfer.  This applies, for example, to the
Schur-positive cases of the Macdonald intersection polynomials appearing in
Kim--Lee--Oh's work toward Butler's conjecture \cite{KLO26}.

\subsubsection{The power-sum side}

The power-sum expansion gives the character-value formulas.  If
\[
        Q'_\mu(X;t)
        =
        \sum_{\alpha\vdash n}z_\alpha^{-1}X^\mu_\alpha(t)p_\alpha(X),
\]
where \(X^\mu_\alpha(t)\) is the ordinary Green polynomial and \(z_\alpha\) is
the usual centralizer factor, then applying the spin homomorphism gives
\begin{equation}\label{eq:intro-odd-green-expansion}
        Q^-_\mu(X;t)
        =
        \sum_{\rho\in\OP_n}
        2^{\ell(\rho)}z_\rho^{-1}X^\mu_\rho(t)p_\rho(X).
\end{equation}
Thus the odd Green polynomials occur in the power-sum expansion of spin
Hall--Littlewood functions, with the factor displayed in
\eqref{eq:intro-odd-green-expansion}.  For an induced module \(C_n\otimes M\),
we write \(\chi^-_{C_n\otimes M}(\rho)\) for its normalized spin class value
on the odd conjugacy class \(\rho\).

\begin{maincor}[Odd Green polynomials as class values of induced modules]
\label{cor:intro-odd-green}
Let \(\mu\vdash n\), and let \(\mathcal B_\mu\) be the Springer fiber of Jordan
type \(\mu\).  Then, for every \(\rho\in\OP_n\),
\begin{equation}\label{eq:intro-odd-green-sergeev-character}
        u^{n(\mu)}X^\mu_\rho(u^{-1})
        =
        \sum_{i\ge0}u^i
        \chi^-_{C_n\otimes H^{2i}(\mathcal B_\mu)}(\rho).
\end{equation}
Thus the ordinary Green polynomial on an odd conjugacy class has both the usual
\(\mathfrak S_n\)-character interpretation and, after induction from
\(\mathbb C\mathfrak S_n\) to \(\mathcal H_n\), a spin class-value
interpretation.
\end{maincor}

Combining \eqref{eq:intro-odd-green-expansion} with the spin charge formula gives
a shifted-tableau expansion of \(X^\mu_\rho(t)\) for \(\rho\in\OP_n\).  We also
use the inverse Pieri rule for \(Q^-_\mu(X;t)\) to derive a recursion for the
odd Green polynomials which is closed on the odd class side.

\subsection{Organization}

Section~\ref{sec:preliminaries} fixes notation for partitions, shifted diagrams,
symmetric functions, plethystic conventions, insertion correspondences, and
charge.  The remaining three sections follow the three manifestations of
\(\sh\).  Section~\ref{sec:vertex-operators-spin-HL} treats the operator side:
it proves
Theorem~\ref{thm:intro-vertex-operator}, derives the raising-operator formula,
establishes the nonexistence result for fixed row-creation operators on
\(\Gamma\), and proves
Theorem~\ref{thm:intro-iteration} together with its GT-pattern expansion.
Section~\ref{sec:spin-charge} treats the Schur-expansion side: it develops the
shiftification transfer, applies it to prove Theorem~\ref{thm:intro-spin-charge},
gives a direct double-reading computation of the statistic, proves the top-degree
formula, applies the spin charge formula to the reciprocity question, and
records two-parameter spin Macdonald consequences in the cases where ordinary
Kostka--Macdonald coefficients have known combinatorial Schur expansions, for instance, when $\mu_2\leq 2$.
Section~\ref{sec:odd-green-polynomials} treats the power-sum side: it proves
Corollary~\ref{cor:intro-odd-green}, identifies ordinary Green polynomials on
odd conjugacy classes with normalized graded spin class values of induced
\(\mathcal H_n\)-modules, and then derives the spin charge expansion and a
recurrence involving only odd partitions.  Appendix~\ref{app:deletion-procedure} contains the local coordinate
arguments supporting the direct double-reading formula.

\section{Preliminaries}
\label{sec:preliminaries}

In this section we fix notation and recall the background material used in the
rest of the paper.  We begin with partitions and diagrams, then review the
symmetric functions and plethystic conventions needed for the spin
Hall--Littlewood functions, and finally recall the insertion correspondences and
charge statistic used in the combinatorial proof.

\subsection{Partitions and diagrams}

We write \(\Par\) for the set of \emph{partitions}, including the empty
partition; a nonempty partition is a finite weakly decreasing sequence of
positive integers.  A partition
\(\lambda=(\lambda_1,\lambda_2,\ldots,\lambda_\ell)\) is \emph{strict} if
\(\lambda_1>\lambda_2>\cdots>\lambda_\ell\), and we write
\(\SP\subset\Par\) for the set of strict partitions.  We write
\(\OP\subset\Par\) for the set of \emph{odd partitions}, that is, partitions all
of whose parts are odd.  For a partition \(\lambda\), let \(|\lambda|\) be its
\emph{size} and \(\ell(\lambda)\) its \emph{length}.  For \(n\ge0\), set
\[
        \Par_n=\{\lambda\in\Par\mid |\lambda|=n\},\qquad
        \SP_n=\SP\cap\Par_n,\qquad
        \OP_n=\OP\cap\Par_n.
\]
We also set
\[
        n(\lambda)=\sum_{i\ge1}(i-1)\lambda_i.
\]
For partitions \(\lambda\) and \(\mu\) of the same size, we write
\(\lambda\ge\mu\) in \emph{dominance order} if
\[
        \lambda_1+\cdots+\lambda_k
        \ge
        \mu_1+\cdots+\mu_k
        \qquad(k\ge1).
\]
For a nonempty partition \(\mu=(\mu_1,\mu_2,\ldots)\), write
\[
        \mu^{[1]}:=(\mu_2,\mu_3,\ldots).
\]
We also set \(\emptyset^{[1]}=\emptyset\).

The \emph{Young diagram} of a partition \(\lambda\) is
\[
        [\lambda]
        :=
        \{(i,j)\in\mathbb Z_{>0}^2
        \mid 1\le i\le\ell(\lambda),\ 1\le j\le\lambda_i\}.
\]
We draw Young diagrams in English convention, with row \(1\) at the top.
If \(\mu\subseteq\lambda\), the \emph{skew diagram} \(\lambda/\mu\) is the set-theoretic
difference \([\lambda]\setminus[\mu]\).  When no confusion can arise, we also use
\(\lambda\) for its Young diagram.

For a strict partition \(\xi\), the \emph{shifted diagram} of \(\xi\) is
\[
        \xi^*
        :=
        \{(i,j)\in\mathbb Z_{>0}^2
        \mid 1\le i\le\ell(\xi),\ i\le j\le i+\xi_i-1\}.
\]
Its \emph{main diagonal} is
\[
        D(\xi)=\{(i,i)\mid 1\le i\le\ell(\xi)\}.
\]
If \(\eta\subseteq\xi\) are strict partitions, the \emph{shifted skew diagram}
\(\xi^*/\eta^*\) is the difference of the corresponding shifted diagrams.
We call \(\xi/\eta\) a \emph{shifted horizontal strip} if the ordinary skew
diagram \([\xi]\setminus[\eta]\) is a horizontal strip, i.e., has no two cells
in the same column.  For such a strip, the shifted skew diagram
\(\xi^*/\eta^*\) is a disjoint union of border strips, where a border strip means
a connected skew diagram with no \(2\times2\) block.  We let \(N(\xi/\eta)\) be
the number of connected components of \(\xi^*/\eta^*\), with edge adjacency.  By
convention \(N(\xi/\xi)=0\).  When the shifted setting is clear, we simply say
horizontal strip.

We use the \emph{ordered alphabet}
\[
        X=\{1<2<3<\cdots\}
\]
and the \emph{marked alphabet}
\[
        X'=\{1'<1<2'<2<3'<3<\cdots\}.
\]
An \emph{ordinary semistandard Young tableau} of shape \(\lambda\) is a filling of
\([\lambda]\) with entries in \(X\) whose rows are weakly increasing and whose
columns are strictly increasing.  Its \emph{content} records the multiplicities of the
letters in \(X\).  A \emph{standard Young tableau} of shape \(\lambda\) is a filling of
\([\lambda]\) with the entries \(1,2,\ldots,|\lambda|\), each used once, which is
strictly increasing along rows and columns.  We write \(\SYT(\lambda)\) for the
set of standard Young tableaux of shape \(\lambda\), and \(\SSYT(\lambda,\mu)\)
for the set of semistandard Young tableaux of shape \(\lambda\) and content
\(\mu\).

A \emph{shifted semistandard tableau} of strict shape \(\xi\) is a filling of
\(\xi^*\) with entries in \(X'\), weakly increasing along rows and columns, such
that each unprimed letter \(k\) occurs at most once in every column, each primed
letter \(k'\) occurs at most once in every row, and no primed letter lies on the
main diagonal.  Its content is the vector whose \(k\)th component counts the
entries \(k\) and \(k'\) together.  We write \(\ShTab^0(\xi,\mu)\) for the set
of such tableaux of shape \(\xi\) and content \(\mu\).  A \emph{standard shifted
tableau} of shape \(\xi\) is a filling of \(\xi^*\) with
\(1,2,\ldots,|\xi|\), each used once, which is strictly increasing along rows and
columns.  We write \(\ShSYT(\xi)\) for the set of standard shifted tableaux of
shape \(\xi\).

\subsection{Symmetric functions}

Unless otherwise stated, all symmetric functions are taken over the field
\(\mathbb Q(t)\), the field of rational functions in the parameter \(t\) with
rational coefficients; we extend scalars when additional grading parameters
are introduced.  Let
\[
\Lambda=\mathbb Q(t)[p_1,p_2,\ldots]
\]
be the ring of symmetric functions, and let
\[
\Gamma=\mathbb Q(t)[p_1,p_3,p_5,\ldots]\subseteq \Lambda
\]
be the spin symmetric-function subring.
For a partition \(\lambda\), write
\[
        z_\lambda
        :=
        \prod_{r\ge1}r^{m_r(\lambda)}m_r(\lambda)!,
\]
where \(m_r(\lambda)\) is the multiplicity of the part \(r\) in \(\lambda\).
The \emph{Hall inner product} on \(\Lambda\) is
\begin{equation}\label{eq:standard-inner-product}
        \langle p_\lambda,p_\mu\rangle
        =
        z_\lambda\delta_{\lambda\mu}.
\end{equation}
With this convention the Schur functions \(s_\lambda\) form an orthonormal
basis.  We also use the \emph{\(t\)-Hall inner product}
\begin{equation}\label{eq:HL-inner-product}
        \langle p_\lambda,p_\mu\rangle_t
        =
        z_\lambda
        \prod_{i=1}^{\ell(\lambda)}\frac1{1-t^{\lambda_i}}\,
        \delta_{\lambda\mu}.
\end{equation}
On the spin subring \(\Gamma\), whose power-sum basis is indexed by \(\OP\), we
use the \emph{spin inner product}
\begin{equation}\label{eq:spin-inner-product}
        \langle p_\rho,p_\sigma\rangle_{\mathrm{sp}}
        =
        2^{-\ell(\rho)}z_\rho\delta_{\rho\sigma},
\end{equation}
for \(\rho,\sigma\in\OP\).

We use the \emph{spin homomorphism}
\(\sh:\Lambda\to\Gamma\) defined by
\begin{equation}\label{eq:spin-homomorphism}
\sh(p_r)=
\begin{cases}
2p_r, & r \text{ odd},\\
0, & r \text{ even}.
\end{cases}
\end{equation}
This is the map used by Wan--Wang in their construction of spin
Hall--Littlewood functions~\cite[Section 4]{WW13}.  In Stanley's terminology
\cite[Equation~(1.1)]{Sta24}, it is the \emph{shiftification map}.

We use \emph{plethystic notation} in the standard way: for an alphabet or virtual
alphabet \(A\), \(F[A]\) denotes the image of a symmetric function \(F\) under
the specialization determined by the power sums \(p_r[A]\).  Thus
\[
        p_r[X+Y]=p_r[X]+p_r[Y],\qquad
        p_r[X-Y]=p_r[X]-p_r[Y].
\]
In particular,
\[
        p_r\!\left[\frac{X}{1-t}\right]=\frac{p_r[X]}{1-t^r}.
\]
We also use the \emph{signed alphabet} \(\epsilon X\), defined by
\[
        p_r[\epsilon X]=(-1)^r p_r[X].
\]
With this convention,
\begin{equation}\label{eq:spin-homomorphism-plethystic}
        \sh(F[X])=F[X-\epsilon X],
\end{equation}
since
\[
        p_r[X-\epsilon X]
        =(1-(-1)^r)p_r[X].
\]

We follow Macdonald's notation for Hall--Littlewood functions
\cite[Chapter III]{Mac95}.  For a partition \(\lambda\),
\(P_{\lambda}(X;t)\) and \(Q_{\lambda}(X;t)\) denote the \emph{Hall--Littlewood
\(P\)- and \(Q\)-functions}.  They are dual with respect to
\(\langle\ ,\ \rangle_t\):
\begin{equation}\label{eq:HL-duality}
        \langle P_\lambda(X;t),Q_\mu(X;t)\rangle_t
        =
        \delta_{\lambda\mu}.
\end{equation}
They are in fact proportional.  Put
\begin{equation}\label{eq:transformed-HL-function}
Q'_{\lambda}(X;t):=Q_{\lambda}\left[\frac{X}{1-t};t\right]
\end{equation}
in plethystic notation.  Equivalently, \(Q'_{\lambda}\) is the \emph{transformed
Hall--Littlewood function} characterized by the ordinary Cauchy kernel
\begin{equation}\label{eq:transformed-HL-cauchy}
        \prod_{i,j}\frac1{1-x_i y_j}
        =
        \sum_{\lambda}Q'_{\lambda}(X;t)P_{\lambda}(Y;t).
\end{equation}
This is distinct from the standard Hall--Littlewood Cauchy kernel, whose
summands involve \(Q_{\lambda}(X;t)P_{\lambda}(Y;t)\).  In other words,
\(Q'_\lambda(X;t)\) is the basis dual to \(P_\lambda(X;t)\) with respect to the
Hall inner product \(\langle\ ,\ \rangle\).

For a strict partition \(\xi\), \(Q_\xi(X)\) and \(P_\xi(X)\) without the
parameter \(t\) denote the \emph{Schur \(Q\)- and \(P\)-functions}.  They are related
by
\begin{equation}\label{eq:schur-QP-relation}
Q_\xi(X)=2^{\ell(\xi)}P_\xi(X).
\end{equation}
This convention separates Schur \(P\)-functions \(P_\xi(X)\) from
Hall--Littlewood \(P\)-functions \(P_\mu(X;t)\).  With respect to
\(\langle\ ,\ \rangle_{\mathrm{sp}}\), the Schur \(P\)- and \(Q\)-functions are
dual:
\begin{equation}\label{eq:schur-PQ-duality}
        \langle P_\xi(X),Q_\eta(X)\rangle_{\mathrm{sp}}
        =
        \delta_{\xi\eta}.
\end{equation}
Equivalently, the Schur \(Q\)-functions are orthogonal and satisfy
\begin{equation}\label{eq:schur-Q-orthogonality}
        \langle Q_\xi(X),Q_\eta(X)\rangle_{\mathrm{sp}}
        =
        2^{\ell(\xi)}\delta_{\xi\eta}.
\end{equation}
We also set
\[
q(z):=\sum_{r\ge0}q_rz^r
=\exp\left(2\sum_{\substack{r\ge1\\ r\ \mathrm{odd}}}
\frac{p_rz^r}{r}\right).
\]
Thus \(q_r(X)=Q_{(r)}(X)\) is the one-row Schur \(Q\)-function, equivalently
the Hall--Littlewood \(Q_{(r)}(X;t)\) specialized at \(t=-1\).

For later use we collect a few plethystic specializations.  The \emph{scalar alphabet}
\(-1\) is the
specialization determined by
\[
        p_r[-1]=-1,
\]
whereas the \emph{signed alphabet} \(\epsilon\) is the one-letter alphabet of value
\(-1\), so that \(p_r[\epsilon]=(-1)^r\).  The \emph{Hall--Littlewood skew functions}
are characterized by the \emph{skew sum rule} \cite[Chapter III, Section 5]{Mac95}:
\begin{equation}\label{eq:HL-skew-sum-rule}
        Q_\lambda[X+Y;t]
        =
        \sum_{\nu\subseteq\lambda}
        Q_{\lambda/\nu}[X;t]Q_\nu[Y;t].
\end{equation}
We shall use the \emph{principal specialization}
\begin{equation}\label{eq:HL-principal-specialization}
        Q_\lambda\!\left[\frac{1-a}{1-t};t\right]
        =
        t^{n(\lambda)}
        \prod_{i=1}^{\ell(\lambda)}(1-a t^{1-i})
\end{equation}
for a one-letter alphabet \(a\).  This is Macdonald's specialization
\(p_r\mapsto(1-a^r)/(1-t^r)\) in plethystic notation; see
\cite[Chapter III, Section 4, Example 3]{Mac95}.
In particular,
\begin{align}
        Q_\lambda\!\left[\frac{1-\epsilon}{1-t};t\right]
        &=
        t^{n(\lambda)}
        \prod_{i=1}^{\ell(\lambda)}(1+t^{1-i}),
        \label{eq:HL-epsilon-specialization}\\
        Q_\lambda\!\left[\frac{t-\epsilon}{1-t};t\right]
        &=
        t^{|\lambda|+n(\lambda)}
        \prod_{i=1}^{\ell(\lambda)}(1+t^{-i}).
        \label{eq:HL-shifted-epsilon-specialization}
\end{align}
The second identity follows by writing
\[
        \frac{t-\epsilon}{1-t}
        =
        t\,\frac{1-\epsilon/t}{1-t}
\]
and using homogeneity.
For \(m\ge0\), we use the finite \(t\)-Pochhammer notation
\[
        (a;t)_m:=\prod_{k=0}^{m-1}(1-at^k),
        \qquad (a;t)_0:=1.
\]
By \(P_{(1^m)}(X;t)=e_m(X)\) and
\(Q_\lambda(X;t)=b_\lambda(t)P_\lambda(X;t)\)
\cite[Chapter III, (2.8), (2.11)--(2.12)]{Mac95}, for columns:
\begin{equation}\label{eq:HL-column-function}
        Q_{(1^m)}[X;t]=(t;t)_m e_m[X],
\end{equation}
and hence, by \eqref{eq:HL-skew-sum-rule},
\begin{equation}\label{eq:HL-column-minus-one}
        Q_{(1^m)/(1^k)}[-1;t]
        =
        (-1)^{m-k}\frac{(t;t)_m}{(t;t)_k}
        \qquad(0\le k\le m).
\end{equation}

The \emph{skew Schur \(Q\)-functions} are similarly characterized by
\begin{equation}\label{eq:schur-Q-skew-sum-rule}
        Q_\xi[X+Y]
        =
        \sum_{\eta\subseteq\xi}Q_{\xi/\eta}[X]Q_\eta[Y].
\end{equation}
The specialization of the skew Schur \(Q\)-function at the scalar alphabet
\(-1\) follows from \(q_0[-1]=1\), \(q_r[-1]=2(-1)^r\) for \(r\ge1\), and the
\emph{Schur \(P/Q\)-Pieri rule}
\cite[Chapter III, (8.15)]{Mac95}:
\begin{equation}\label{eq:schur-Q-minus-one-horizontal}
        Q_{\xi/\eta}[-1]
        =
        \begin{cases}
        (-1)^{|\xi|-|\eta|}2^{N(\xi/\eta)},
        & \text{if }\xi/\eta\text{ is a shifted horizontal strip},\\
        0,
        & \text{otherwise}.
        \end{cases}
\end{equation}
Finally, Rosengren's product formula \cite[Proposition~3.1]{Ros08} is
\[
        Q_\xi(1,t,t^2,\ldots)
        =\prod_{i=1}^{r}\frac{(-1;t)_{\xi_i}}{(t;t)_{\xi_i}}
         \prod_{1\le i<j\le r}
         \frac{t^{\xi_j}-t^{\xi_i}}{1-t^{\xi_i+\xi_j}},
        \qquad r=\ell(\xi).
\]
To rewrite it in shifted hook-content form, let
\(h^*_{ij}\) be the ordinary hook length of \((i,j+1)\) in the Young diagram
whose \(i\)th diagonal cell has \(\xi_i\) cells to its right and
\(\xi_i-1\) cells below it; equivalently, this diagram has Frobenius
coordinates
\((\xi_1,\ldots,\xi_r\mid\xi_1-1,\ldots,\xi_r-1)\).  The standard shifted hook
product gives
\[
 \prod_{(i,j)\in\xi^*}(1-t^{h^*_{ij}})
 =\prod_{i=1}^r(t;t)_{\xi_i}
  \prod_{1\le i<j\le r}\frac{1-t^{\xi_i+\xi_j}}{1-t^{\xi_i-\xi_j}},
 \qquad
 \prod_{(i,j)\in\xi^*}(1+t^{j-i})=\prod_{i=1}^r(-1;t)_{\xi_i};
\]
see \cite[Chapter~III, Section~8, Example~12]{Mac95}.  Since
\(
\prod_{i<j}(t^{\xi_j}-t^{\xi_i})
=t^{n(\xi)}\prod_{i<j}(1-t^{\xi_i-\xi_j}),
\)
Rosengren's product is equivalent to
\begin{equation}\label{eq:schur-Q-principal-specialization}
        Q_\xi\!\left[\frac1{1-t}\right]
        =
        \frac{
        t^{n(\xi)}
        \prod_{(i,j)\in\xi^*}(1+t^{j-i})
        }{
        \prod_{(i,j)\in\xi^*}(1-t^{h^*_{ij}})
        },
\end{equation}
Plethystically, the left-hand side is
\(Q_\xi(1,t,t^2,\ldots)\).

\begin{definition}[Spin Kostka polynomials and spin Hall--Littlewood functions]\cite{WW13}
\label{def:spin-kostka-spin-HL}
\upshape
For $\xi\in\mathcal S$ and $\mu\in\mathcal P$,
the \emph{spin Kostka polynomials} \(K^-_{\xi\mu}(t)\) are defined by
\begin{equation}\label{eq:spin-kostka-definition}
Q_\xi(X)=\sum_{\mu}K^-_{\xi\mu}(t)P_\mu(X;t),
\qquad \xi\in\SP.
\end{equation}
Then the \emph{spin Hall--Littlewood functions} $Q^-_{\mu}(X;t)$ are defined via
\begin{equation}\label{eq:spin-HL-definition}
Q^-_{\mu}(X;t)=\sum_{\xi\in\SP}
2^{-\ell(\xi)}K^-_{\xi\mu}(t)Q_\xi(X).
\end{equation}
The factor
\(2^{-\ell(\xi)}\) comes from the Cauchy identity
\(\sum_\xi Q_\xi(X)P_\xi(Y)=\sum_\xi 2^{-\ell(\xi)}Q_\xi(X)Q_\xi(Y)\) for Schur \(Q/P\)-functions, while the
spin Kostka polynomial itself is always the coefficient in the expansion of
\(Q_\xi\) above.

Equivalently, by~\cite[Thm. 4.4(1)]{WW13}, the spin Hall-Littlewood functions satisfy
\begin{equation}\label{eq:spin-HL-as-sh-image}
Q^-_{\lambda}(X;t)=\sh\bigl(Q'_{\lambda}(X;t)\bigr),
\qquad \lambda\in\Par.
\end{equation}
\end{definition}

\subsection{Insertion correspondences and charge}

We fix the notation for the ordinary RSK correspondence \cite{Sch61,Knu70}.

For an arbitrary word \(u\), its content is the vector
\(\operatorname{content}(w)=(m_1,m_2,\ldots)\), where \(m_i\) is the number of occurrences of \(i\) in
\(u\). 

For a word \(w=w_1\cdots w_N\) in \(X\), \emph{ordinary row insertion} produces a pair
\[
        \RSK(w)=
        \bigl(P_{\mathrm{RSK}}(w),Q_{\mathrm{RSK}}(w)\bigr).
\]
Here \(P_{\mathrm{RSK}}(w)\) is the \emph{ordinary semistandard insertion tableau} of
content \(\operatorname{content}(w)\), and \(Q_{\mathrm{RSK}}(w)\) is the
\emph{standard recording tableau} of the same ordinary shape.  For fixed content
\(\mu\), RSK gives a bijection
\[
        \{w\in X^N\mid \operatorname{content}(w)=\mu\}
        \longleftrightarrow
        \bigsqcup_{\substack{\lambda\in\Par\\|\lambda|=N}}
        \SSYT(\lambda,\mu)\times\SYT(\lambda).
\]
We write \(\RSK^{-1}(T,V)\) for the inverse word corresponding to a pair
\((T,V)\) under this bijection.

We next recall Haiman's mixed insertion, in the semistandard form used by
Serrano \cite{Hai89,Ser10}.

\begin{definition}[Mixed insertion]
\label{def:mixed-insertion}
\upshape
Let \(w=w_1\cdots w_N\) be a word in the alphabet \(X\).  We construct
\[
        \MI(w)=\bigl(P_{\mathrm{mix}}(w),Q_{\mathrm{mix}}(w)\bigr)
\]
recursively as follows.

\begin{enumerate}[label=\textup{(\arabic*)},leftmargin=2.5em]
\item Set \((T_0,U_0)=(\emptyset,\emptyset)\).  Suppose that
\((T_{i-1},U_{i-1})\) has been constructed.

\item To insert \(w_i\), set the carried letter \(x=w_i\) and begin with
\emph{row insertion} into the first row of \(T_{i-1}\).

\item Row insertion means the following.  In the active row, find the leftmost
entry \(a\) which is strictly larger than \(x\) in the order \(X'\).  If no such
entry exists, append \(x\) at the end of that row and stop.  If such an entry
exists, replace \(a\) by \(x\), and carry the bumped letter \(a\) from its cell
\(c\).

\item \emph{Column insertion} is the analogous operation in an active column: find the
topmost entry \(a\) which is strictly larger than the carried letter \(x\).  If
no such entry exists, append \(x\) at the bottom of that column and stop.  If such
an entry exists, replace \(a\) by \(x\), and carry the bumped letter \(a\) from
its cell \(c\).

\item After a bump, decide where the carried letter goes next.
\begin{enumerate}[label=\textup{(\alph*)},leftmargin=2.2em]
\item If \(c\) lies on the main diagonal, then \(a\) is necessarily unprimed.
Change \(a\) to \(a'\), and continue by column-inserting \(a'\) into the next
column to the right.
\item If \(c\) is not on the main diagonal and \(a\) is unprimed, continue by
row-inserting \(a\) into the next row.
\item If \(c\) is not on the main diagonal and \(a\) is primed, continue by
column-inserting \(a\) into the next column to the right.
\end{enumerate}
Repeat the row or column insertion step until a carried letter is appended and
the insertion stops.  The resulting tableau is \(T_i\).

\item The shapes of \(T_{i-1}\) and \(T_i\) differ by one box.  Add this box to
\(U_{i-1}\) and write \(i\) in it; the result is \(U_i\).
\end{enumerate}

The \emph{diagonal bumping rule} in \textup{(5a)} is the main shifted feature of the
algorithm; it is illustrated explicitly in Example~\ref{ex:mixed-insertion}
below.

At the end,
\[
        P_{\mathrm{mix}}(w):=T_N,
        \qquad
        Q_{\mathrm{mix}}(w):=U_N.
\]
This gives a bijection
\[
        \{w\in X^N\mid \operatorname{content}(w)=\mu\}
        \longleftrightarrow
        \bigsqcup_{\substack{\xi\in\SP\\ |\xi|=N}}
        \ShTab^0(\xi,\mu)\times\ShSYT(\xi),
\]
the semistandard form of Haiman's \emph{mixed-insertion correspondence}
\cite[Definition 1.2]{Ser10}.
\end{definition}

\begin{remark}
Mixed insertion should be distinguished from the Sagan--Worley shifted
correspondence \cite{Sag87,Wor84}.  In this paper we use Haiman's mixed
insertion in Serrano's semistandard formulation because Serrano's comparison
theorem relates its recording tableau to shifted jeu de taquin rectification
of the ordinary RSK recording tableau; see
Theorem~\ref{thm:serrano-comparison}.
\end{remark}

\begin{example}
\label{ex:mixed-insertion}
For \(w=231\), the first two insertions give
\[
        P_{\mathrm{mix}}(23)=\begin{ytableau}2&3\end{ytableau},
        \qquad
        Q_{\mathrm{mix}}(23)=\begin{ytableau}1&2\end{ytableau}.
\]
When \(1\) is inserted, it bumps \(2\) from the diagonal.  The bumped letter is
therefore changed to \(2'\) and inserted into the next column.  It then bumps
the \(3\) in that column, and the unprimed \(3\) is inserted into the next row.
Thus
\[
        P_{\mathrm{mix}}(231)=
        \begin{ytableau}
        1&2'\\
        \none&3
        \end{ytableau},
        \qquad
        Q_{\mathrm{mix}}(231)=
        \begin{ytableau}
        1&2\\
        \none&3
        \end{ytableau}.
\]
\end{example}

We use ordinary plactic equivalence in the standard sense: two words are
ordinary plactic equivalent if they have the same ordinary RSK insertion tableau
\(P_{\mathrm{RSK}}\), equivalently if they are Knuth equivalent
\cite{Knu70}.  We use shifted plactic equivalence in Serrano's sense: two words
are shifted plactic equivalent if and only if they have the same mixed insertion
tableau \(P_{\mathrm{mix}}\) \cite[Theorem~1.4]{Ser10}.

\begin{definition}[Shifted rectification]
\label{def:shifted-rectification}
\upshape
A skew shifted standard tableau \emph{rectifies} to a standard shifted tableau
\(U\) if applying \emph{shifted jeu de taquin slides} to it gives \(U\).  For standard skew
shifted tableaux this final tableau is independent of the order of slides; this
is Sagan's shifted jeu de taquin theorem \cite{Sag87}, in the form used by
Serrano \cite[Section 1.4]{Ser10}.

We shall also regard an ordinary Young diagram of shape
\(\lambda=(\lambda_1,\ldots,\lambda_\ell)\) as the skew shifted shape
\[
        (\lambda+\delta_\ell)/\delta_\ell,
        \qquad
        \delta_\ell=(\ell,\ell-1,\ldots,1).
\]
Thus an ordinary standard Young tableau \(V\in\SYT(\lambda)\) may be viewed as a
standard skew shifted tableau of this shape.  We write
\[
        \operatorname{rect}_{\mathrm{sh}}(V)=U
\]
to mean that this shifted jeu de taquin rectification is \(U\).
\end{definition}

\begin{theorem}[Serrano's comparison theorem]
\label{thm:serrano-comparison}
Let \(w\) be a word in \(X\).  Write
\[
        \RSK(w)=
        \bigl(P_{\mathrm{RSK}}(w),Q_{\mathrm{RSK}}(w)\bigr),
        \qquad
        \MI(w)=
        \bigl(P_{\mathrm{mix}}(w),Q_{\mathrm{mix}}(w)\bigr).
\]
Regard the ordinary recording tableau \(Q_{\mathrm{RSK}}(w)\) as a skew shifted
standard tableau as in Definition~\ref{def:shifted-rectification}.  Then its
shifted rectification is the mixed recording tableau:
\[
        \operatorname{rect}_{\mathrm{sh}}\bigl(Q_{\mathrm{RSK}}(w)\bigr)
        =
        Q_{\mathrm{mix}}(w).
\]
Equivalently, mixed insertion and ordinary RSK have compatible recording
tableaux under shifted jeu de taquin rectification
\cite[Theorem 2.26]{Ser10}.
\end{theorem}

\begin{definition}[Charge]
\label{def:LS-charge}
\upshape
Let \(u\) be a \emph{standard word}, that is, a word containing each of
\(1,2,\ldots,n\) exactly once.  Define its \emph{charge index sequence}
\[
        c_1(u),c_2(u),\ldots,c_n(u)
\]
by \(c_1(u)=0\), and, for \(1\le i<n\),
\[
        c_{i+1}(u)=
        \begin{cases}
        c_i(u), & \text{if \(i+1\) occurs to the right of \(i\) in \(u\),}\\
        c_i(u)+1, & \text{if \(i+1\) occurs to the left of \(i\) in \(u\).}
        \end{cases}
\]
The \emph{charge} of \(u\) is
\[
        \charge(u)=\sum_{i=1}^n c_i(u).
\]

For a word \(u\), we say that \(u\) has \emph{partition content} if its content \(\operatorname{content}(u)=(m_1,m_2,\cdots)\) is a partition,
that is, \(m_1\ge m_2\ge \cdots\).  For such a word, decompose \(u\) into
\emph{standard charge subwords} as follows.  Starting from the left end of
\(u\), choose the first available \(1\).  From the chosen letter, scan to the
right to choose the first available \(2\), then the first available \(3\), and so
on; if the next required letter is not found to the right, wrap around to the
left end of the remaining word and continue scanning to the right.  When no next
letter exists, the chosen letters, read in their original left-to-right order,
form the first standard charge subword.  Remove these letters and repeat the
procedure until no letters remain.  The charge of \(u\) is the sum of the
charges of the resulting standard subwords.

For an ordinary semistandard Young tableau \(T\in\SSYT(\lambda,\mu)\), with
\(\mu\) a partition, let \(w_{\mathrm{ch}}(T)\) be the \emph{charge word} obtained by
reading the rows from top to bottom and from right to left within each row.  The
content of \(w_{\mathrm{ch}}(T)\) is precisely \(\mu\), and hence
\(w_{\mathrm{ch}}(T)\) has partition content.  We therefore define
\[
        \charge(T):=\charge(w_{\mathrm{ch}}(T)).
\]
\end{definition}

The Lascoux--Sch\"utzenberger charge formula is \cite{LS78,Mac95}
\[
        s_\lambda
        =
        \sum_\mu
        \left(
        \sum_{T\in\SSYT(\lambda,\mu)}t^{\charge(T)}
        \right)P_\mu(X;t),
\]
for the Hall--Littlewood \(P\)-functions
\cite[Chapter III, Section 6]{Mac95}.

\begin{example}
\label{ex:LS-charge}
Consider the semistandard tableau
\[
 T=\begin{ytableau}1&1&2&4\\2&3&3\end{ytableau},
 \qquad \operatorname{content}(T)=(2,2,2,1).
\]
Reading from top to bottom and from right to left within each row gives
\[
        w_{\mathrm{ch}}(T)=4211332.
\]
The first scan chooses the \(1\) in the third position and then the final
\(2\).  It wraps around to choose the \(3\) in the fifth position and wraps
once more to choose the initial \(4\).  In their original left-to-right order,
these letters form the standard word \(4132\).  The remaining word is \(213\),
which forms the second standard charge subword.  Thus
\[
        4211332\quad\leadsto\quad 4132\mid 213.
\]
Their charge index sequences are
\[
        \bigl(c_i(4132)\bigr)_{i=1}^4=(0,0,1,2),
        \qquad
        \bigl(c_i(213)\bigr)_{i=1}^3=(0,1,1).
\]
Consequently,
\[
        \charge(T)=\charge(4132)+\charge(213)=3+2=5.
\]
\end{example}

\begin{remark}[Comparison with the usual convention]
In the usual Lascoux--Sch\"utzenberger convention, the row word
\(w_{\mathrm{LS}}(T)\) of a tableau \(T\) is obtained by reading its rows from
bottom to top and from left to right.  For a standard word \(v\), the usual
charge indices are defined by \(c_1^{\mathrm{LS}}(v)=0\) and
\[
 c_{i+1}^{\mathrm{LS}}(v)=
 \begin{cases}
 c_i^{\mathrm{LS}}(v),
     &\text{if \(i+1\) occurs to the left of \(i\) in \(v\),}\\
 c_i^{\mathrm{LS}}(v)+1,
     &\text{if \(i+1\) occurs to the right of \(i\) in \(v\),}
 \end{cases}
\]
and \(\operatorname{ch}_{\mathrm{LS}}(v)=\sum_i c_i^{\mathrm{LS}}(v)\).  For a
word of partition content, the usual charge subwords are selected beginning
with the rightmost available \(1\), then scanning to the left for
\(2,3,\ldots\), with wraparound when necessary.

This is the reverse of Definition~\ref{def:LS-charge}.  Reversal exchanges
left and right in the charge-index rule and identifies the two charge-subword
decompositions.  Consequently,
\begin{equation}\label{eq:charge-reversal-convention}
        \charge(u)
        =
        \operatorname{ch}_{\mathrm{LS}}\bigl(\operatorname{rev}(u)\bigr).
\end{equation}
Since \(w_{\mathrm{LS}}(T)=\operatorname{rev}(w_{\mathrm{ch}}(T))\), it follows
that
\[
        \charge(T)
        =\charge\bigl(w_{\mathrm{ch}}(T)\bigr)
        =\operatorname{ch}_{\mathrm{LS}}\bigl(w_{\mathrm{LS}}(T)\bigr).
\]
Thus the displayed charge formula is precisely the classical formula expressed
in the reading convention used here.
\end{remark}

\section{Vertex operators of spin Hall--Littlewood functions}
\label{sec:vertex-operators-spin-HL}

This section applies \(\sh\) to the vertex-operator realization of the
Hall--Littlewood \(Q\)-functions.  The resulting normal-ordered and
raising-operator formulas yield an inverse Pieri rule and an iteration for the
spin Kostka polynomials.

\subsection{Vertex operators}

We recall the vertex operator realization of
\(Q_{\lambda}(X;t)\)~\cite{J91}.  Define
\[
H(z):=
\exp\left(\sum_{r\geq 1}\frac{1-t^r}{r}p_rz^r\right)
\exp\left(-\sum_{r\geq 1}\frac{\partial}{\partial p_r}z^{-r}\right)
=\sum_{m\in\mathbb Z}H_mz^m.
\]
Then for every partition \(\lambda=(\lambda_1,\ldots,\lambda_\ell)\),
\[
Q_{\lambda}(X;t)=H_{\lambda_1}H_{\lambda_2}\cdots H_{\lambda_\ell}1,
\]
where \(1\) is the \emph{vacuum vector} of \(\Lambda\).

Define the operator
\[
\widetilde H(z):=
\exp\left(\sum_{r\geq 1}\frac{p_rz^r}{r}\right)
\exp\left(-\sum_{r\geq 1}(1-t^r)
\frac{\partial}{\partial p_r}z^{-r}\right)
=\sum_{m\in\mathbb Z}\widetilde H_mz^m.
\]

\begin{theorem}[Shifted vertex operator formula]
For every partition \(\lambda=(\lambda_1,\ldots,\lambda_\ell)\), one has
\[
Q^-_{\lambda}(X;t)
=
\sh\circ\widetilde H_{\lambda_1}\circ
\widetilde H_{\lambda_2}\circ\cdots\circ
\widetilde H_{\lambda_\ell}\cdot 1.
\]
\end{theorem}

\begin{proof}
Let \(\tau:\Lambda\to\Lambda\) be the algebra automorphism determined by
\[
\tau(p_r)=\frac{p_r}{1-t^r}.
\]
Then \(\tau(F)=F[X/(1-t)]\) in plethystic notation.  The elementary conjugation
rules
\[
\tau\exp\left(\sum a_rp_r\right)\tau^{-1}
=\exp\left(\sum \frac{a_r}{1-t^r}p_r\right),
\]
\[
\tau\exp\left(\sum b_r\frac{\partial}{\partial p_r}\right)\tau^{-1}
=\exp\left(\sum b_r(1-t^r)\frac{\partial}{\partial p_r}\right)
\]
give \(\widetilde H(z)=\tau H(z)\tau^{-1}\).  Since \(\tau(1)=1\), Jing's formula
gives
\[
Q'_{\lambda}(X;t)
=Q_{\lambda}\left[\frac{X}{1-t};t\right]
=\widetilde H_{\lambda_1}\widetilde H_{\lambda_2}\cdots
\widetilde H_{\lambda_\ell}1.
\]
Applying \(\sh\) gives the claimed identity.
\end{proof}

\begin{remark}
The modes \(\widetilde H_m\) act on \(\Lambda\), not on \(\Gamma\) alone.  The
composition above means that \(\sh\) is the final map, after all shifted 
modes have acted on the vacuum.  It should not be read as projecting to
\(\Gamma\) after each mode.  The next two formulas make the resulting element
of \(\Gamma\) completely explicit.
\end{remark}

\begin{proposition}[Normal-ordered form]
For every partition \(\lambda=(\lambda_1,\ldots,\lambda_\ell)\),
\[
Q^-_{\lambda}(X;t)
=
[z_1^{\lambda_1}\cdots z_\ell^{\lambda_\ell}]
\prod_{1\le i<j\le \ell}\frac{1-z_j/z_i}{1-tz_j/z_i}
\prod_{i=1}^{\ell}q(z_i),
\]
where the rational factor is expanded as a formal power series in \(z_j/z_i\) for
\(i<j\).
\end{proposition}

\begin{proof}
Write
\[
\widetilde H(z)=A(z)B(z),
\quad
A(z)=\exp\left(\sum_{r\ge1}\frac{p_rz^r}{r}\right),\quad
B(z)=\exp\left(-\sum_{r\ge1}(1-t^r)
\frac{\partial}{\partial p_r}z^{-r}\right).
\]
By the Baker--Campbell--\allowbreak Hausdorff formula \cite[Chapter~5]{Hal15},
the central-commutator case gives \(e^Xe^Y=e^Ye^Xe^{[X,Y]}\).  Applying this
identity and the orthogonality of the brackets
\([\partial/\partial p_r,p_s]=\delta_{rs}\), one obtains
\[
B(z_i)A(z_j)
=A(z_j)B(z_i)
\exp\left(-\sum_{r\ge1}\frac{1-t^r}{r}
\left(\frac{z_j}{z_i}\right)^r\right)
=A(z_j)B(z_i)\frac{1-z_j/z_i}{1-tz_j/z_i}.
\]
After normal ordering,
\[
\widetilde H(z_1)\cdots \widetilde H(z_\ell)1
=
\prod_{1\le i<j\le \ell}\frac{1-z_j/z_i}{1-tz_j/z_i}
\prod_{i=1}^{\ell}A(z_i),
\]
because all \(B(z_i)\) act trivially on \(1\).  Applying \(\sh\) sends each
\(A(z_i)\) to \(q(z_i)\) and leaves the scalar normal-ordering factor unchanged.
Taking the coefficient of
\(z_1^{\lambda_1}\cdots z_\ell^{\lambda_\ell}\) completes the proof.
\end{proof}

For an \emph{integer sequence} \(\alpha=(\alpha_1,\ldots,\alpha_\ell)\), set
\[
        q_\alpha=q_{\alpha_1}\cdots q_{\alpha_\ell},
        \qquad q_r=0\quad(r<0).
\]
For \(1\le i<j\le\ell\), let \(R_{ij}\) act on the index sequence by
\[
        R_{ij}q_\alpha=q_{\alpha+e_i-e_j}.
\]
Here \(e_i\) denotes the \(i\)th standard basis vector of \(\mathbb Z^\ell\).

\begin{theorem}[Raising-operator form]
For every partition \(\lambda=(\lambda_1,\ldots,\lambda_\ell)\),
\[
Q^-_{\lambda}(X;t)
=
\prod_{1\le i<j\le \ell}\frac{1-R_{ij}}{1-tR_{ij}}\,q_{\lambda},
\]
where the fractions are expanded as formal power series in the commuting
translations \(R_{ij}\).
\end{theorem}

\begin{proof}
The translations \(R_{ij}\) commute because they add the vectors \(e_i-e_j\) to
the index sequence.  Write
\[
\frac{1-u}{1-tu}=\sum_{k\ge0}c_k u^k,
\qquad
c_0=1,\quad c_k=t^k-t^{k-1}\quad(k\ge1).
\]
Since \(q(z)=\sum_{r\ge0}q_rz^r\), the normal-ordered formula gives
\[
Q^-_\lambda(X;t)
=
[z^\lambda]
\sum_{\{k_{ij}\ge0\}}
\left(\prod_{i<j}c_{k_{ij}}\right)
\prod_{i<j}\left(\frac{z_j}{z_i}\right)^{k_{ij}}
\prod_{a=1}^{\ell}q(z_a).
\]
For a fixed set of integers \(k_{ij}\), extracting the coefficient of
\(z^\lambda\) gives
\[
q_{\lambda+\sum_{i<j}k_{ij}(e_i-e_j)}.
\]
This is exactly the term obtained by applying
\(\prod_{i<j}R_{ij}^{k_{ij}}\) to \(q_\lambda\), with coefficient
\(\prod_{i<j}c_{k_{ij}}\).  A monomial
\(\prod_{i<j}R_{ij}^{k_{ij}}\) contributes only if the final index sequence
\[
        \lambda+\sum_{i<j}k_{ij}(e_i-e_j)
\]
has all components nonnegative; otherwise the corresponding \(q\)-monomial is
zero by the convention \(q_r=0\) for \(r<0\).  Since the translations
\(R_{ij}\) commute, this is a condition on the final index sequence, not on an
intermediate order of applying the \(R_{ij}\).  Only finitely many terms survive
for a fixed \(\lambda\).  Hence the coefficient formula is precisely the stated
raising-operator formula.
\end{proof}

The operators \(R_{ij}\) in the preceding formula act on the labeled indices
rather than as fixed operators on \(\Gamma\).  Thus the formula should not be
read as a construction using fixed row operators inside the subring \(\Gamma\)
alone.  The following proposition explains why.

\begin{proposition}[Obstruction to fixed row-creation operators on \(\Gamma\)]
\label{prop:no-intrinsic-row-operators}
There is no family of fixed \(\mathbb Q(t)\)-linear operators
\(B_m:\Gamma\to\Gamma\) such that
\[
        Q^-_{\lambda}(X;t)
        =
        B_{\lambda_1}B_{\lambda_2}\cdots B_{\lambda_\ell}1
\]
for all partitions \(\lambda\).
\end{proposition}

\begin{proof}
Assume that such operators exist.  The raising-operator formula gives
\[
        Q^-_{(2)}=q_2,\qquad Q^-_{(1,1)}=(1+t)q_2.
\]
Thus, 
\[
        B_1B_1 1=(1+t)B_2 1.
\]
Applying the linear operator \(B_2\) to both sides would imply
\[
        Q^-_{(2,1,1)}=(1+t)Q^-_{(2,2)}.
\]
We now check that this consequence is false.  The raising-operator formula gives
\begin{align*}
        Q^-_{(2,2)}
        &=
        q_2^2+(t-1)q_3q_1+(t^2-t)q_4,\\
        Q^-_{(2,1,1)}
        &=
        q_2q_1^2+(t-1)q_2^2+(t^2-1)q_3q_1
        +(1-t-t^2+t^3)q_4.
\end{align*}
Subtracting \((1+t)Q^-_{(2,2)}\) from \(Q^-_{(2,1,1)}\) and using
\(q_1^2=2q_2\), we obtain
\[
        Q^-_{(2,1,1)}-(1+t)Q^-_{(2,2)}
        =
        (1-t^2)q_4.
\]
Finally, using
\[
q_1=2p_1,\quad q_2=2p_1^2,\quad
q_3=\frac{4}{3}p_1^3+\frac{2}{3}p_3,\quad
q_4=\frac{2}{3}p_1^4+\frac{4}{3}p_1p_3,
\]
we obtain
\[
        Q^-_{(2,1,1)}-(1+t)Q^-_{(2,2)}
        =
        (1-t^2)q_4
        =
        (1-t^2)
        \left(\frac{2}{3}p_1^4+\frac{4}{3}p_1p_3\right),
\]
which is nonzero in \(\Gamma=\mathbb Q(t)[p_1,p_3,p_5,\ldots]\).  This
contradiction proves the claim.
\end{proof}

\subsection{Application: a new iteration}

We next apply the vertex operator realization to the spin Kostka polynomials.  The first
step is an inverse Pieri rule for \(Q^-_\mu(X;t)\), and the second step is to
move the factor \(q_r\) to the Schur \(Q\)-side by using the adjoint form of the
Schur \(Q\)-Pieri rule.

\begin{proposition}[Inverse Pieri rule for spin Hall--Littlewood functions]
\label{prop:spin-HL-inverse-pieri}
For every partition \(\mu\), the spin Hall--Littlewood functions satisfy
\begin{equation}\label{eq:spin-HL-inverse-pieri}
        Q^-_\mu(X;t)
        =
        \sum_{\nu\subseteq\mu^{[1]}}
        Q_{\mu^{[1]}/\nu}[-1;t]\,
        q_{|\mu|-|\nu|}(X)\,
        Q^-_\nu(X;t),
\end{equation}
where \(q_r(X)=Q_{(r)}(X)\) is the one-row Schur \(Q\)-function.
\end{proposition}

\begin{proof}
For \(\mu=\emptyset\), the formula reduces to \(1=1\).  Hence assume
\(\mu\ne\emptyset\).
Let
\[
        \tau:\Lambda\longrightarrow\Lambda,
        \qquad
        \tau(F[X])=F\!\left[\frac{X}{1-t}\right].
\]
Thus \(Q'_\alpha=\tau(Q_\alpha)\). Recall that the transformed vertex operator for Hall–Littlewood func-
tions is
\[
        \widetilde H(z)
        =
        \tau H(z)\tau^{-1}
        =
        \exp\left(\sum_{r\ge1}\frac{p_rz^r}{r}\right)
        \exp\left(-\sum_{r\ge1}(1-t^r)
        \frac{\partial}{\partial p_r}z^{-r}\right)
        =
        \sum_{n\in\mathbb Z}\widetilde H_nz^n,
\]
and that
\[
        Q'_\mu(X;t)
        =
        \widetilde H_{\mu_1}Q'_{\mu^{[1]}}(X;t).
\]

Write
\[
        h(z)
        :=
        \exp\left(\sum_{r\ge1}\frac{p_rz^r}{r}\right)
        =
        \sum_{a\ge0}h_a(X)z^a
\]
and
\[
        \mathcal D(z)
        :=
        \exp\left(-\sum_{r\ge1}(1-t^r)
        \frac{\partial}{\partial p_r}z^{-r}\right)
        =
        \sum_{k\ge0}\mathcal D_kz^{-k}.
\]
Then
\[
        \widetilde H(z)=h(z)\mathcal D(z),
        \qquad
        \widetilde H_n
        =
        \sum_{k\ge0}h_{n+k}(X)\mathcal D_k.
\]

We now compute \(\mathcal D_k\) on the transformed Hall--Littlewood basis.  Recall
that
\[
        Q_{(r)}(X;t)=h_r[(1-t)X].
\]
With respect to the \(t\)-Hall inner product \(\langle\ ,\ \rangle_t\),
multiplication by
\(Q_{(k)}[-X;t]\) has adjoint given by the coefficient of \(z^{-k}\)
in
\[
        \exp\left(-\sum_{r\ge1}\frac{\partial}{\partial p_r}z^{-r}\right).
\]
Indeed,
\[
        \sum_{k\ge0}Q_{(k)}[-X;t]z^k
        =
        \exp\left(-\sum_{r\ge1}\frac{1-t^r}{r}p_rz^r\right),
\]
and the Hall--Littlewood adjoint of \(p_r\) is
\[
        p_r^*=\frac{r}{1-t^r}\frac{\partial}{\partial p_r}.
\]

We use the following \emph{Hall--Littlewood skew evaluation identity}.  It is the dual
form of the multiparameter Murnaghan--Nakayama rule, specialized to \(q=0\) and
to the virtual alphabet \(-1\):
\begin{equation}\label{eq:annihilation-HL-dual-MN}
        \bigl(Q_{(k)}[-X;t]\bigr)^*
        Q_\alpha(X;t)
        =
        \sum_{\substack{\rho\subseteq\alpha\\ |\alpha|-|\rho|=k}}
        Q_{\alpha/\rho}[-1;t]\,
        Q_\rho(X;t).
\end{equation}
Equivalently, this is the \(q=0\) specialization of the dual multiparameter rule
\[
        g_k^\perp((a-b)X;q,t)Q_\alpha(X;q,t)
        =
        \sum_\rho Q_{\alpha/\rho}(a-b;q,t)Q_\rho(X;q,t)
\]
with \(a-b=-1\); compare \cite[Eq.~(3.7)]{JL24}.

Conjugating \eqref{eq:annihilation-HL-dual-MN} by \(\tau\) gives
\begin{equation}\label{eq:Dk-on-transformed-HL}
        \mathcal D_k Q'_\alpha(X;t)
        =
        \sum_{\substack{\rho\subseteq\alpha\\ |\alpha|-|\rho|=k}}
        Q_{\alpha/\rho}[-1;t]\,
        Q'_\rho(X;t).
\end{equation}
Here we used
\[
        \tau\frac{\partial}{\partial p_r}\tau^{-1}
        =
        (1-t^r)\frac{\partial}{\partial p_r},
\]
so that
\[
        \tau
        \exp\left(-\sum_{r\ge1}
        \frac{\partial}{\partial p_r}z^{-r}\right)
        \tau^{-1}
        =
        \mathcal D(z).
\]

Finally apply the spin homomorphism \(\sh\).  Since
\[
        \sh(Q'_\alpha)=Q^-_\alpha
\]
for every partition \(\alpha\), it remains only to compute \(\sh(h_r)\).  We have
\[
        \sum_{r\ge0}\sh(h_r)z^r
        =
        \sh\left(
        \exp\left(\sum_{r\ge1}\frac{p_rz^r}{r}\right)
        \right)
        =
        \exp\left(
        2\sum_{\substack{r\ge1\\ r\ \mathrm{odd}}}
        \frac{p_rz^r}{r}
        \right)
        =
        \sum_{r\ge0}Q_{(r)}(X)z^r.
\]
Thus
\[
        \sh(h_r)=q_r=Q_{(r)}(X).
\]
Because \(Q_{\mu^{[1]}/\nu}[-1;t]\) is a scalar in \(\mathbb Q(t)\), applying
\(\sh\) to the mode decomposition of \(\widetilde H_{\mu_1}\) and using
\eqref{eq:Dk-on-transformed-HL} gives
\begin{align*}
        Q^-_\mu(X;t)
        &=
        \sum_{k\ge0}
        q_{\mu_1+k}(X)\,
        \sh\!\left(\mathcal D_k Q'_{\mu^{[1]}}(X;t)\right)                      \\
        &=
        \sum_{k\ge0}
        q_{\mu_1+k}(X)
        \sum_{\substack{\nu\subseteq\mu^{[1]}\\ |\mu^{[1]}|-|\nu|=k}}
        Q_{\mu^{[1]}/\nu}[-1;t]\,
        Q^-_\nu(X;t)                                                            \\
        &=
        \sum_{\nu\subseteq\mu^{[1]}}
        Q_{\mu^{[1]}/\nu}[-1;t]\,
        q_{|\mu|-|\nu|}(X)\,
        Q^-_\nu(X;t),
\end{align*}
which is \eqref{eq:spin-HL-inverse-pieri}.
\end{proof}

We record the scalar in \eqref{eq:spin-HL-inverse-pieri} in the compact form of
\cite[Eq.~(4.2)]{JL24}.  For partitions \(\nu\subseteq\lambda\), put
\begin{equation}\label{eq:HL-skew-minus-one-coefficient}
        \mathcal C_{\lambda/\nu}(t):=Q_{\lambda/\nu}[-1;t].
\end{equation}
Let \(m_j(\alpha)=\alpha'_j-\alpha'_{j+1}\) be the multiplicity of the part
\(j\) in a partition \(\alpha\), and set
\[
        a_j(\lambda,\nu)
        =
        \lambda'_j-\max(\nu'_j,\lambda'_{j+1}).
\]
Then
\begin{equation}\label{eq:compact-HL-skew-minus-one}
        \mathcal C_{\lambda/\nu}(t)
        =
        t^{|\lambda|-|\nu|}
        \prod_{j\ge1}
        \left(
        \sum_{k=0}^{a_j(\lambda,\nu)}
        (-t)^{-k}
        t^{\binom{\lambda'_j-\nu'_j-k}{2}}
        \qbinomial{m_j(\lambda)}{k}_{t}
        \qbinomial{\lambda'_j-\nu'_{j+1}-k}{m_j(\nu)}_{t}
        \right).
\end{equation}
Here \(\qbinomial{A}{B}_{t}\) denotes the \emph{Gaussian \(t\)-binomial coefficient},
and the product is finite because all but finitely many factors are \(1\).

\begin{lemma}[Dual Schur \(Q\)-Pieri rule]
\label{lem:dual-schur-Q-pieri}
Let \(q_r^{\perp_{\mathrm{sp}}}\) be the \emph{adjoint} of multiplication by
\(q_r=Q_{(r)}\) with respect to the spin inner product
\(\langle\ ,\ \rangle_{\mathrm{sp}}\).  Then, for every strict partition
\(\xi\),
\begin{equation}\label{eq:dual-schur-Q-pieri}
        q_r^{\perp_{\mathrm{sp}}}Q_\xi(X)
        =
        \sum_{\substack{\eta\in\SP,\ \eta\subseteq\xi\\
        |\xi|-|\eta|=r\\
        \xi/\eta\text{ is a shifted horizontal strip}}}
        2^{N(\xi/\eta)}Q_\eta(X).
\end{equation}
\end{lemma}

\begin{proof}
The Schur \(P\)-Pieri rule gives
\[
        q_r(X)P_\eta(X)
        =
        \sum_{\substack{\xi\in\SP,\ \eta\subseteq\xi\\
        |\xi|-|\eta|=r\\
        \xi/\eta\text{ is a shifted horizontal strip}}}
        2^{N(\xi/\eta)}P_\xi(X);
\]
see \cite[Chapter III, (8.15)]{Mac95}.  Since
\[
        \langle P_\eta,Q_\xi\rangle_{\mathrm{sp}}=\delta_{\eta\xi},
\]
taking the adjoint gives \eqref{eq:dual-schur-Q-pieri}.
\end{proof}

\begin{theorem}[Iteration for spin Kostka polynomials]
\label{thm:spin-kostka-iteration}
Let \(\mu\ne\emptyset\) be a partition and let \(\xi\in\SP\) satisfy
\(|\xi|=|\mu|\).  Then
\begin{equation}\label{eq:spin-kostka-iteration}
        K^-_{\xi\mu}(t)
        =
        \sum_{\nu\subseteq\mu^{[1]}}
        \mathcal C_{\mu^{[1]}/\nu}(t)
        \sum_{\substack{\eta\in\SP,\ \eta\subseteq\xi\\
        |\xi|-|\eta|=|\mu|-|\nu|\\
        \xi/\eta\text{ is a shifted horizontal strip}}}
        2^{N(\xi/\eta)}K^-_{\eta\nu}(t).
\end{equation}
Together with \(K^-_{\emptyset,\emptyset}(t)=1\), and
\(K^-_{\xi\mu}(t)=0\) when \(|\xi|\ne|\mu|\), this determines the spin Kostka
polynomials recursively.
\end{theorem}

\begin{proof}
By \eqref{eq:spin-HL-definition} and the orthogonality relation
\eqref{eq:schur-Q-orthogonality},
\[
        K^-_{\xi\mu}(t)
        =
        \left\langle Q^-_\mu(X;t),Q_\xi(X)\right\rangle_{\mathrm{sp}}.
\]
Combining this inner-product expression with the inverse Pieri rule
\eqref{eq:spin-HL-inverse-pieri} gives
\[
        K^-_{\xi\mu}(t)
        =
        \sum_{\nu\subseteq\mu^{[1]}}
        \mathcal C_{\mu^{[1]}/\nu}(t)\,
        \left\langle
        q_{|\mu|-|\nu|}(X)Q^-_\nu(X;t),Q_\xi(X)
        \right\rangle_{\mathrm{sp}}.
\]
Move the factor \(q_{|\mu|-|\nu|}\) to the second argument and apply
Lemma~\ref{lem:dual-schur-Q-pieri}.  This gives
\[
        \left\langle
        q_{|\mu|-|\nu|}Q^-_\nu,Q_\xi
        \right\rangle_{\mathrm{sp}}
        =
        \sum_{\substack{\eta\in\SP,\ \eta\subseteq\xi\\
        |\xi|-|\eta|=|\mu|-|\nu|\\
        \xi/\eta\text{ is a shifted horizontal strip}}}
        2^{N(\xi/\eta)}
        \left\langle Q^-_\nu,Q_\eta\right\rangle_{\mathrm{sp}}.
\]
Applying the same inner-product expression to
\(\left\langle Q^-_\nu,Q_\eta\right\rangle_{\mathrm{sp}}\) yields
\eqref{eq:spin-kostka-iteration}.  Since every \(\nu\subseteq\mu^{[1]}\) has
\(|\nu|<|\mu|\), the formula is triangular in the size of \(\mu\).
\end{proof}

\begin{remark}
\label{rem:new-iteration-comparison}
Theorem~\ref{thm:spin-kostka-iteration} is a new iteration in comparison
with the one in \cite[Theorem~3.5]{JL23}.  The earlier
formula is a signed sum over a deleted part of \(\xi\), a shifted horizontal strip
\(\tau\), and an intermediate partition \(\lambda\), with straightening
constants \(B(\lambda,\mu^{[1]}-\tau)\) in the coefficients.  In the present
formula the two sides are separated: the \(\mu\)-side contributes the explicit
factor \(\mathcal C_{\mu^{[1]}/\nu}(t)\), while the \(\xi\)-side contributes
only \(2^{N(\xi/\eta)}\).  Thus no auxiliary straightening coefficient has to
be computed, which is precisely the advantage of the new vertex operator
realization of the spin Hall--Littlewood functions.
\end{remark}

We now spell out the fully iterated form of
Theorem~\ref{thm:spin-kostka-iteration}.  Let \(\mu\) be a partition of length
\(\ell\).  A \emph{GT-pattern of type \(\mu\)} is an inverted triangular array
\[
G=
\begin{array}{ccccccccc}
\nu^{(\ell)}_1 && \nu^{(\ell)}_2 && \cdots &&
        \nu^{(\ell)}_{\ell-1} && \nu^{(\ell)}_\ell\\
& \nu^{(\ell-1)}_1 && \nu^{(\ell-1)}_2 && \cdots &&
        \nu^{(\ell-1)}_{\ell-1} &\\
&& \cdots && \cdots && \cdots &&\\
&&& \nu^{(2)}_1 && \nu^{(2)}_2 &&&\\
&&&& \nu^{(1)}_1 &&&&
\end{array}
\]
with top row \(\nu^{(\ell)}=\mu\).  We put \(\nu^{(0)}=\emptyset\), and we
regard each row \(\nu^{(i)}=(\nu^{(i)}_1,\ldots,\nu^{(i)}_i)\) as a partition,
allowing trailing zeroes if needed.  Thus the rows are weakly decreasing.  We
also require the southwest--northeast diagonals to be weakly decreasing when read
from northeast to southwest:
\[
        \nu^{(i)}_{j+1}\ge \nu^{(i-1)}_j
        \qquad (1\le j<i\le \ell).
\]
Equivalently, \(\nu^{(i-1)}\subseteq(\nu^{(i)})^{[1]}\) for all \(i\).  Let
\(\mathsf{GT}(\mu)\) denote the set of these patterns, and set
\[
        d_i(G)=|\nu^{(i)}|-|\nu^{(i-1)}|,
        \qquad
        \mathbf d(G)=(d_1(G),\ldots,d_\ell(G)).
\]

For a weak composition \(\mathbf d=(d_1,\ldots,d_\ell)\), let
\(\ShTab^{Q}(\xi,\mathbf d)\) be the set of \emph{\(Q\)-marked shifted
semistandard tableaux} of shape \(\xi\) and content \(\mathbf d\).  By this we
mean shifted semistandard tableaux with the same row and column rules as in
Section~\ref{sec:preliminaries}, but with diagonal entries allowed to be primed.
Equivalently, such a tableau consists of a chain of strict partitions
\[
        T=(\xi^{(0)},\xi^{(1)},\ldots,\xi^{(\ell)})
\]
such that \(\xi^{(0)}=\emptyset\), \(\xi^{(\ell)}=\xi\),
\(|\xi^{(i)}|-|\xi^{(i-1)}|=d_i\), and
\(\xi^{(i)}/\xi^{(i-1)}\) is a shifted horizontal strip for every \(i\), together
with the usual admissible \(Q\)-markings on each layer.  Equivalently, for each
connected component of the shifted strip
\((\xi^{(i)})^*/(\xi^{(i-1)})^*\), there is one free prime/unprime choice, while
the remaining markings are forced by the row and column rules.

\begin{corollary}[Iterated GT--tableau expansion]
\label{cor:GT-shifted-tableau-expansion}
With the notation above, for \(\xi\in\SP\) and \(|\xi|=|\mu|\), one has
\begin{equation}\label{eq:GT-shifted-tableau-expansion}
        K^-_{\xi\mu}(t)
        =
        \sum_{G\in\mathsf{GT}(\mu)}
        \sum_{A\in\ShTab^{Q}(\xi,\mathbf d(G))}
        \left(
        \prod_{i=1}^{\ell}
        \mathcal C_{(\nu^{(i)})^{[1]}/\nu^{(i-1)}}(t)
        \right).
\end{equation}
Here \(\nu^{(i)}\) denotes the \(i\)th row partition of \(G\).
\end{corollary}

\begin{proof}
Iterate Theorem~\ref{thm:spin-kostka-iteration}.  At the \(i\)th step the
\(\mu\)-side records the choice
\[
        \nu^{(i-1)}\subseteq(\nu^{(i)})^{[1]},
\]
contributing
\[
        \mathcal C_{(\nu^{(i)})^{[1]}/\nu^{(i-1)}}(t).
\]
On the \(\xi\)-side one records a shifted horizontal strip
\(\xi^{(i)}/\xi^{(i-1)}\) of the same size \(d_i(G)\), contributing
\[
        2^{N(\xi^{(i)}/\xi^{(i-1)})}.
\]
This factor is the number of admissible prime-marking choices on the connected
components of that strip, with diagonal primes allowed.  More precisely, each
connected component of the shifted strip contributes one free prime/unprime
choice, while the remaining markings are forced by the row and column rules.
Multiplying these choices over all steps gives precisely the summation over
\(\ShTab^{Q}(\xi,\mathbf d(G))\).  The terminal value
\(K^-_{\emptyset,\emptyset}(t)=1\) then gives
\eqref{eq:GT-shifted-tableau-expansion}.
\end{proof}

\begin{corollary}[Dominance order]
\label{cor:dominance-order}
Let \(\xi\in\SP\) and \(\mu\in\Par\) be partitions of \(n\).  Then
\[
        K^-_{\xi\mu}(t)=0
        \qquad\text{unless}\qquad
        \xi\ge\mu
\]
in dominance order.
\end{corollary}

\begin{proof}
The claim is immediate for \(n=0\), so assume \(n>0\) and put
\(\ell=\ell(\mu)\).  Consider a pair occurring in
\eqref{eq:GT-shifted-tableau-expansion},
\[
        G\in\mathsf{GT}(\mu),
        \qquad
        A\in\ShTab^Q(\xi,\mathbf d(G)).
\]
For \(1\le r\le\ell\), set
\[
        D_r
        :=\sum_{i=\ell-r+1}^{\ell}d_i(G)
        =n-|\nu^{(\ell-r)}|.
\]
Iterating the diagonal inequalities in \(G\) gives
\(\nu^{(\ell-r)}_j\le\mu_{j+r}\).  Hence
\[
        D_r
        \ge n-\sum_{j>r}\mu_j
        =\sum_{j=1}^{r}\mu_j.
\]

Now use the horizontal-strip chain associated with \(A\).  Its last \(r\)
layers contain \(D_r\) cells altogether.  Each layer contains at most one cell
in each ordinary column, so their union contains at most \(r\) cells in each
column.  Therefore
\[
        D_r
        \le\sum_{c\ge1}\min\{r,\xi'_c\}
        =\sum_{j=1}^{r}\xi_j.
\]
Combining these two inequalities gives
\[
        \sum_{j=1}^{r}\mu_j
        \le
        \sum_{j=1}^{r}\xi_j
        \qquad(1\le r\le\ell).
\]
For \(r=\ell\), this also shows that \(\ell(\xi)\le\ell\); hence the remaining
dominance inequalities are automatic.  Thus every pair \((G,A)\) occurring in
\eqref{eq:GT-shifted-tableau-expansion} satisfies \(\xi\ge\mu\).  If
\(\xi\not\ge\mu\), all of its inner tableau sums are therefore empty, and the
same formula gives \(K^-_{\xi\mu}(t)=0\).
\end{proof}

Wan and Wang originally proved this vanishing in
\cite[Theorem~A(1)]{WW13} by combining their Proposition~2.5 and Lemma~2.6
with the classical dominance property of ordinary Kostka polynomials.

\begin{example}[One-row and one-column specializations]
\label{ex:one-row-one-column}
The iteration in Theorem~\ref{thm:spin-kostka-iteration} quickly recovers the
two one-sided formulas in \cite[Theorem~A]{WW13}.  First let
\(\mu\ne\emptyset\) be a partition of \(n\), and put
\[
        F(\rho)=
        t^{n(\rho)}
        \prod_{i=1}^{\ell(\rho)}(1+t^{1-i}).
\]
Since \(n(\mu)=|\mu^{[1]}|+n(\mu^{[1]})\) and
\(\ell(\mu)=\ell(\mu^{[1]})+1\), equations
\eqref{eq:HL-skew-sum-rule}, \eqref{eq:HL-epsilon-specialization}, and
\eqref{eq:HL-shifted-epsilon-specialization} give
\begin{align*}
 F(\mu)
 &=2Q_{\mu^{[1]}}\!\left[\frac{t-\epsilon}{1-t};t\right]
 =2Q_{\mu^{[1]}}\!\left[-1+\frac{1-\epsilon}{1-t};t\right]\\
 &=2\sum_{\nu\subseteq\mu^{[1]}}
 Q_{\mu^{[1]}/\nu}[-1;t]\,
 Q_\nu\!\left[\frac{1-\epsilon}{1-t};t\right]\\
 &=2\sum_{\nu\subseteq\mu^{[1]}}
 \mathcal C_{\mu^{[1]}/\nu}(t)F(\nu).
\end{align*}
On the other hand, when \(\xi=(n)\), the only strict partition
\(\eta\subseteq(n)\) with \(|\eta|=|\nu|\) is \(\eta=(|\nu|)\), and the strip
\((n)/(|\nu|)\) is nonempty and connected.  Hence
Theorem~\ref{thm:spin-kostka-iteration} gives the same recursion for
\(K^-_{(n)\mu}(t)\), with the same initial value
\(K^-_{\emptyset,\emptyset}(t)=1\).  Therefore
\begin{equation}\label{eq:WW-row-specialization}
        K^-_{(n)\mu}(t)
        =
        t^{n(\mu)}
        \prod_{i=1}^{\ell(\mu)}(1+t^{1-i}).
\end{equation}

Now let \(\xi\in\SP\) be a strict partition of \(n\) and put
\(\mathbb A=1/(1-t)\).  For \(\mu=(1^n)\), the possible partitions
\(\nu\subseteq\mu^{[1]}\) are exactly \((1^k)\), \(0\le k\le n-1\).  By
\eqref{eq:HL-column-minus-one}, Theorem~\ref{thm:spin-kostka-iteration}
becomes
\[
        K^-_{\xi,(1^n)}(t)
        =
        \sum_{k=0}^{n-1}
        (-1)^{n-1-k}\frac{(t;t)_{n-1}}{(t;t)_k}
        \sum_{\substack{\eta\in\SP,\ |\eta|=k,\ \eta\subseteq\xi\\
        \xi/\eta\text{ is a shifted horizontal strip}}}
        2^{N(\xi/\eta)}K^-_{\eta,(1^k)}(t).
\]
Meanwhile \eqref{eq:schur-Q-skew-sum-rule} and
\eqref{eq:schur-Q-minus-one-horizontal} give
\[
        \sum_{k=0}^{n-1}
        (-1)^{n-1-k}
        \sum_{\substack{\eta\in\SP,\ |\eta|=k,\ \eta\subseteq\xi\\
        \xi/\eta\text{ is a shifted horizontal strip}}}
        2^{N(\xi/\eta)}Q_\eta[\mathbb A]
        =
        Q_\xi[\mathbb A]-Q_\xi[\mathbb A-1].
\]
Since \(\mathbb A-1=t\mathbb A\), the right-hand side is
\((1-t^n)Q_\xi[\mathbb A]\).  Thus
\((t;t)_nQ_\xi[\mathbb A]\) satisfies the same recursion and initial value, and hence
\[
        K^-_{\xi,(1^n)}(t)
        =
        (t;t)_nQ_\xi\!\left[\frac1{1-t}\right].
\]
Using the principal specialization \eqref{eq:schur-Q-principal-specialization}
then gives
\begin{equation}\label{eq:WW-column-specialization}
        K^-_{\xi,(1^n)}(t)
        =
        \frac{
        t^{n(\xi)}
        (1-t)(1-t^2)\cdots(1-t^n)
        \prod_{(i,j)\in\xi^*}(1+t^{j-i})
        }{
        \prod_{(i,j)\in\xi^*}(1-t^{h^*_{ij}})
        }.
\end{equation}
\end{example}

\section{Spin charge formulas}
\label{sec:spin-charge}

This section applies the Schur-to-\(Q\) transfer under \(\sh\) to the ordinary
Lascoux--Sch\"utzenberger charge formula.  After proving the general transfer,
we identify the resulting data with \(Q\)-marked shifted tableaux and obtain
the spin charge formula.  We then derive its direct double-reading form and
apply the statistic to reciprocity and to the two-parameter cases at the end of
the section.

\subsection{The Schur-to-\(Q\) transfer under \(\mathsf{sh}\)}
\label{subsec:shiftification-transfer}

We begin with the general Schur-to-\(Q\) transfer.  Fix, for each
\(\xi\in\SP_n\), one standard shifted tableau
\[
        U_\xi\in\ShSYT(\xi).
\]
For an ordinary partition \(\lambda\vdash n\), set
\begin{equation}\label{eq:rectification-class}
        \mathcal R_{\xi\lambda}
        :=
        \{V\in\SYT(\lambda)\mid
        \operatorname{rect}_{\mathrm{sh}}(V)=U_\xi\},
        \qquad
        g_{\xi\lambda}:=|\mathcal R_{\xi\lambda}|.
\end{equation}
By Stembridge's Schur expansion of Schur \(P\)-functions \cite{Ste89}, in the
form recalled by Serrano \cite[Theorem~1.23 and Corollary~1.24]{Ser10},
\begin{equation}\label{eq:stembridge-P-expansion}
        P_\xi=\sum_{\lambda\vdash n}g_{\xi\lambda}s_\lambda.
\end{equation}
Since the Schur expansion \eqref{eq:stembridge-P-expansion} is independent of
the chosen \(U_\xi\), the integers \(g_{\xi\lambda}\) are independent of that
choice.  Moreover, \cite[Lemma~2.6]{WW13} gives
\begin{equation}\label{eq:g-triangularity}
        g_{\xi\lambda}=0\quad\text{unless }\xi\ge\lambda,
        \qquad g_{\xi\xi}=1.
\end{equation}

\begin{lemma}[Adjointness of the spin homomorphism]
\label{lem:sh-adjointness}
For \(f\in\Lambda\) and \(G\in\Gamma\),
\begin{equation}\label{eq:sh-adjointness}
        \langle \sh(f),G\rangle_{\mathrm{sp}}
        =
        \langle f,G\rangle,
\end{equation}
where the pairing on the right is the Hall inner product.
\end{lemma}

\begin{proof}
It is enough to check \eqref{eq:sh-adjointness} on power sums.  If
\(\rho\in\OP\), then
\[
        \sh(p_\rho)=2^{\ell(\rho)}p_\rho.
\]
Hence, for \(\rho,\sigma\in\OP\),
\[
        \langle \sh(p_\rho),p_\sigma\rangle_{\mathrm{sp}}
        =
        2^{\ell(\rho)}
        2^{-\ell(\rho)}z_\rho\delta_{\rho\sigma}
        =
        z_\rho\delta_{\rho\sigma}
        =
        \langle p_\rho,p_\sigma\rangle.
\]
If a partition \(\alpha\) has an even part, then \(\sh(p_\alpha)=0\), while
\(\langle p_\alpha,p_\sigma\rangle=0\) for every \(\sigma\in\OP\).  This proves
the identity by linearity.
\end{proof}

\begin{proposition}[Graded Schur-to-\(Q\) transfer]
\label{prop:graded-sh-transfer}
Let
\[
        F(X;\mathbf u)=\sum_{\lambda\vdash n}
        f_\lambda(\mathbf u)s_\lambda(X)
\]
be homogeneous of degree \(n\), with coefficients in a commutative
\(\mathbb Q(t)\)-algebra.  Then
\begin{equation}\label{eq:graded-sh-transfer}
        \sh(F)
        =
        \sum_{\xi\in\SP_n}
        f^-_\xi(\mathbf u)Q_\xi(X),
        \qquad
        f^-_\xi(\mathbf u)
        =
        \sum_{\lambda\vdash n}
        g_{\xi\lambda}f_\lambda(\mathbf u).
\end{equation}
In particular, if
\[
        f_\lambda(\mathbf u)=
        \sum_{\mathbf d}c_{\lambda,\mathbf d}\mathbf u^{\mathbf d},
\]
then
\begin{equation}\label{eq:graded-sh-transfer-coefficients}
        [\mathbf u^{\mathbf d}Q_\xi]\sh(F)
        =
        \sum_{\lambda\vdash n}g_{\xi\lambda}c_{\lambda,\mathbf d}.
\end{equation}
Thus \(\sh\) preserves the grading parameters and redistributes the
Schur coefficients according to shifted rectification.
\end{proposition}

\begin{proof}
First we compute \(\sh(s_\lambda)\).  Write
\[
        \sh(s_\lambda)=\sum_{\xi\in\SP_n}a_{\xi\lambda}Q_\xi.
\]
Since
\[
        \langle Q_\xi,Q_\eta\rangle_{\mathrm{sp}}
        =
        2^{\ell(\xi)}\delta_{\xi\eta},
\]
Lemma~\ref{lem:sh-adjointness} gives
\[
        a_{\xi\lambda}
        =
        2^{-\ell(\xi)}
        \langle \sh(s_\lambda),Q_\xi\rangle_{\mathrm{sp}}
        =
        2^{-\ell(\xi)}
        \langle s_\lambda,Q_\xi\rangle.
\]
Using \(Q_\xi=2^{\ell(\xi)}P_\xi\) and
\eqref{eq:stembridge-P-expansion}, we get
\[
        a_{\xi\lambda}
        =
        \langle s_\lambda,P_\xi\rangle
        =
        g_{\xi\lambda}.
\]
Therefore
\begin{equation}\label{eq:sh-on-Schur}
        \sh(s_\lambda)=
        \sum_{\xi\in\SP_n}g_{\xi\lambda}Q_\xi.
\end{equation}
Applying \eqref{eq:sh-on-Schur} term by term to the Schur expansion of \(F\)
proves \eqref{eq:graded-sh-transfer}; the coefficient statement
\eqref{eq:graded-sh-transfer-coefficients} follows immediately.
\end{proof}

The preceding proposition has a direct combinatorial reading.  Suppose that
\[
        f_\lambda(\mathbf u)
        =
        \sum_{B\in\mathcal B_\lambda}
        \mathbf u^{\operatorname{stat}(B)}
\]
is a Schur-side combinatorial model.  Then the coefficient of \(Q_\xi\) in
\(\sh(F)\) is generated by
\[
        \mathcal B^-_\xi
        :=
        \bigsqcup_{\lambda\vdash n}
        \mathcal B_\lambda\times\mathcal R_{\xi\lambda},
        \qquad
        \operatorname{stat}^-(B,V)=\operatorname{stat}(B).
\]
Thus \(\operatorname{stat}^-\) is inherited from the first component \(B\),
while \(V\) records the shifted rectification datum.

When passing from the Schur \(Q\)-coefficient to the Schur \(P\)-normalized
coefficient, one usually wants
\[
        \widetilde f^-_\xi(\mathbf u):=
        2^{\ell(\xi)}f^-_\xi(\mathbf u).
\]
This factor also has a tableau meaning: it is represented by independent
markings of the diagonal cells.  More precisely, if \(D(\xi)\) is the main
diagonal, then \(\widetilde f^-_\xi\) is generated by
\[
        \widetilde{\mathcal B}^-_\xi
        :=
        \bigsqcup_{\lambda\vdash n}
        \mathcal B_\lambda\times\mathcal R_{\xi\lambda}
        \times\{\pm\}^{D(\xi)},
        \qquad
        \operatorname{stat}^-(B,V,\varepsilon)=\operatorname{stat}(B).
\]
Again the diagonal sign vector only labels copies and does not change the
statistic.

\subsection{Application to spin Kostka polynomials}
\label{subsec:spin-charge-formula}

Recall from
Section~\ref{sec:preliminaries} that the marked alphabet is
\(X'=\{1'<1<2'<2<3'<3<\cdots\}\), and that
\(\ShTab^0(\xi,\mu)\) denotes the set of shifted semistandard tableaux of strict
shape \(\xi\) and content \(\mu\) with no primed entries on the main diagonal.
We call the marked shifted tableaux of \cite[Section~2.2]{WW13} with diagonal
markings allowed \emph{\(Q\)-marked shifted tableaux}.  Thus
\[
        \ShTab^{Q}(\xi,\mu)
\]
denotes the tableaux satisfying the same row and column rules as
\(\ShTab^0(\xi,\mu)\), but with diagonal entries allowed to be either primed or
unprimed.  The weight counts \(a\) and \(a'\) together.

As recalled in Definition~\ref{def:mixed-insertion}, mixed insertion produces
shifted tableaux with no primed entries on the main diagonal.  Thus
\(\ShTab^{0}(\xi,\mu)\) is the subset of \(\ShTab^{Q}(\xi,\mu)\) consisting of
such tableaux.  If
\[
        D(\xi)=\{(i,i)\mid 1\le i\le \ell(\xi)\}
\]
is the \emph{diagonal} of the shifted diagram, then there is a canonical bijection
\[
        \ShTab^{0}(\xi,\mu)\times\{\pm\}^{D(\xi)}
        \longrightarrow
        \ShTab^{Q}(\xi,\mu),
        \qquad
        (S,\varepsilon)\longmapsto \varepsilon\cdot S.
\]
Here a \emph{sign vector} \(\varepsilon\in\{\pm\}^{D(\xi)}\) is a function
\(D(\xi)\to\{+,-\}\).  If the diagonal entry of \(S\) in a cell \(c\) is \(a\),
then in \(\varepsilon\cdot S\) this entry is written as
\[
        a\quad\text{if }\varepsilon(c)=+,
        \qquad
        a'\quad\text{if }\varepsilon(c)=-.
\]
Thus \(+\) means that the diagonal entry remains unprimed, while \(-\) means
that a prime is added.  This operation changes neither the absolute values of
the entries nor the weight, and its inverse recovers \(\varepsilon(c)\) by
checking whether the diagonal entry of the resulting tableau is unprimed or
primed.

This operation is well defined.  Suppose first that a diagonal entry \(a\) in
\(S\in\ShTab^0(\xi,\mu)\) is changed to \(a'\).  Since the diagonal cell is the
first cell in its shifted row, decreasing \(a\) to \(a'\) cannot violate weak
increase along the row.  Moreover, no entry to the right can be \(a'\), because
in \(S\) all entries to the right were weakly larger than \(a\).  For the column
condition, the only possible neighboring cells are above the diagonal cell; an
entry above cannot be \(a\), since unprimed letters are strictly increasing down
columns and the diagonal entry of \(S\) was \(a\).  Thus after replacing \(a\)
by \(a'\), weak increase down the column is still preserved.

Conversely, replacing a diagonal \(a'\) by \(a\) cannot violate the column
condition, since there is no cell below a diagonal cell in a shifted diagram and
every entry above it was already at most \(a'\).  For the row condition, the
only possible obstruction would be an entry \(a'\) to the right of the diagonal
cell, since there is no letter strictly between \(a'\) and \(a\).  But such an
entry cannot occur in the original \(Q\)-marked tableau, because primed letters
are strictly increasing along rows and the diagonal entry was already \(a'\).
Hence replacing \(a'\) by \(a\) preserves weak increase along the row.  This is
precisely the usual
\(Q/P\)-distinction: \(Q_\xi\) allows arbitrary diagonal markings, while
\(P_\xi\) fixes them unprimed \cite[Section 1.3]{Ser10}.

Let \(\mu\) be a partition.  For \(A\in\ShTab^{Q}(\xi,\mu)\), let
\(A^{\flat}\in\ShTab^{0}(\xi,\mu)\) be the
tableau obtained by unpriming all diagonal entries of \(A\).  Let
\(P_{\mathrm{mix}}(w)\) denote the mixed insertion tableau of a word \(w\), and
let \(P_{\mathrm{RSK}}(w)\) denote its ordinary RSK insertion tableau.  Choose
any word \(w_A\) such that
\[
        P_{\mathrm{mix}}(w_A)=A^\flat.
\]
Such a word exists by the mixed-insertion bijection in
Definition~\ref{def:mixed-insertion}.
Define the \emph{spin charge} by
\[
        \spincharge(A)
        :=
        \charge\bigl(P_{\mathrm{RSK}}(w_A)\bigr),
\]
where \(\charge\) is the charge of an ordinary semistandard tableau in the
reading convention of Definition~\ref{def:LS-charge}.  Equivalently, if
\(A=\varepsilon\cdot S\) with
\(S\in\ShTab^0(\xi,\mu)\), then
\[
        \spincharge(A)=\spincharge(S).
\]
Here \(S\) is viewed as a \(Q\)-marked shifted tableau with all diagonal entries
unprimed.

\begin{lemma}[Well-definedness]
\label{lem:plactic-spincharge}
The statistic \(\spincharge(A)\) is independent of the choice of the word
\(w_A\).
\end{lemma}

\begin{proof}
Suppose \(w\) and \(w'\) have the same mixed insertion tableau
\(A^\flat\).  By Serrano's characterization of mixed insertion tableaux
\cite[Theorem 1.4]{Ser10}, \(w\) and \(w'\) are shifted plactic equivalent.
By Serrano's comparison between the shifted and ordinary plactic monoids
\cite[Proposition~1.8]{Ser10}, shifted plactic equivalence is a refinement of
ordinary plactic equivalence.  Hence
\(P_{\mathrm{RSK}}(w)=P_{\mathrm{RSK}}(w')\).  In particular, the ordinary charge
is independent of the choice of \(w_A\).
\end{proof}

\begin{theorem}[Spin charge formula]
\label{thm:spin-charge-formula}
For every strict partition \(\xi\) and every partition \(\mu\) with
\(|\xi|=|\mu|\),
\[
        K^-_{\xi\mu}(t)
        =
        \sum_{A\in\ShTab^{Q}(\xi,\mu)}
        t^{\spincharge(A)}.
\]
Here \(\ShTab^{Q}(\xi,\mu)\) is the set of \(Q\)-marked shifted tableaux.
\end{theorem}

\begin{proof}
Put \(n=|\xi|=|\mu|\).  We keep the fixed tableaux \(U_\xi\) and the sets
\(\mathcal R_{\xi\lambda}\) from \eqref{eq:rectification-class}.  We first use
the Schur-to-\(Q\) transfer to rewrite \(K^-_{\xi\mu}(t)\) as a generating
function over a concrete set of triples.

In the convention of Definition~\ref{def:LS-charge}, the ordinary charge formula
and the Hall duality between \(Q'_\mu\) and \(P_\mu(X;t)\) give
\[
        Q'_\mu(X;t)
        =
        \sum_{\lambda\vdash n}
        \left(
        \sum_{T\in\SSYT(\lambda,\mu)}
        t^{\charge(T)}
        \right)s_\lambda(X).
\]
Applying Proposition~\ref{prop:graded-sh-transfer} and using
\eqref{eq:spin-HL-as-sh-image} gives
\[
        Q^-_\mu(X;t)
        =
        \sum_{\xi\in\SP_n}
        \left(
        \sum_{\lambda\vdash n}
        g_{\xi\lambda}
        \sum_{T\in\SSYT(\lambda,\mu)}
        t^{\charge(T)}
        \right)Q_\xi(X).
\]
On the other hand, by Definition~\ref{def:spin-kostka-spin-HL},
\[
        Q^-_\mu(X;t)
        =
        \sum_{\xi\in\SP_n}
        2^{-\ell(\xi)}K^-_{\xi\mu}(t)Q_\xi(X).
\]
Comparing the coefficient of \(Q_\xi\) and representing the factor
\(2^{\ell(\xi)}\) by a diagonal sign vector
\(\varepsilon\in\{\pm\}^{D(\xi)}\), we obtain
\begin{equation}\label{eq:triple-generating-function}
        K^-_{\xi\mu}(t)
        =
        \sum_{(T,V,\varepsilon)\in\mathcal X_{\xi\mu}}
        t^{\charge(T)},
\end{equation}
where
\[
        \mathcal X_{\xi\mu}
        :=
        \bigsqcup_{\lambda\vdash n}
        \SSYT(\lambda,\mu)
        \times
        \mathcal R_{\xi\lambda}
        \times
        \{\pm\}^{D(\xi)}.
\]

It remains to identify the transferred indexing set \(\mathcal X_{\xi\mu}\) with
\(\ShTab^Q(\xi,\mu)\) in a way that preserves the exponent.  We define
\[
        \Theta:\mathcal X_{\xi\mu}
        \longrightarrow
        \ShTab^Q(\xi,\mu)
\]
as follows.  Take a triple
\((T,V,\varepsilon)\in\mathcal X_{\xi\mu}\), with
\(T\in\SSYT(\lambda,\mu)\) and \(V\in\mathcal R_{\xi\lambda}\).  By ordinary RSK
there is a unique word
\[
        w=\RSK^{-1}(T,V)
\]
of content \(\mu\).  Apply mixed insertion to this word:
\[
        \MI(w)=
        \bigl(P_{\mathrm{mix}}(w),Q_{\mathrm{mix}}(w)\bigr)
        =:(S,U).
\]
By Theorem~\ref{thm:serrano-comparison},
\[
        \operatorname{rect}_{\mathrm{sh}}(V)
        =
        Q_{\mathrm{mix}}(w)
        =
        U.
\]
Since \(V\in\mathcal R_{\xi\lambda}\), the left-hand side is \(U_\xi\).  Hence
\(U=U_\xi\), so \(S=P_{\mathrm{mix}}(w)\) has shifted shape \(\xi\).  Its weight
is \(\mu\), because \(w\) has content \(\mu\).  Therefore
\(S\in\ShTab^0(\xi,\mu)\), and we set
\[
        \Theta(T,V,\varepsilon)
        :=
        \varepsilon\cdot S
        \in\ShTab^Q(\xi,\mu),
\]
where \(\varepsilon\cdot S\) is the diagonal marking defined above.

The map \(\Theta\) is a bijection.  To construct its inverse, start with
\(A\in\ShTab^Q(\xi,\mu)\).  First recover the sign vector
\(\varepsilon\in\{\pm\}^{D(\xi)}\) from the diagonal priming pattern of \(A\), and
put \(S=A^\flat\in\ShTab^0(\xi,\mu)\).  Since \(S\) and \(U_\xi\) have the same
shifted shape \(\xi\), the inverse mixed-insertion correspondence gives a unique
word
\[
        w=\MI^{-1}(S,U_\xi).
\]
This word has content \(\mu\).  Apply ordinary RSK:
\[
        \RSK(w)=(T,V).
\]
Then \(T\in\SSYT(\lambda,\mu)\) and \(V\in\SYT(\lambda)\), where
\(\lambda=\operatorname{shape}(T)\).  By Theorem~\ref{thm:serrano-comparison},
\[
        \operatorname{rect}_{\mathrm{sh}}(V)
        =
        Q_{\mathrm{mix}}(w)
        =
        U_\xi.
\]
Thus \(V\in\mathcal R_{\xi\lambda}\), and
\((T,V,\varepsilon)\in\mathcal X_{\xi\mu}\).  This construction is visibly inverse
to the definition of \(\Theta\), because both ordinary RSK and mixed insertion are
bijections and because the diagonal sign vector is recovered from exactly the
same priming pattern that was used to form \(\varepsilon\cdot S\).

Finally, let
\(\Theta(T,V,\varepsilon)=\varepsilon\cdot S\) be obtained from the word
\(w=\RSK^{-1}(T,V)\).  Since \(P_{\mathrm{RSK}}(w)=T\) and
\(P_{\mathrm{mix}}(w)=S=(\varepsilon\cdot S)^\flat\), the definition of
\(\spincharge\) gives
\[
        \spincharge(\varepsilon\cdot S)
        =
        \charge(P_{\mathrm{RSK}}(w))
        =
        \charge(T).
\]
Replacing the sum in \eqref{eq:triple-generating-function} by the corresponding
sum over \(\ShTab^Q(\xi,\mu)\) under the bijection \(\Theta\) gives
\[
        K^-_{\xi\mu}(t)
        =
        \sum_{A\in\ShTab^{Q}(\xi,\mu)}t^{\spincharge(A)}.
\]
\end{proof}

\begin{corollary}[Top degree and leading coefficient]
\label{cor:spin-kostka-degree}
If \(\xi\in\SP_n\), \(\mu\in\Par_n\), and \(K^-_{\xi\mu}(t)\ne0\), then
\[
        \deg K^-_{\xi\mu}(t)=n(\mu)-n(\xi),
        \qquad
        [t^{\,n(\mu)-n(\xi)}]K^-_{\xi\mu}(t)=2^{\ell(\xi)}.
\]
\end{corollary}

\begin{proof}
By Theorem~\ref{thm:spin-charge-formula}, the coefficient of \(t^r\) in
\(K^-_{\xi\mu}(t)\) is the number of tableaux
\[
        A\in\ShTab^Q(\xi,\mu)
        \qquad\text{with}\qquad
        \spincharge(A)=r.
\]
Under the bijection used in the proof of
Theorem~\ref{thm:spin-charge-formula}, such an \(A\) corresponds to a triple
\[
        (T,V,\varepsilon),
        \qquad
        T\in\SSYT(\lambda,\mu),\quad
        V\in\mathcal R_{\xi\lambda},\quad
        \varepsilon\in\{\pm\}^{D(\xi)},
\]
and \(\spincharge(A)=\charge(T)\).  If
\(\mathcal R_{\xi\lambda}\ne\emptyset\), then
\eqref{eq:g-triangularity} gives \(\xi\ge\lambda\).  Padding both partitions
with zeros and using
\(|\xi|=|\lambda|\), we have
\[
        n(\lambda)-n(\xi)
        =
        \sum_{k\ge1}
        \left(
        \sum_{i=1}^{k}\xi_i-\sum_{i=1}^{k}\lambda_i
        \right).
\]
Every summand is nonnegative under dominance, and if
\(\xi\ne\lambda\), at least one is positive.  Hence
\(n(\lambda)\ge n(\xi)\), with equality only when
\(\lambda=\xi\).  The ordinary charge formula and the monicity of
Kostka--Foulkes polynomials imply that
\[
        \charge(T)\le n(\mu)-n(\lambda)
        \le n(\mu)-n(\xi).
\]
Thus \(\deg K^-_{\xi\mu}(t)\le n(\mu)-n(\xi)\).

It remains to count the tableaux attaining this upper bound.  Since
\(K^-_{\xi\mu}(t)\ne0\), Corollary~\ref{cor:dominance-order} gives
\(\xi\ge\mu\).  Hence \(\SSYT(\xi,\mu)\) is nonempty, and by the ordinary charge
formula the number of tableaux \(T\in\SSYT(\xi,\mu)\) with
\[
        \charge(T)=n(\mu)-n(\xi)
\]
is the leading coefficient of \(K_{\xi\mu}(t)\), namely \(1\)
\cite[Chapter III, Section 6]{Mac95}.  Any triple attaining the upper bound
must have equality \(n(\lambda)=n(\xi)\), hence \(\lambda=\xi\).  For this
shape, \(g_{\xi\xi}=1\) by \eqref{eq:g-triangularity}.
Thus there is exactly one \(V\in\mathcal R_{\xi\xi}\).  The diagonal sign vector
\(\varepsilon\in\{\pm\}^{D(\xi)}\) is arbitrary, giving \(2^{\ell(\xi)}\)
choices.  Therefore exactly \(2^{\ell(\xi)}\) tableaux in
\(\ShTab^Q(\xi,\mu)\) have spin charge \(n(\mu)-n(\xi)\), which proves both the
degree statement and the leading-coefficient statement.
\end{proof}

\subsection{A direct double-reading formula for spin charge}
\label{subsec:computation-spin-charge}

The preceding subsection defines \(\spincharge(A)\) by passing from
\(A^\flat\) to a word and then to its ordinary RSK insertion tableau.  We now
construct a word directly from \(A^\flat\) whose ordinary charge is
\(\spincharge(A)\).  This provides a more efficient way to compute the spin
charge of a given tableau.

Fix a strict partition \(\xi\) and a partition \(\mu\) with
\(|\xi|=|\mu|\).  For \(S\in\ShTab^0(\xi,\mu)\), choose any word \(w\) such
that \(P_{\mathrm{mix}}(w)=S\), and set
\begin{equation}\label{eq:def-ordinary-plactic-projection}
        \Pi_{\mathrm{ord}}(S):=P_{\mathrm{RSK}}(w).
\end{equation}
This is well defined due to the proof of
Lemma~\ref{lem:plactic-spincharge} showing that \(P_{\mathrm{RSK}}(w)\) depends
only on \(S=P_{\mathrm{mix}}(w)\), and not on the choice of \(w\).  Recall that
\(w_{\mathrm{ch}}(T)\) is the charge word from
Definition~\ref{def:LS-charge}, obtained by reading the rows of \(T\) from
top to bottom and from right to left within each row.  Consequently, for
\(A\in\ShTab^Q(\xi,\mu)\),
\begin{equation}\label{eq:spin-charge-via-ordinary-projection}
        \spincharge(A)
        =
        \charge\bigl(
        w_{\mathrm{ch}}(\Pi_{\mathrm{ord}}(A^\flat))
        \bigr).
\end{equation}

To replace the ordinary tableau in
\eqref{eq:spin-charge-via-ordinary-projection} by a direct reading word, we
use Haiman's symmetric-tableau construction.

For a letter \(a\in X'\), let \(\widehat a\) denote the letter obtained by
toggling its prime: \(\widehat i=i'\) and \(\widehat{i'}=i\).  If
\(S\in\ShTab^0(\xi,\mu)\), define the doubled filling
\(\operatorname{dbl}_{\mathrm H}(S)\) as follows, using ordinary English
coordinates, with row numbers increasing downward and column numbers
increasing to the right.  For every shifted cell
\((i,j)\in\xi^*\), place
\[
        S(i,j)\quad\text{in the ordinary cell }(i,j+1),
        \qquad
        \widehat{S(i,j)}
        \quad\text{in the ordinary cell }(j,i).
\]
Thus even a diagonal cell \((i,i)\) gives two adjacent cells,
\((i,i)\) and \((i,i+1)\).  The ambient diagram
\[
        \mathcal D_{\mathrm H}(\xi)
        :=
        \{(i,j+1),(j,i)\mid (i,j)\in\xi^*\}
\]
has \(r=\ell(\xi)\) diagonal cells.  Its \(i\)th diagonal cell has
\(\xi_i\) cells to its right and \(\xi_i-1\) cells below it.  Since \(\xi\)
is strict, these are valid arm- and leg-length sequences; thus, in Frobenius
notation,
\[
        \mathcal D_{\mathrm H}(\xi)
        =
        (\xi_1,\ldots,\xi_r\mid
         \xi_1-1,\ldots,\xi_r-1).
\]
In particular, \(\mathcal D_{\mathrm H}(\xi)\) is an ordinary Young diagram and
\[
        |\mathcal D_{\mathrm H}(\xi)|
        =
        \sum_{i=1}^{\ell(\xi)}
        \bigl(\xi_i+(\xi_i-1)+1\bigr)
        =
        2|\xi|.
\]
This is the one-column translate of the symmetric tableau corresponding to
\(S\) in Haiman's construction \cite[Definition~5.2]{Hai89}: Haiman's
symmetric pair \((i,j),(j,i-1)\) becomes \((i,j+1),(j,i)\).  In particular,
the doubled filling has \(2|\xi|\) cells.

On the entire ambient diagram \(\mathcal D_{\mathrm H}(\xi)\), delete all
primed entries and retain their cells as holes.  Denote the resulting partial
filling by \(B_{\mathrm H}(S)\).  There are \(|\xi|\) occupied cells and
\(|\xi|\) holes: for every entry of absolute value \(a\) in \(S\), its two
copies in \(\operatorname{dbl}_{\mathrm H}(S)\) consist of one unprimed \(a\)
and one primed \(a'\).
Moreover, this partial filling determines \(S\) uniquely, since each symmetric
pair records both the value and, through the position of its occupied cell,
the prime status of the source entry.  Note that the occupied cells of
\(B_{\mathrm H}(S)\) need not form a skew Young tableau.

For \(A\in\ShTab^Q(\xi,\mu)\), define its \emph{doubled reading word} by
\begin{equation}\label{eq:def-doubled-word}
        w_{\mathrm{dbl}}(A)
        :=
        \text{the row-reading word of the occupied cells of }
        B_{\mathrm H}(A^\flat),
\end{equation}
where the rows are read from top to bottom and the occupied cells in each row
from right to left.  Thus this is exactly the row direction used by
\(w_{\mathrm{ch}}\) in Definition~\ref{def:LS-charge}.  Each occurrence of
the value \(a\) in \(A^\flat\) contributes exactly one occupied \(a\) to
\(B_{\mathrm H}(A^\flat)\); hence \(w_{\mathrm{dbl}}(A)\) has content \(\mu\).

For example, take \(\xi=(3,2)\), \(\mu=(1,1,1,1,1)\), and
\[
A=
\begin{ytableau}
1'&2&4'\\
\none&3'&5
\end{ytableau}
\in\ShTab^Q(\xi,\mu),
\qquad
A^\flat=
\begin{ytableau}
1&2&4'\\
\none&3&5
\end{ytableau}.
\]
With \(\ast\) denoting a hole, its doubled filling and the resulting partial
doubled filling are
\[
\operatorname{dbl}_{\mathrm H}(A^\flat)=
\begin{ytableau}
1'&1&2&4'\\
2'&3'&3&5\\
4&5'
\end{ytableau}
\quad\xrightarrow{\text{delete primed entries}}\quad
B_{\mathrm H}(A^\flat)=
\begin{ytableau}
\ast&1&2&\ast\\
\ast&\ast&3&5\\
4&\ast
\end{ytableau}.
\]
Reading the occupied cells from right to left in successive rows gives
\[
        (2\,1)\,(5\,3)\,(4),
        \qquad
        w_{\mathrm{dbl}}(A)=21534.
\]
We return to this tableau in Example~\ref{ex:compute-spin-charge}.

\begin{theorem}[Double-reading formula for spin charge]
\label{thm:doubled-reading-spin-charge}
For every \(A\in\ShTab^Q(\xi,\mu)\),
\begin{equation}\label{eq:doubled-reading-spin-charge}
        \spincharge(A)
        =
        \charge\bigl(w_{\mathrm{dbl}}(A)\bigr).
\end{equation}
\end{theorem}

Together with Theorem~\ref{thm:spin-charge-formula}, this gives the direct
generating formula
\[
        K^-_{\xi\mu}(t)
        =
        \sum_{A\in\ShTab^Q(\xi,\mu)}
        t^{\charge(w_{\mathrm{dbl}}(A))}.
\]

The proof proceeds through Haiman's deletion procedure.  More precisely, we
establish the chain
\begin{equation}\label{eq:double-reading-proof-chain}
\spincharge(A)
=
\charge\bigl(w_{\mathrm{ch}}(\Pi_{\mathrm{ord}}(A^\flat))\bigr)
=
\charge\!\left(
w_{\mathrm{ch}}\bigl(
\operatorname{march}_{\mathrm H}^{\mu}
(B_{\mathrm H}(A^\flat))
\bigr)\right)
=
\charge\bigl(w_{\mathrm{dbl}}(A)\bigr).
\end{equation}
The first equality is \eqref{eq:spin-charge-via-ordinary-projection}.
Proposition~\ref{prop:haiman-deletion-endpoint}, proved first below, identifies the
resulting tableau with \(\Pi_{\mathrm{ord}}(A^\flat)\) and gives the second
equality.  Proposition~\ref{prop:charge-preservation-haiman-deletion} then shows
that the deletion procedure preserves charge and gives the third equality.

To formulate the deletion procedure for repeated entries, we fix the
following standardization conventions.  Write
\(\operatorname{std}_{\mathrm{mix}}(S)\) for Serrano's shifted
standardization of \(S\): for each \(i\), relabel the entries \(i'\) from top
to bottom and then the entries \(i\) from left to right by consecutive labels,
retaining the primes \cite[Definition~3.1]{Ser10}.  For an ordinary word \(w\),
let \(\operatorname{std}(w)\) relabel equal letters from left to right by
consecutive labels.  For an ordinary semistandard tableau \(T\), let
\(\operatorname{std}(T)\) relabel equal entries by increasing column, which
is the same left-to-right convention.  Put
\[
        M_i:=\mu_1+\cdots+\mu_i,\qquad M_0:=0,
\]
where \(\mu=(\mu_1,\mu_2,\ldots)\).  For each \(i\), set
\[
        I_i^\mu:=\{M_{i-1}+1,\ldots,M_i\},
\]
and define the \emph{value map}
\[
        \operatorname{val}_{\mu}(t)=i
        \quad\text{if}\quad
        t\in I_i^\mu.
\]
Let
\(\operatorname{dst}_{\mu}\) be ordinary destandardization, replacing every
label \(t\) by \(\operatorname{val}_{\mu}(t)\).  We extend the value map to
primed labels by
\[
        \operatorname{val}_{\mu}(t')
        :=
        \operatorname{val}_{\mu}(t)',
\]
and use the same symbol for its entrywise action on words, fillings, and
tableaux.  Thus, if \(C\) is a standardized word or tableau arising from
an object of content \(\mu\), then
\[
        \operatorname{dst}_{\mu}(C)
        =
        \operatorname{val}_{\mu}(C).
\]
In particular, for every ordinary semistandard tableau \(T\) of content
\(\mu\),
\begin{equation}\label{eq:ordinary-standardization-destandardization}
        \operatorname{dst}_{\mu}(\operatorname{std}(T))=T.
\end{equation}

For example, if \(\mu=(2,2,1)\), the blocks of standardized labels are
\[
        I_1^\mu=\{1,2\}\longmapsto1,
        \qquad
        I_2^\mu=\{3,4\}\longmapsto2,
        \qquad
        I_3^\mu=\{5\}\longmapsto3.
\]
For the word \(w=21321\), standardizing equal letters from left to right gives
\[
        \operatorname{std}(21321)=31542,
        \qquad
        \operatorname{val}_{\mu}(31542)=21321.
\]
The tableau version uses the same blocks but orders equal entries by their
columns:
\[
T=
\begin{ytableau}
1&1&2\\
2&3
\end{ytableau}
\quad\xrightarrow{\ \operatorname{std}\ }\quad
\operatorname{std}(T)=
\begin{ytableau}
1&2&4\\
3&5
\end{ytableau}
\quad\xrightarrow{\ \operatorname{val}_{\mu}\ }\quad T.
\]

For shifted standardization, take \(\xi=(5,3,1)\), \(\mu=(3,3,3)\), and
\begin{equation}\label{eq:standardization-running-example}
S=
\begin{ytableau}
1&1&1&2'&3'\\
\none&2&2&3'\\
\none&\none&3
\end{ytableau}
\quad\xrightarrow{\ \operatorname{std}_{\mathrm{mix}}\ }\quad
R=
\begin{ytableau}
1&2&3&4'&7'\\
\none&5&6&8'\\
\none&\none&9
\end{ytableau}.
\end{equation}
Here the three unprimed \(1\)'s receive labels \(1,2,3\) from left to right.
For the value \(2\), the primed occurrence receives \(4'\), followed by the
two unprimed occurrences with labels \(5,6\) from left to right.  For the
value \(3\), the two primed occurrences receive \(7',8'\) from top to bottom,
and the unprimed occurrence receives \(9\).  Hence the three label blocks are
\[
        I_1^\mu=\{1,2,3\},\qquad
        I_2^\mu=\{4,5,6\},\qquad
        I_3^\mu=\{7,8,9\},
        \qquad
        \operatorname{val}_{\mu}(R)=S.
\]
We return to this pair in Example~\ref{ex:doubled-filling-standardization}.

The following lemma records the compatibility of the doubled filling with
shifted standardization, together with the order property of the standardized
double that will be used below.

\begin{lemma}[Doubled fillings and standardization]
\label{lem:doubled-filling-semistandard}
Let \(S\in\ShTab^0(\xi,\mu)\), and use the marked order
\begin{equation}\label{e:order}
     1'<1<2'<2<\cdots.
\end{equation}
Set
\(
        R=\operatorname{std}_{\mathrm{mix}}(S)
\)
and \(\operatorname{val}_{\mu}\) is the value map above, then
\(\operatorname{dbl}_{\mathrm H}(R)\) is an ordinary standard tableau for
the displayed order, and cellwise destandardization gives
\begin{equation}\label{eq:double-standardization-compatibility}
        \operatorname{val}_{\mu}
        \bigl(\operatorname{dbl}_{\mathrm H}(R)\bigr)
        =
        \operatorname{dbl}_{\mathrm H}(S).
\end{equation}
\end{lemma}

\begin{proof}
By Serrano's standardization rule \cite[Definition~3.1]{Ser10}, the tableau
\(R\) is a marked shifted standard tableau with one occurrence of each label
\(1,\ldots,|\xi|\).  Consequently,
\(D_R:=\operatorname{dbl}_{\mathrm H}(R)\) has the \(2|\xi|\) distinct entries
\[
        1',1,\ldots,|\xi|',|\xi|.
\]
We verify directly that they increase along every row and column.  In row
\(r\) of \(D_R\), the cells weakly to the left of the diagonal come from the
entries \(R(i,r)\), read down column \(r\) of \(R\), with their primes
toggled; the cells strictly to the right come from the entries \(R(r,j)\),
read along row \(r\) of \(R\).  Each of these two portions is increasing,
because each label \(1,\ldots,|\xi|\) occurs only once in \(R\): if \(p<q\), then every
copy of \(p\) precedes every copy of \(q\), so toggling primes
preserves the comparison.  If both portions are nonempty, then
\(r\le\ell(\xi)\).  Since diagonal entries of \(R\) are unprimed, the entry
\(t=R(r,r)\) contributes the doubled entries \(t'\) in \((r,r)\) and \(t\)
in \((r,r+1)\).  Thus every row of \(D_R\) is increasing.

Similarly, the upper portion of column \(c\) comes from column \(c-1\) of
\(R\), while the lower portion comes, with primes toggled, from row \(c\) of
\(R\).  Both portions are increasing.  When both portions are nonempty, we
have \(2\le c\le\ell(\xi)\), and strictness gives
\(\xi_{c-1}\ge\xi_c+1\ge2\).  Hence the shifted cell \((c-1,c)\) exists.
Writing \(R(c-1,c-1)=a\) and \(R(c,c)=b\), the row and column conditions give
\[
        a=R(c-1,c-1)<R(c-1,c)<R(c,c)=b.
\]
Both diagonal entries are unprimed, so the adjacent boundary entries in
column \(c\) are \(a\) above \(b'\), and \(a<b'\).
It follows that \(D_R\) is an ordinary standard tableau for the displayed
order \eqref{e:order}.

Finally, standardization preserves the prime status of every source entry,
and
\[
 \operatorname{val}_{\mu}(\widehat t)
 =\widehat{\operatorname{val}_{\mu}(t)}.
\]
Applying this identity to the two cells contributed by each shifted cell of
\(S\) proves \eqref{eq:double-standardization-compatibility} cell by cell.
\end{proof}

Equivalently, standardizing \(S\), doubling, and then applying
\(\operatorname{val}_{\mu}\) gives the same filling as doubling \(S\)
directly; namely the following diagram commutes:
\begin{center}
\begin{tikzpicture}[>=Stealth]
\node (S) at (0,1.25) {$S$};
\node (R) at (6,1.25)
{$R=\operatorname{std}_{\mathrm{mix}}(S)$};
\node (DS) at (0,-0.35)
{$\operatorname{dbl}_{\mathrm H}(S)$};
\node (DR) at (6,-0.35)
{$\operatorname{dbl}_{\mathrm H}(R)$};
\draw[->] (S) -- node[above] {$\operatorname{std}_{\mathrm{mix}}$} (R);
\draw[->] (S) -- node[left] {$\operatorname{dbl}_{\mathrm H}$} (DS);
\draw[->] (R) -- node[right] {$\operatorname{dbl}_{\mathrm H}$} (DR);
\draw[->] (DR) -- node[below] {$\operatorname{val}_{\mu}$} (DS);
\end{tikzpicture}
\end{center}
Deleting the primed entries from the two doubled fillings preserves this
compatibility:
\begin{equation}\label{eq:partial-double-standardization-compatibility}
        \operatorname{val}_{\mu}(B_{\mathrm H}(R))
        =
        B_{\mathrm H}(S),
\end{equation}
where \(\operatorname{val}_{\mu}\) acts on the occupied entries and leaves
the holes fixed.

\begin{example}[Standardization compatibility of the doubled filling]
\label{ex:doubled-filling-standardization}
Return to the pair \(S,R\) in
\eqref{eq:standardization-running-example}.  Their doubled fillings fit into the
commutative diagram
\begin{center}
\begin{tikzpicture}[>=Stealth]
\node[font=\small] (S) at (0,3.45) {$
S=\begin{ytableau}
1&1&1&2'&3'\\
\none&2&2&3'\\
\none&\none&3
\end{ytableau}$};
\node[font=\small] (R) at (9,3.45) {$
R=\begin{ytableau}
1&2&3&4'&7'\\
\none&5&6&8'\\
\none&\none&9
\end{ytableau}$};
\node[font=\small] (DS) at (0,-0.55) {$
\operatorname{dbl}_{\mathrm H}(S)=
\begin{ytableau}
1'&1&1&1&2'&3'\\
1'&2'&2&2&3'\\
1'&2'&3'&3\\
2&3\\
3
\end{ytableau}$};
\node[font=\small] (DR) at (9,-0.55) {$
\operatorname{dbl}_{\mathrm H}(R)=
\begin{ytableau}
1'&1&2&3&4'&7'\\
2'&5'&5&6&8'\\
3'&6'&9'&9\\
4&8\\
7
\end{ytableau}$};
\draw[->] (S) -- node[above] {$\operatorname{std}_{\mathrm{mix}}$} (R);
\draw[->] (S) -- node[left] {$\operatorname{dbl}_{\mathrm H}$} (DS);
\draw[->] (R) -- node[right] {$\operatorname{dbl}_{\mathrm H}$} (DR);
\draw[->] (DR) -- node[below] {$\operatorname{val}_{\mu}$} (DS);
\end{tikzpicture}
\end{center}
For instance, \(S(1,4)=2'\) is relabelled \(4'\) in \(R\); the corresponding
pair \(4',4\) is sent by \(\operatorname{val}_{\mu}\) to \(2',2\).
The same cellwise verification shows that the diagram commutes.  By the
preceding lemma, the lower-right tableau is standard; it contains each of
\(1',1,\ldots,9',9\) exactly once.
\end{example}

Let \(R\) be a marked shifted standard tableau containing one entry with each
label \(1,\ldots,n\).  In \(B_{\mathrm H}(R)\), write \(\ast_k\) for the hole left
by the doubled entry \(k'\).  The hole labels record only the deletion order
and are not entries of the filling.

Haiman's deletion procedure processes the labelled holes in the order
\(\ast_n,\ast_{n-1},\ldots,\ast_1\).  Suppose that \(\ast_k\) is active.
In the current Young diagram, compare the entries immediately east and south
of the hole.  If both exist, move the smaller into the hole; if only one
exists, move it.
Thus an east entry moves one cell west and the hole moves one cell east, or
a south entry moves one cell north and the hole moves one cell south.  We
call these a \emph{horizontal exchange} and a \emph{vertical exchange},
respectively.  Repeat until neither an east nor a south cell remains; the
hole is then at an outer corner.  Remove that outer-corner cell and activate
\(\ast_{k-1}\), if \(k>1\).

This sequence of ordinary forward jeu de taquin slides is Haiman's deletion
procedure \cite[Corollary~3.18]{Hai89}.
Denote the resulting ordinary standard tableau by
\[
        \operatorname{march}_{\mathrm H}^{\mathrm{std}}
        \bigl(B_{\mathrm H}(R)\bigr).
\]

For a semistandard tableau \(S\in\ShTab^0(\xi,\mu)\), apply this construction
after standardization and then destandardize:
\begin{equation}\label{eq:def-semistandard-haiman-deletion}
        \operatorname{march}_{\mathrm H}^{\mu}(B_{\mathrm H}(S))
        :=
        \operatorname{dst}_{\mu}\left(
        \operatorname{march}_{\mathrm H}^{\mathrm{std}}
        \bigl(B_{\mathrm H}(\operatorname{std}_{\mathrm{mix}}(S))\bigr)
        \right).
\end{equation}
Thus standardization fixes the order among equal entries.

\begin{example}[Haiman's deletion procedure]
\label{ex:haiman-deletion-example}
Let \(\mu=(1,1,1,1,1)\), and set
\[
S=
\begin{ytableau}
1&2&4'\\
\none&3&5
\end{ytableau}.
\]
Since \(S\) is already standard,
\(R=\operatorname{std}_{\mathrm{mix}}(S)=S\).
Each arrow below shows the complete slide of the indicated hole, including
the removal of its outer-corner cell at the end of the path.

\begin{samepage}
The successive deletions are
\begingroup
\small
\[
\begin{aligned}
B_{\mathrm H}(R)={}&
\begin{ytableau}
\ast_1&1&2&\ast_4\\
\ast_2&\ast_3&3&5\\
4&\ast_5
\end{ytableau}
\xrightarrow{\ 5\ }
\begin{ytableau}
\ast_1&1&2&\ast_4\\
\ast_2&\ast_3&3&5\\
4
\end{ytableau}
\xrightarrow{\ 4\ }
\begin{ytableau}
\ast_1&1&2&5\\
\ast_2&\ast_3&3\\
4
\end{ytableau}
\\[4pt]
{}&
\xrightarrow{\ 3\ }
\begin{ytableau}
\ast_1&1&2&5\\
\ast_2&3\\
4
\end{ytableau}
\xrightarrow{\ 2\ }
\begin{ytableau}
\ast_1&1&2&5\\
3\\
4
\end{ytableau}
\xrightarrow{\ 1\ }
\begin{ytableau}
1&2&5\\
3\\
4
\end{ytableau}.
\end{aligned}
\]
\endgroup
\end{samepage}
The hole \(\ast_5\) is already at an outer corner, so its cell is removed
immediately.  For \(\ast_4\), the only candidate is the entry \(5\) to its
south; hence \(5\) moves one cell north before the new outer-corner hole is
removed.  The hole \(\ast_3\) moves the entry \(3\) one cell west.  For
\(\ast_2\), the east and south candidates are \(3\) and \(4\), respectively;
since \(3<4\), the entry \(3\) moves west.  Finally, \(\ast_1\) first
compares the east entry \(1\) with the south entry \(3\).  Since \(1<3\),
the entry \(1\) moves west; the hole then moves east across \(2\) and \(5\)
and exits at the end of the first row.
Denoting the final tableau by \(T\), we obtain
\[
        \operatorname{march}_{\mathrm H}^{\mu}(B_{\mathrm H}(S))
        =
        T
        =
        \begin{ytableau}
        1&2&5\\
        3\\
        4
        \end{ytableau}.
\]
We return to \(S\) and \(T\) in
Example~\ref{ex:compute-spin-charge}.
\end{example}

The resulting tableau is identified by the following proposition.

\begin{proposition}[Endpoint of Haiman's deletion]
\label{prop:haiman-deletion-endpoint}
For every \(S\in\ShTab^0(\xi,\mu)\),
\begin{equation}\label{eq:haiman-deletion-endpoint}
        \operatorname{march}_{\mathrm H}^{\mu}
        (B_{\mathrm H}(S))
        =
        \Pi_{\mathrm{ord}}(S).
\end{equation}
\end{proposition}

\begin{proof}
Choose a word \(w\) of content \(\mu\) with
\[
        P_{\mathrm{mix}}(w)=S,
        \qquad
        P_{\mathrm{RSK}}(w)=\Pi_{\mathrm{ord}}(S),
\]
and put \(\widetilde w=\operatorname{std}(w)\).  Then
\begin{equation}\label{eq:haiman-endpoint-standardized-insertion}
\begin{aligned}
        P_{\mathrm{RSK}}(\widetilde w)
        &=
        \operatorname{std}(\Pi_{\mathrm{ord}}(S)),
        &
        P_{\mathrm{mix}}(\widetilde w)
        &=
        \operatorname{std}_{\mathrm{mix}}(S).
\end{aligned}
\end{equation}
Indeed, in ordinary row insertion, the consecutive labels assigned from left
to right to equal letters are inserted in increasing order.  Thus equal
letters still do not bump one another; after the labels are forgotten, the
bumping paths are unchanged, and the first identity follows.  The second
identity is precisely \cite[Lemma~3.6]{Ser10}, with the standardization
convention of \cite[Definition~3.1]{Ser10}.

Write \(Q_{\mathrm{WS}}\) for the recording tableau in Sagan--Worley
shifted insertion \cite{Sag87,Wor84}.  Under the notational convention
established in \cite[Definition~6.1 and Corollary~6.3]{Hai89},
\(R:\nabla\!\leftarrow v\) denotes the Worley--Sagan recording tableau
\(Q_{\mathrm{WS}}(v)\).  The second identity in
\cite[Theorem~6.10]{Hai89}, applied to \(v=u^{-1}\), therefore gives, for
every permutation \(u\),
\[
        Q_{\mathrm{WS}}(u^{-1})
        =P_{\mathrm{mix}}\bigl((u^{-1})^{-1}\bigr)
        =P_{\mathrm{mix}}(u).
\]
Independently, the ordinary inverse symmetry of RSK gives
\[
        Q_{\mathrm{RSK}}(u^{-1})=P_{\mathrm{RSK}}(u).
\]
Since \(\widetilde w\) is a permutation, taking \(u=\widetilde w\) and
using \eqref{eq:haiman-endpoint-standardized-insertion} gives
\begin{equation}\label{eq:haiman-endpoint-recording-tableaux}
\begin{aligned}
        Q_{\mathrm{WS}}(\widetilde w^{-1})
        &=
        \operatorname{std}_{\mathrm{mix}}(S),
        &
        Q_{\mathrm{RSK}}(\widetilde w^{-1})
        &=
        \operatorname{std}(\Pi_{\mathrm{ord}}(S)).
\end{aligned}
\end{equation}

For a permutation \(v\), Haiman's Proposition~7.1
\cite{Hai89} identifies \(Q_{\mathrm{RSK}}(v)\) with the tableau obtained
by applying his deletion operation to the symmetric tableau associated
with \(Q_{\mathrm{WS}}(v)\) in Definition~5.2.  By
\cite[Corollary~3.18]{Hai89}, this operation marches the circled letters
out from greatest to least, temporarily converting each to a new greatest
letter and then deleting it.

Apply this result with \(v=\widetilde w^{-1}\).  Within Haiman's symmetric
tableau, identify, for each \(k\), the circled entry carrying \(k\) with
our doubled entry \(k'\), and the uncircled entry with \(k\).  After the
fixed one-column translation in the definition of
\(\operatorname{dbl}_{\mathrm H}\), Haiman's symmetric tableau associated
with \(Q_{\mathrm{WS}}(v)\) is, by the first identity in
\eqref{eq:haiman-endpoint-recording-tableaux},
\[
        \operatorname{dbl}_{\mathrm H}
        \bigl(Q_{\mathrm{WS}}(v)\bigr)
        =
        \operatorname{dbl}_{\mathrm H}
        \bigl(\operatorname{std}_{\mathrm{mix}}(S)\bigr).
\]
Under this identification, Haiman's deletion operation is precisely
\(\operatorname{march}_{\mathrm H}^{\mathrm{std}}\) applied to
\(B_{\mathrm H}(\operatorname{std}_{\mathrm{mix}}(S))\).  By the second
identity in \eqref{eq:haiman-endpoint-recording-tableaux}, its output is
\(\operatorname{std}(\Pi_{\mathrm{ord}}(S))\).  Consequently, Haiman's
Proposition~7.1 gives
\begin{equation}\label{eq:haiman-endpoint-standard-case}
        \operatorname{march}_{\mathrm H}^{\mathrm{std}}
        \bigl(B_{\mathrm H}(\operatorname{std}_{\mathrm{mix}}(S))\bigr)
        =
        \operatorname{std}(\Pi_{\mathrm{ord}}(S)).
\end{equation}
Finally, since \(\Pi_{\mathrm{ord}}(S)=P_{\mathrm{RSK}}(w)\) has content \(\mu\),
applying \(\operatorname{dst}_{\mu}\) to
\eqref{eq:haiman-endpoint-standard-case} and using
\eqref{eq:ordinary-standardization-destandardization} together with
\eqref{eq:def-semistandard-haiman-deletion} gives
\[
        \operatorname{march}_{\mathrm H}^{\mu}(B_{\mathrm H}(S))
        =
        \operatorname{dst}_{\mu}\!\left(
        \operatorname{march}_{\mathrm H}^{\mathrm{std}}
        \bigl(B_{\mathrm H}(\operatorname{std}_{\mathrm{mix}}(S))\bigr)
        \right)
        =
        \Pi_{\mathrm{ord}}(S),
\]
which is \eqref{eq:haiman-deletion-endpoint}.
\end{proof}

To compare the doubled reading word with the word obtained after all
deletions, we use the following two properties of the jeu de taquin slides.
Their proofs are given in
Appendix~\ref{app:deletion-procedure}.

\begin{lemma}[Order properties during the deletion procedure]
\label{lem:deletion-order-invariants}
Let \(S\in\ShTab^0(\xi,\mu)\), put \(n=|\xi|\) and
\[
        R=\operatorname{std}_{\mathrm{mix}}(S),
\]
and set
\[
        D_R:=\operatorname{dbl}_{\mathrm H}(R),
        \qquad
        B_R:=B_{\mathrm H}(R).
\]
Thus \(D_R\) is the full ordinary doubled tableau containing both copies
\(t'\) and \(t\) of every standardized label \(t\), whereas \(B_R\) is
the partial filling obtained from \(D_R\) by replacing every \(t'\) with a
labelled hole.  Fix \(k\in\{1,\ldots,n\}\).  After all holes with labels
greater than \(k\) have exited, let \(\mathcal F\) be the current partial
filling at any stage while the \(k'\)-hole is active, before its final
outer-corner removal.  The occupied cells of \(\mathcal F\) carry the
distinct unprimed standardized labels \(1,\ldots,n\).  For any current
partial filling \(\mathcal G\) occurring in the procedure and any occupied
label \(p\), let \(r_{\mathcal G}(p)\) and \(c_{\mathcal G}(p)\) denote,
respectively, the row and column of the cell carrying \(p\) in
\(\mathcal G\).
The following implications hold whenever the displayed occupied labels are
distinct:
\begin{align}
 p\text{ is northwest of }q\text{ in }\mathcal F
 &\quad\Longrightarrow\quad p<q,
 \tag{\ensuremath{\mathsf{P}}}\label{eq:occupied-northwest-order}\\
 p<s,\quad
\operatorname{val}_{\mu}(p)=\operatorname{val}_{\mu}(s)
 &\quad\Longrightarrow\quad
 c_{\mathcal F}(p)<c_{\mathcal F}(s),\qquad
 r_{\mathcal F}(p)\ge r_{\mathcal F}(s).
\tag{\ensuremath{\mathsf{H}}}\label{eq:equal-occupied-position-order}
\end{align}
Here \(p\) is northwest of \(q\) means that the cell carrying \(p\) is
weakly north and weakly west of the cell carrying \(q\).  Let
\[
        \overline{\mathcal F}
        :=\operatorname{val}_{\mu}(\mathcal F),
\]
where the value map is applied to the occupied standardized labels and the
holes are left unchanged.  The partial filling
\(\overline{\mathcal F}\) has weakly increasing occupied
entries along rows and strictly increasing occupied entries down columns;
hence omitting the holes gives weakly increasing row words.  At the initial
stage of the entire deletion procedure, before the \(n'\)-hole moves,
\(\mathcal F=B_R\), and
\eqref{eq:partial-double-standardization-compatibility} gives
\(\overline{\mathcal F}=B_{\mathrm H}(S)\).
\end{lemma}

\begin{lemma}[Neighboring entries under a vertical exchange]
\label{lem:deletion-ladder}
Under the hypotheses and notation of
Lemma~\ref{lem:deletion-order-invariants}, suppose that \(\mathcal F\) is
the current partial filling immediately before a vertical exchange of the
active \(k'\)-hole, and that this exchange moves the occupied standardized
label \(m\) from \((r+1,c)\) to \((r,c)\), with
\(\operatorname{val}_{\mu}(m)=x\).
Then the following two implications hold.
\begin{enumerate}[label=\textup{(\roman*)}]
\item
If the cell \((r,j)\) of \(\overline{\mathcal F}\), with \(j<c\), contains
\(x-1\), then the cell \((r+1,j)\) of
\(\overline{\mathcal F}\) contains \(x\).
\item
If the cell \((r+1,j)\) of \(\overline{\mathcal F}\), with \(j>c\),
contains \(x+1\), then the cell \((r,j)\) of
\(\overline{\mathcal F}\) contains \(x\).
\end{enumerate}
\end{lemma}

The proofs of Lemmas~\ref{lem:deletion-order-invariants}
and~\ref{lem:deletion-ladder} are deferred to
Appendix~\ref{app:deletion-procedure}.

\begin{lemma}[Commuting nonconsecutive values]
\label{lem:far-commutation-charge}
Let \(u=UijV\) be a word with content
\((m_1,m_2,\ldots)\), where \(m_r\) is the number of occurrences of \(r\),
and suppose that
\[
        m_1\ge m_2\ge\cdots,
        \qquad |i-j|>1.
\]
Then
\[
        \charge(UijV)=\charge(UjiV).
\]
For every word \(v\), recall from
\eqref{eq:charge-reversal-convention} that the usual
Lascoux--Sch\"utzenberger convention is related to ours by
\[
        \operatorname{ch}_{\mathrm{LS}}(v)
        =
        \charge\bigl(\operatorname{rev}(v)\bigr).
\]
Consequently, one likewise has
\[
        \operatorname{ch}_{\mathrm{LS}}(UijV)
        =
        \operatorname{ch}_{\mathrm{LS}}(UjiV).
\]
\end{lemma}

\begin{proof}
For a word \(z\) and an integer \(r\), let
\(z|_{\{r,r+1\}}\) denote the word obtained by deleting all letters except
\(r\) and \(r+1\).  In the scan of
Definition~\ref{def:LS-charge}, the occurrence of \(r+1\) matched to a
chosen occurrence of \(r\), including whether the scan wraps to the left end,
depends only on \(z|_{\{r,r+1\}}\).

Since \(|i-j|>1\), the set \(\{r,r+1\}\) contains at most one of \(i,j\).
Consequently, for every \(r\),
\[
        (UijV)|_{\{r,r+1\}}
        =
        (UjiV)|_{\{r,r+1\}}.
\]
All successive matches in the charge-subword decomposition are therefore
the same for the two words, including every wrap.  Corresponding standard
charge subwords therefore have the same charge index sequence, and the total
charges are equal.

Finally, \eqref{eq:charge-reversal-convention} gives
\[
 \operatorname{ch}_{\mathrm{LS}}(UijV)
 =\charge\bigl(\operatorname{rev}(V)\,ji\,\operatorname{rev}(U)\bigr)
 =\charge\bigl(\operatorname{rev}(V)\,ij\,\operatorname{rev}(U)\bigr)
 =\operatorname{ch}_{\mathrm{LS}}(UjiV),
\]
where the middle equality is the result just proved.
\end{proof}

\begin{proposition}[Charge preservation under deletion]
\label{prop:charge-preservation-haiman-deletion}
For every \(A\in\ShTab^Q(\xi,\mu)\),
\begin{equation}\label{eq:charge-preservation-haiman-deletion}
        \charge\bigl(w_{\mathrm{dbl}}(A)\bigr)
        =
        \charge\!\left(
        w_{\mathrm{ch}}\bigl(
        \operatorname{march}_{\mathrm H}^{\mu}
        (B_{\mathrm H}(A^\flat))
        \bigr)\right).
\end{equation}
\end{proposition}

\begin{proof}
Put \(R=\operatorname{std}_{\mathrm{mix}}(A^\flat)\).  By
\eqref{eq:partial-double-standardization-compatibility}, applying
\(\operatorname{val}_{\mu}\) to the occupied entries of
\(B_{\mathrm H}(R)\) gives \(B_{\mathrm H}(A^\flat)\).  Hence, after
applying \(\operatorname{val}_{\mu}\) at the initial stage, the row-reading
word is \(w_{\mathrm{dbl}}(A)\).  We compare this
word before and after each elementary exchange in the procedure on the
standardized filling, applying \(\operatorname{val}_{\mu}\) at every stage.
It is convenient to reverse our charge word and use the usual
Lascoux--Sch\"utzenberger row direction, namely rows from bottom to top and
left to right within a row.

We use two elementary charge-preserving relations in this usual direction.
The first is ordinary Knuth equivalence
\cite[Chapter~III, Section~6]{Mac95}.  The second is the commutation of
nonconsecutive values from Lemma~\ref{lem:far-commutation-charge},
\[
        ij\longleftrightarrow ji
        \qquad\text{when}\qquad |i-j|>1.
\]
Write \(\equiv_{\mathrm{ch}}\) for the equivalence relation on words generated
by these two charge-preserving operations.

A horizontal exchange does not change the row-reading word of the occupied
cells.  Consider a vertical exchange that moves \(m\) from
\((r+1,c_0)\) to \((r,c_0)\), with
\(\operatorname{val}_{\mu}(m)=x\), as in
Lemma~\ref{lem:deletion-ladder}, and put
\[
        a=x-1,\qquad b=x,\qquad c=x+1.
\]
The order invariant gives the following bounds on the two rows.  Every
occupied cell \((r,j)\) with \(j<c_0\) is northwest of the pre-exchange
cell \((r+1,c_0)\) of \(m\).  If that entry is \(p\), then
\eqref{eq:occupied-northwest-order} gives \(p<m\), and hence
\(\operatorname{val}_{\mu}(p)\le x\).  We claim that, in each of the two
affected rows \(r\) and \(r+1\), every occupied cell in a column \(j>c_0\)
has value at
least \(x\); these are precisely the occupied cells strictly to the right of
the column through which \(m\) moves.  We verify this claim separately for
the two rows.  For the upper row,
if the cell
\((r,c_0+1)\) exists with entry \(e_0\), the jeu de taquin choice gives
\(m<e_0\).  Every entry farther to the right is southeast of \(e_0\), so
\eqref{eq:occupied-northwest-order} shows that it is larger than \(e_0\).
Thus every such entry has value at least \(x\).  If \((r,c_0+1)\) does not
exist, the corresponding segment is empty.  For the lower row, let \(q\) be
an occupied entry in a cell \((r+1,j)\) with \(j>c_0\).  The pre-exchange
entry \(m\) in \((r+1,c_0)\) is northwest of \(q\), so
\eqref{eq:occupied-northwest-order} gives \(m<q\), and hence
\(\operatorname{val}_{\mu}(q)\ge x\).

After the holes are omitted, the occupied row words are weakly increasing.
It follows that the part of the usual row word affected by the exchange has
the form
\begin{equation}\label{eq:deletion-local-word}
\begin{split}
 U\,b^{\alpha+1}c^\beta H L a^\gamma b^\delta V
 \quad\longmapsto\quad
 U\,b^\alpha c^\beta H L a^\gamma b^{\delta+1}V,
\end{split}
\end{equation}
where \(U,V\) are the unchanged surrounding subwords,
\(\alpha,\beta,\gamma,\delta\) are nonnegative integers, every letter of
\(H\) is at least \(x+2\), and every letter of \(L\) is at most \(x-2\).
Occurrences of \(x\) crossed by the move have been included in the two
displayed \(b\)-blocks.  More precisely, \(b^{\alpha+1}\) is the entire
consecutive block of lower-row \(b\)'s containing the moved entry, while
\(b^\delta\) is the consecutive block of occupied upper-row \(b\)'s obtained
after ignoring the hole in the target cell.  The relevant lower-row subword is
\[
        b^{\alpha+1}c^\beta H,
\]
and the relevant upper-row subword is
\[
        L a^\gamma b^\delta.
\]
Thus no occurrence of \(a,b,c\) is hidden in \(H\) or \(L\).

Part \textup{(i)} of Lemma~\ref{lem:deletion-ladder} shows that each of the
\(\gamma\) upper-row entries \(x-1\) has a lower-row entry \(x\) in the same
column, strictly before the moved entry.  These lower-row entries occupy
distinct columns, and none is the moved entry itself.  Part \textup{(ii)}
similarly gives a distinct upper-row entry \(x\), strictly after the new
position, for each of the \(\beta\) lower-row entries \(x+1\).  Hence
\begin{equation}\label{eq:deletion-count-inequalities}
        \alpha\ge\gamma,
        \qquad
        \delta\ge\beta.
\end{equation}

The central step in comparing the two words in
\eqref{eq:deletion-local-word} is the following Knuth equivalence involving
only \(a,b,c\):
\begin{equation}\label{eq:three-letter-knuth-relation}
        b^{\gamma+1}c^\beta a^\gamma b^\delta
        \equiv_{\mathrm{Knuth}}
        b^\gamma c^\beta a^\gamma b^{\delta+1}.
\end{equation}
To verify this Knuth equivalence, observe what row insertion does to the
three displayed blocks.  In either word, inserting \(a^\gamma\) bumps
\(\gamma\) of the initial copies of \(b\) into the second row.  Thus one
initial \(b\) remains in the first row on the left-hand side of
\eqref{eq:three-letter-knuth-relation}, whereas none remains there on the
right-hand side.  Since \(\delta\ge\beta\), the terminal \(b\)-block in
either word is long enough for its first \(\beta\) insertions to bump all
\(\beta\) copies of \(c\) into the second row.  Consequently, if \(P\)
denotes their common row-insertion tableau, then \(P\) is represented
schematically by
\[
P=
\begin{tikzpicture}[
        baseline=(current bounding box.center),
        cell/.style={draw,minimum size=5.5mm,inner sep=0pt}
]
        \node[cell] (ta1) at (0,0.55) {$a$};
        \node[cell] (ta2) at (0.55,0.55) {$a$};
        \node at (1.18,0.55) {$\cdots$};
        \node[cell] (ta3) at (1.85,0.55) {$a$};
        \node[cell] (tb1) at (2.40,0.55) {$b$};
        \node[cell] (tb2) at (2.95,0.55) {$b$};
        \node at (4,0.55) {$\cdots$};
        \node[cell] (tb3) at (5,0.55) {$b$};

        \node[cell] (bb1) at (0,0) {$b$};
        \node[cell] (bb2) at (0.55,0) {$b$};
        \node at (1.18,0) {$\cdots$};
        \node[cell] (bb3) at (1.85,0) {$b$};
        \node[cell] (bc1) at (2.40,0) {$c$};
        \node[cell] (bc2) at (2.95,0) {$c$};
        \node at (3.8,0) {$\cdots$};
        \node[cell] (bc3) at (4.5,0) {$c$};

        \draw[decorate,decoration={brace,amplitude=4pt,raise=2pt}]
                (ta1.north west) -- (ta3.north east)
                node[midway,yshift=13pt] {$\gamma$};
        \draw[decorate,decoration={brace,amplitude=4pt,raise=2pt}]
                (tb1.north west) -- (tb3.north east)
                node[midway,yshift=13pt] {$\delta+1$};
        \draw[decorate,decoration={brace,mirror,amplitude=4pt,raise=2pt}]
                (bb1.south west) -- (bb3.south east)
                node[midway,yshift=-13pt] {$\gamma$};
        \draw[decorate,decoration={brace,mirror,amplitude=4pt,raise=2pt}]
                (bc1.south west) -- (bc3.south east)
                node[midway,yshift=-13pt] {$\beta$};
\end{tikzpicture}.
\]
The dots stand for the intervening equal entries, and the braces record the
number of cells in each block.  A block of size zero is omitted; a block of
size one is represented by a single endpoint cell.
The standard characterization of Knuth equivalence by equality of
row-insertion tableaux now proves
\eqref{eq:three-letter-knuth-relation}.
We now reinsert \(H\) and \(L\).  Since every letter of \(H\) is at least
\(x+2\), Lemma~\ref{lem:far-commutation-charge} allows \(H\) to move to the
right across \(L a^\gamma b^\delta\).  Since every letter of \(L\) is at
most \(x-2\), the same lemma then allows \(L\) to move to the left across
\(c^\beta\) and across \(\gamma+1\) of the leading copies of \(b\).  The
required copies exist because \(\alpha\ge\gamma\).  After applying
\eqref{eq:three-letter-knuth-relation} to the resulting central block, move
\(L\) back to the right across \(b^\gamma c^\beta\), and move \(H\) back to
the left across \(L a^\gamma b^{\delta+1}\).  Explicitly,
\[
\begin{aligned}
b^{\alpha+1}c^\beta HLa^\gamma b^\delta
&\equiv_{\mathrm{ch}}
b^{\alpha-\gamma}L
 b^{\gamma+1}c^\beta a^\gamma b^\delta H\\
&\equiv_{\mathrm{ch}}
b^{\alpha-\gamma}L
 b^\gamma c^\beta a^\gamma b^{\delta+1}H\\
&\equiv_{\mathrm{ch}}
b^\alpha c^\beta HLa^\gamma b^{\delta+1}.
\end{aligned}
\]
The first and last equivalences collect the commutations just described,
each of which is an application of
Lemma~\ref{lem:far-commutation-charge}; the middle equivalence is
\eqref{eq:three-letter-knuth-relation}.  Thus every vertical exchange
preserves \(\operatorname{ch}_{\mathrm{LS}}\).
When \(x=1\), or when \(x+1\) is absent from \(\mu\), the corresponding
blocks in the display are empty.

When a hole exits at an outer corner, the row-reading word of the occupied
cells does not change.  Iterating over all exchanges and using
\eqref{eq:charge-reversal-convention} proves
\eqref{eq:charge-preservation-haiman-deletion}.
\end{proof}

\begin{proof}[Proof of Theorem~\ref{thm:doubled-reading-spin-charge}]
The first equality in \eqref{eq:double-reading-proof-chain} is
\eqref{eq:spin-charge-via-ordinary-projection}; the second is
Proposition~\ref{prop:haiman-deletion-endpoint}; and the third is
Proposition~\ref{prop:charge-preservation-haiman-deletion}.  Hence
\(\spincharge(A)=\charge(w_{\mathrm{dbl}}(A))\).
\end{proof}

Theorem~\ref{thm:doubled-reading-spin-charge} gives the direct
computation
\[
        A
        \longmapsto
        A^\flat
        \longmapsto
        B_{\mathrm H}(A^\flat)
        \longmapsto
        w_{\mathrm{dbl}}(A)
        \longmapsto
        \charge.
\]
The following example shows that \(w_{\mathrm{dbl}}(A)\) need not equal
\(w_{\mathrm{ch}}(\Pi_{\mathrm{ord}}(A^\flat))\).  In fact, the two words
need not even be Knuth equivalent, although
\eqref{eq:double-reading-proof-chain} says that their charges agree.  The
example also shows that simply reading the shifted rows of \(A^\flat\) does
not in general compute the spin charge.

\begin{example}
\label{ex:compute-spin-charge}
Recall the tableau \(A\) of shape \(\xi=(3,2)\) and content
\(\mu=(1,1,1,1,1)\) introduced immediately after
\eqref{eq:def-doubled-word}.  Its diagonal-free form \(A^\flat\) is the
tableau \(S\) from Example~\ref{ex:haiman-deletion-example}.
The deletion procedure in Example~\ref{ex:haiman-deletion-example} gives
\(\operatorname{march}_{\mathrm H}^{\mu}
(B_{\mathrm H}(A^\flat))=T\).
The word obtained from \(T\) is
\[
        w_{\mathrm{ch}}(T)
        =
        52134.
\]
Recall also from the computation following
\eqref{eq:def-doubled-word} that \(w_{\mathrm{dbl}}(A)=21534\).
In both words, \(2\) lies to the left of \(1\), the letters \(3\) and \(4\)
lie to the right of their predecessors, and \(5\) lies to the left of \(4\).
Hence, by Definition~\ref{def:LS-charge}, the indices assigned to the letters
\(1,2,3,4,5\) are, for either word,
\[
        (0,1,1,1,2),
\]
and hence
\[
        \charge(21534)
        =
        \charge(52134)
        =
        5
        =
        \spincharge(A).
\]
Their ordinary insertion tableaux have respective shapes \((3,2)\) and
\((3,1,1)\).  Hence the words are not Knuth equivalent, although their
charges agree.

If instead one simply erases the primes in \(A^\flat\) and reads the shifted
rows, one obtains \(42153\), whose charge is not the spin charge:
\[
        \charge(42153)=6,
        \qquad
        \spincharge(A)=5.
\]
\end{example}

\subsection{A reciprocity criterion}
\label{subsec:reciprocity-criterion}

We next record a direct consequence of the spin charge formula.  It
gives a useful criterion for deciding when a spin Kostka polynomial is
reciprocal, and it also gives an explicit counterexample to the reciprocity property
asked for in \cite[Question~4.10]{WW13}.

Let \(\xi\in\SP_n\), let \(\mu\in\Par_n\), and assume that
\(K^-_{\xi\mu}(t)\ne 0\).  For \(r\in\mathbb Z\), set
\[
        c_{\xi\mu}(r)
        :=
        \#\{A\in\ShTab^{Q}(\xi,\mu)\mid \spincharge(A)=r\}.
\]
Equivalently, define the \emph{diagonal-free multiplicities}
\[
        c^0_{\xi\mu}(r)
        :=
        \#\{S\in\ShTab^{0}(\xi,\mu)\mid \spincharge(S)=r\}.
\]
Since \(\spincharge\) is independent of the diagonal markings, the canonical
bijection
\[
        \ShTab^{0}(\xi,\mu)\times\{\pm\}^{D(\xi)}
        \longrightarrow
        \ShTab^{Q}(\xi,\mu)
\]
implies
\[
        c_{\xi\mu}(r)=2^{\ell(\xi)}c^0_{\xi\mu}(r).
\]
Put
\[
        e_{\xi\mu}
        :=
        \min\{\spincharge(A)\mid A\in\ShTab^{Q}(\xi,\mu)\}.
\]
By Theorem~\ref{thm:spin-charge-formula} and
Corollary~\ref{cor:spin-kostka-degree}, the
lowest and highest degrees of \(K^-_{\xi\mu}(t)\) are
\[
        e_{\xi\mu}
        \qquad\text{and}\qquad
        d_{\xi\mu}:=n(\mu)-n(\xi).
\]

\begin{proposition}[Reciprocity criterion]
\label{prop:spin-kostka-reciprocity-criterion}
With the notation above, the following are equivalent.
\begin{enumerate}[label=\textup{(\roman*)}]
\item There exists an integer \(m^-_{\xi\mu}\) such that
\[
        K^-_{\xi\mu}(t)
        =
        t^{m^-_{\xi\mu}}K^-_{\xi\mu}(t^{-1}).
\]
\item For every \(r\in\mathbb Z\),
\[
        c_{\xi\mu}(r)
        =
        c_{\xi\mu}(e_{\xi\mu}+d_{\xi\mu}-r).
\]
\item For every \(r\in\mathbb Z\),
\[
        c^0_{\xi\mu}(r)
        =
        c^0_{\xi\mu}(e_{\xi\mu}+d_{\xi\mu}-r).
\]
\end{enumerate}
In this case the exponent is forced to be
\[
        m^-_{\xi\mu}=e_{\xi\mu}+d_{\xi\mu}.
\]
\end{proposition}

\begin{proof}
Write
\[
        F(t):=K^-_{\xi\mu}(t)
        =
        \sum_{r\in\mathbb Z}c_{\xi\mu}(r)t^r.
\]
The lowest and highest degrees of \(F(t)\) are \(e_{\xi\mu}\) and
\(d_{\xi\mu}\).  If
\[
        F(t)=t^mF(t^{-1}),
\]
then the lowest and highest degrees of the right-hand side are
\(m-d_{\xi\mu}\) and \(m-e_{\xi\mu}\).  Comparing lowest and highest degrees
gives
\[
        m-d_{\xi\mu}=e_{\xi\mu},
        \qquad
        m-e_{\xi\mu}=d_{\xi\mu},
\]
and hence \(m=e_{\xi\mu}+d_{\xi\mu}\).  Comparing coefficients then gives
\[
        c_{\xi\mu}(r)
        =
        c_{\xi\mu}(e_{\xi\mu}+d_{\xi\mu}-r)
\]
for all \(r\).  Conversely, this symmetry of the coefficients immediately gives
\[
        F(t)=t^{e_{\xi\mu}+d_{\xi\mu}}F(t^{-1}).
\]
This proves the equivalence of \textup{(i)} and \textup{(ii)}.  The equivalence
of \textup{(ii)} and \textup{(iii)} follows from
\[
        c_{\xi\mu}(r)=2^{\ell(\xi)}c^0_{\xi\mu}(r).
\]
\end{proof}

\begin{example}
\label{ex:spin-kostka-nonreciprocal}
Take
\[
        \xi=(4,2),
        \qquad
        \mu=(3,2,1).
\]
Using the computation of spin charge described in
Subsection~\ref{subsec:computation-spin-charge}, a direct enumeration of the
six tableaux in \(\ShTab^{0}((4,2),(3,2,1))\) gives
\[
\begin{array}{ccc}
\begin{ytableau}
1&1&1&2'\\
\none&2&3'
\end{ytableau}
&
\begin{ytableau}
1&1&1&2'\\
\none&2&3
\end{ytableau}
&
\begin{ytableau}
1&1&1&3'\\
\none&2&2
\end{ytableau}
\\[1.5em]
0&1&0
\end{array}
\]
\[
\begin{array}{ccc}
\begin{ytableau}
1&1&1&2\\
\none&2&3'
\end{ytableau}
&
\begin{ytableau}
1&1&1&2\\
\none&2&3
\end{ytableau}
&
\begin{ytableau}
1&1&1&3\\
\none&2&2
\end{ytableau}
\\[1.5em]
1&2&1
\end{array}
\]
where the numbers below the tableaux are the spin charge values.  Hence
\[
\begin{array}{c|ccc}
r & 0 & 1 & 2\\
\hline
c^0_{(4,2),(3,2,1)}(r) & 2 & 3 & 1
\end{array}
\]
Therefore Theorem~\ref{thm:spin-charge-formula} gives
\[
        K^-_{(4,2),(3,2,1)}(t)
        =
        4(2+3t+t^2),
\]
where the factor \(4=2^{\ell((4,2))}\) comes from the independent diagonal
markings.  In this example
\[
        d_{\xi\mu}
        =
        n((3,2,1))-n((4,2))
        =
        4-2
        =
        2,
        \qquad
        e_{\xi\mu}=0.
\]
If \(K^-_{(4,2),(3,2,1)}(t)\) were reciprocal, then
Proposition~\ref{prop:spin-kostka-reciprocity-criterion} would imply
\[
        c^0_{(4,2),(3,2,1)}(0)
        =
        c^0_{(4,2),(3,2,1)}(2).
\]
But the table gives \(2\ne1\).  Equivalently,
\[
        t^2K^-_{(4,2),(3,2,1)}(t^{-1})
        =
        4(1+3t+2t^2)
        \ne
        K^-_{(4,2),(3,2,1)}(t).
\]
Thus the reciprocal symmetry asked for in \cite[Question~4.10]{WW13} does not
hold in general.
\end{example}

\subsection{Two-parameter spin Kostka polynomials}
\label{subsec:two-parameter-spin-kostka}

We finish this section by applying \(\sh\) in the two-parameter setting.  In
this subsection we extend scalars to
\(\mathbb Q(q,t)\).  Wan and Wang define the spin Macdonald
polynomials by
\[
        H^-_\mu(X;q,t):=\sh\bigl(H_\mu(X;q,t)\bigr),
\]
where their normalized Macdonald polynomial is
\[
        H_\mu(X;q,t)
        =
        J_\mu\left[\frac{X}{1-t};q,t\right].
\]
Following \cite{HHL05}, the standard modified Macdonald polynomial used in
the combinatorial formulas below is
\[
        \widetilde H^{\mathrm{mod}}_\mu(X;q,t)
        :=
        t^{n(\mu)}
        J_\mu\left[\frac{X}{1-t^{-1}};q,t^{-1}\right].
\]
Consequently, its relation with the normalization above follows directly
from the two definitions:
\begin{equation}\label{eq:WW-modified-Macdonald-relation}
        \widetilde H^{\mathrm{mod}}_\mu(X;q,t)
        =
        t^{n(\mu)}H_\mu(X;q,t^{-1}).
\end{equation}
Then the spin \(q,t\)-Kostka polynomials are defined by \cite[Def.~4.5]{WW13}:
\begin{equation}\label{eq:spin-Macdonald-definition}
        H^-_\mu(X;q,t)
        =
        \sum_{\xi\in\SP_n}
        2^{-\ell(\xi)}K^-_{\xi\mu}(q,t)Q_\xi(X)
        \qquad(\mu\vdash n)
\end{equation}
  We also write
\begin{equation}\label{eq:ordinary-Macdonald-Schur-expansion}
        H_\mu(X;q,t)
        =
        \sum_{\lambda\vdash n}
        K_{\lambda\mu}(q,t)s_\lambda(X)
\end{equation}
for the ordinary Kostka--Macdonald coefficients.
If
\[
        \widetilde H^{\mathrm{mod}}_\mu(X;q,t)
        =
        \sum_{\lambda\vdash n}
        \widetilde K_{\lambda\mu}(q,t)s_\lambda(X),
\]
then \eqref{eq:WW-modified-Macdonald-relation} gives
\begin{equation}\label{eq:WW-modified-Kostka-relation}
        \widetilde K_{\lambda\mu}(q,t)
        =
        t^{n(\mu)}K_{\lambda\mu}(q,t^{-1}),
        \qquad
        K_{\lambda\mu}(q,t)
        =
        t^{n(\mu)}\widetilde K_{\lambda\mu}(q,t^{-1}).
\end{equation}

\begin{proposition}[Two-parameter Schur-to-\(Q\) transfer]
\label{prop:two-parameter-shiftification}
For \(\xi\in\SP_n\) and \(\mu\vdash n\),
\begin{equation}\label{eq:spin-Macdonald-transfer}
        K^-_{\xi\mu}(q,t)
        =
        2^{\ell(\xi)}
        \sum_{\lambda\vdash n}
        g_{\xi\lambda}K_{\lambda\mu}(q,t).
\end{equation}
\end{proposition}

\begin{proof}
Apply Proposition~\ref{prop:graded-sh-transfer} to
\eqref{eq:ordinary-Macdonald-Schur-expansion}.  Since
\(H^-_\mu=\sh(H_\mu)\), we get
\[
        H^-_\mu(X;q,t)
        =
        \sum_{\xi\in\SP_n}
        \left(
        \sum_{\lambda\vdash n}
        g_{\xi\lambda}K_{\lambda\mu}(q,t)
        \right)Q_\xi(X).
\]
Comparing this with \eqref{eq:spin-Macdonald-definition} proves
\eqref{eq:spin-Macdonald-transfer}.
\end{proof}

To obtain an explicit shifted-tableau model from
\eqref{eq:spin-Macdonald-transfer}, we use two Schur-coefficient
formulas for the ordinary Kostka--Macdonald coefficients.  Assaf's formula
applies when \(\mu_1\ge3\) and \(\mu_2\le2\) \cite{Ass18}, while the
Haglund--Haiman--Loehr formula covers \(\mu_1\le2\)
\cite[Proposition~9.2]{HHL05}.  Together these formulas cover the family
\(\mu_2\le2\).

We first put the two formulas in the same diagram convention.  For \(n=0\),
set both statistics below equal to zero.  Hence assume \(n>0\).  Let
\(\mu\vdash n\) with \(\mu_2\le2\), and put \(\ell=\ell(\mu)\).  Both
sources use the French diagram convention, whereas this paper uses the
English convention.  For a word \(v=v_1\cdots v_n\) in positive integers,
list the cells of \([\mu]\) in the order
\[
        (\ell,1),\ldots,(\ell,\mu_\ell),
        (\ell-1,1),\ldots,(\ell-1,\mu_{\ell-1}),
        \ldots,
        (1,1),\ldots,(1,\mu_1),
\]
and place \(v_1,\ldots,v_n\) in these cells in this order.  Thus the rows are
filled from left to right, beginning with the bottom row and moving upward.  If
\(v_k\) is placed in \(c_k=(r_k,j_k)\), write
\(x_v(r_k,j_k)=v_k\).

The descent, major-index, and inversion statistics below originate in
Haglund's combinatorial model \cite{Hag04}; we state them in the English
convention fixed above.
Define the \(\mu\)-descent set by
\[
        \operatorname{Des}_\mu(v)
        :=
        \bigl\{(r,j)\in[\mu]
        \mid r>1,\ x_v(r,j)>x_v(r-1,j)\bigr\}.
\]
Thus a descent is a cell whose entry is larger than the entry in the cell
immediately above it.  For \(c=(r,j)\), set
\[
        \operatorname{leg}(c)
        :=
        \#\bigl\{(s,j)\in[\mu]\mid s>r\bigr\},
\]
the number of cells strictly below \(c\) in the same column.  Haglund's
\(\mu\)-major index is
\[
        \operatorname{maj}_\mu(v)
        =
        \sum_{c\in\operatorname{Des}_\mu(v)}
        \bigl(\operatorname{leg}(c)+1\bigr).
\]

The \(\mu\)-inversion set is
\[
        \operatorname{Inv}_\mu(v)
        :=
        \left\{
        (c_a,c_b)\in[\mu]\times[\mu]\ \middle|\
        \begin{array}{l}
        a<b,\ v_a>v_b,\ \text{and either }r_a=r_b,\\
        \text{or }r_b=r_a-1\text{ and }j_b<j_a
        \end{array}
        \right\}.
\]
In the second case, \(c_b\) is one row above and strictly to the left of
\(c_a\).  When \(v\) is a permutation, the map
\((c_a,c_b)\mapsto(v_a,v_b)\) identifies this cell-pair set with Assaf's
value-pair definition \cite[Definition~4]{Ass18}; retaining the cells
distinguishes different occurrences when \(v\) has repeated letters.  Set
\[
        \operatorname{arm}(r,j):=\mu_r-j
\]
and
\[
        \operatorname{inv}_\mu(v)
        =
        |\operatorname{Inv}_\mu(v)|
        -
        \sum_{c\in\operatorname{Des}_\mu(v)}
        \operatorname{arm}(c).
\]

\begin{lemma}[Change of diagram convention]
\label{lem:Macdonald-English-translation}
For every word \(v\) in positive integers, the statistics
\(\operatorname{inv}_\mu(v)\) and \(\operatorname{maj}_\mu(v)\) just defined
are equal to the corresponding Haglund--Haiman--Loehr statistics in the
French convention and, when \(v\) is a permutation, to Assaf's statistics.
\end{lemma}

\begin{proof}
Reflect the French diagram across a horizontal axis.  Reading its rows from
left to right and top to bottom becomes the bottom-to-top filling order above.
A French descent comparing with the cell below becomes an English descent
comparing with the cell above, and the French leg above a cell becomes the
English leg below it.  A French attacking pair in adjacent rows, with the later
cell below and strictly to the left, becomes precisely the second case in the
definition of \(\operatorname{Inv}_\mu(v)\).  Same-row pairs and arms are
unchanged.  Hence every term in the two statistics is preserved under the
reflection; compare \cite[Defs.~3 and~4]{Ass18} and
\cite[Eqns.~(8)--(13)]{HHL05}.
\end{proof}

Following Assaf, let \(SS(\lambda)\) denote the set of super-standard
permutations of weight \(\lambda\).  By \cite[Theorem~7]{Ass18}, these are
precisely the permutations whose RSK insertion tableau is the identity tableau
filled from bottom to top and from left to right in French notation.  We
continue to display ordinary RSK tableaux in the English convention used
throughout this paper.  Under the same reflection across a horizontal axis,
Assaf's identity tableau is our row-superstandard tableau
\(T_\lambda^{\mathrm{sup}}\), filled by \(1,2,\ldots,n\) from left to right
along rows and from top to bottom.  Thus, for every
\(T\in\SYT(\lambda)\), there is a unique permutation \(u_T\) satisfying
\[
        \RSK(u_T)=(T_\lambda^{\mathrm{sup}},T),
\]
and
\[
        SS(\lambda)=\{u_T\mid T\in\SYT(\lambda)\}.
\]

We now specify the word to which these statistics are applied.  First suppose
that \(\mu_1\ge3\).  Write
\[
        \mu=(m,2^b,1^a),
        \qquad
        m=\mu_1\ge3,
        \qquad
        a=m_1(\mu),\quad b=m_2(\mu).
\]
We recall the required bijections explicitly.  The maps \(\phi_k\) and
\(\phi^{(c,d)}\) below act on permutations in \(\mathfrak S_n\); their
definitions use two local operations on words.  Say that a letter \(y\) lies
\emph{between} two distinct letters \(p,q\) if either \(p<y<q\) or
\(q<y<p\).  Let \(z=z_1\cdots z_r\) be a word with distinct letters and not
containing \(x\).  If \(z\ne\varnothing\), cut \(z\) into consecutive blocks
as follows: if \(z_1<x\), place a break before every \(z_i<x\); if \(z_1>x\),
place a break before every \(z_i>x\).  Define \(\gamma_x(z)\) by moving the
first letter of each block to the end of that block; put
\(\gamma_x(\varnothing)=\varnothing\).  Thus, for
\(w=w_1\cdots w_n\in\mathfrak S_n\) and \(1\le k\le n\), Assaf's map in
\cite[(14)]{Ass18} is
\[
        \phi_k(w)
        :=
        w_1\cdots w_k\,
        \gamma_{w_k}(w_{k+1}\cdots w_n).
\]

We next recall the second local operation.  For the same \(z\) and \(x\),
define \(B_x(z)\) recursively.  If \(r<2\), set \(B_x(z)=\varnothing\).  If
\(r\ge2\), put \(1\in B_x(z)\) precisely when \(x\) lies between \(z_1\)
and \(z_2\).  If
\(i\in B_x(z)\) and \(i+3\le r\), put \(i+2\in B_x(z)\) precisely when
exactly one of \(z_i,z_{i+1}\) lies between \(z_{i+2}\) and \(z_{i+3}\);
no other indices are included.  Let \(\beta_x(z)\) be obtained from \(z\) by
simultaneously exchanging \(z_i\) and \(z_{i+1}\) for every
\(i\in B_x(z)\).
For \(1\le k\le n\) and \(0\le s\le n-k\), set
\[
        \sigma_{(k,s)}(w)
        :=
        w_1\cdots w_k\,
        \beta_{w_k}(w_{k+1}\cdots w_{k+s})\,
        w_{k+s+1}\cdots w_n,
\]
as in \cite[(16)]{Ass18}.

We write \(\phi^{(c,d)}\) for the map denoted \(\phi_{(c,d)}\) in
\cite[(17)]{Ass18}.  For \(c\ge2\), \(d\ge0\), and \(c+2d+2\le n\), put
\[
        u:=\sigma_{(c,2d+2)}(w),
        \qquad
        v:=\sigma_{(c-1,2d+2)}(u).
\]
If \(v_{c+2d+1}\ne u_{c+2d+1}\) and some \(u_i\), with
\(i\ge c+2d+2\), lies between \(u_{c+2d}\) and \(u_{c+2d+1}\), define
\[
        \phi^{(c,d)}(w):=\phi_{c+2d+1}(v);
\]
otherwise define \(\phi^{(c,d)}(w):=v\).  Thus the parenthesized superscript
is a parameter pair, not a power.

For \(\mu=(m,2^b,1^a)\), set
\begin{equation}\label{eq:Assaf-composite-away-boundary}
        \phi_\mu
        =
        \phi^{(a+2,b-1)}\circ\cdots\circ\phi^{(a+2b,0)}
        \circ\phi_{a+2b+1}\circ\cdots\circ\phi_{n-1},
\end{equation}
as in \cite[Corollary~23]{Ass18}.  When \(b=0\), the first string is
omitted, and every other empty string is interpreted as the identity.
Composition is read from right to left.  Thus an input permutation is acted
on first by
\[
        \phi_{n-1},\phi_{n-2},\ldots,\phi_{a+2b+1},
\]
and then by \(\phi^{(a+2j,b-j)}\) for \(j=b,b-1,\ldots,1\).  For a general
factor \(\phi^{(a+2j,b-j)}\), the two preliminary operations in its definition
are
\[
        \sigma_{(a+2j,\,2b-2j+2)}
        \qquad\text{and}\qquad
        \sigma_{(a+2j-1,\,2b-2j+2)}.
\]

\begin{example}[Assaf's bijections]
\label{ex:Assaf-bijections}
We first illustrate the two local operations.  For
\(z=83691724\), the definitions above give
\[
        z=83\mid6\mid91\mid724,
        \qquad
        \gamma_5(z)=38619247,
\]
and
\[
        B_5(z)=\{1,3,5\},
        \qquad
        \beta_5(z)=38967124;
\]
Thus \(\gamma_5\) moves the first letter of
each displayed block to its end, whereas \(\beta_5\) exchanges the pairs in
positions \(1,2\), \(3,4\), and \(5,6\).

For a complete composite calculation, take \(\mu=(4,2)\) and
\(w=456123\).  Here
\[
        \phi_\mu
        =
        \phi^{(2,0)}\circ\phi_3\circ\phi_4\circ\phi_5,
\]
and the three single-index factors fix \(w\).  The two preliminary operations
in \(\phi^{(2,0)}\) give
\[
\begin{aligned}
        u&=\sigma_{(2,2)}(w)
          =45\,\beta_5(61)\,23
          =451623,\\
        v&=\sigma_{(1,2)}(u)
          =4\,\beta_4(51)\,623
          =415623.
\end{aligned}
\]
Since \(v_3\ne u_3\) and \(u_5=2\) lies between \(u_2=5\) and \(u_3=1\),
the optional final factor occurs, and
\[
        \phi^{(2,0)}(456123)
        =
        \phi_3(415623)
        =
        415\,\gamma_5(623)
        =
        415236.
\]
Consequently, the four factors in \(\phi_\mu\) act successively as
\[
        456123
        \xrightarrow{\ \phi_5\ }456123
        \xrightarrow{\ \phi_4\ }456123
        \xrightarrow{\ \phi_3\ }456123
        \xrightarrow{\ \phi^{(2,0)}\ }415236,
\]
and hence \(\phi_\mu(456123)=415236\).
Moreover, \(456123\in SS((3,3))\), so this is an admissible summand in the
coefficient formula below.
\end{example}

For the case \(\mu_1\le2\), we need the following terminology from
\cite[Defn.~9.1]{HHL05}.  A word has \emph{partition content} if the
numbers of its letters \(1,2,\ldots\) form a weakly decreasing sequence.  A
word is \emph{Yamanouchi} if each of its final segments has
partition content.  Thus this is the final-segment convention of
Haglund--Haiman--Loehr.  Write
\[
        \operatorname{Yam}(\lambda)
        :=
        \{w\mid w\text{ is Yamanouchi of content }\lambda\}.
\]

Recall the standardization conventions from
Subsection~\ref{subsec:computation-spin-charge}.  For an ordinary word,
\(\operatorname{std}\) relabels equal letters from left to right by
consecutive labels.  For a partition \(\lambda\), the corresponding
destandardization \(\operatorname{dst}_\lambda\) replaces every label in the
block \(I_i^\lambda\) by \(i\).  Lemma~9.5 of \cite{HHL05}, together with the
compatibility of RSK with standardization, gives mutually inverse bijections
\begin{equation}\label{eq:Yamanouchi-superstandard-bijection}
        \operatorname{Yam}(\lambda)
        \xrightleftharpoons[\operatorname{dst}_\lambda]
        {\operatorname{std}}
        SS(\lambda).
\end{equation}

\begin{example}[The HHL conventions for \(\mu=(2,2)\)]
\label{ex:HHL-running-example}
Take the diagram parameter \(\mu=(2,2)\) and the content
\(\lambda=(2,2)\).  These partitions play different roles, although they
happen to be equal in this example.  In the final-segment convention,
\[
        \operatorname{Yam}((2,2))=\{2121,2211\}.
\]
Indeed, the contents of the final segments of \(2121\) are
\[
        (2,2),\ (2,1),\ (1,1),\ (1),
\]
and those of \(2211\) are
\[
        (2,2),\ (2,1),\ (2),\ (1);
\]
all are partitions.  By contrast, \(1221\) is not Yamanouchi, since its final
segment \(221\) has content \((1,2)\).

Standardization and destandardization give
\[
        2121
        \xleftrightarrow[\operatorname{dst}_{(2,2)}]
        {\operatorname{std}}
        3142,
        \qquad
        2211
        \xleftrightarrow[\operatorname{dst}_{(2,2)}]
        {\operatorname{std}}
        3412.
\]
Thus these words correspond precisely to
\(SS((2,2))=\{3142,3412\}\).

Under the English bottom-to-top filling convention, with the top row
displayed first, they give
\[
        2121\longleftrightarrow
        \begin{array}{|c|c|}\hline
        2&1\\ \hline
        2&1\\ \hline
        \end{array},
        \qquad
        2211\longleftrightarrow
        \begin{array}{|c|c|}\hline
        1&1\\ \hline
        2&2\\ \hline
        \end{array}.
\]
For the first filling,
\[
\begin{aligned}
        \operatorname{Des}_{(2,2)}(2121)&=\varnothing,\\
        \operatorname{Inv}_{(2,2)}(2121)
        &=\{((2,1),(2,2)),((1,1),(1,2))\},
\end{aligned}
\]
so its \((\operatorname{inv},\operatorname{maj})\)-value is \((2,0)\).
For the second filling,
\[
\begin{aligned}
        \operatorname{Des}_{(2,2)}(2211)&=\{(2,1),(2,2)\},\\
        \operatorname{Inv}_{(2,2)}(2211)&=\{((2,2),(1,1))\}.
\end{aligned}
\]
The two descent cells have leg zero, while their arms have total length one.
Hence its \((\operatorname{inv},\operatorname{maj})\)-value is
\((1-1,1+1)=(0,2)\).
\end{example}

We can now combine the Assaf branch above with the two-column formula of
Haglund--Haiman--Loehr.  Define, for \(\mu_2\le2\),
\begin{equation}\label{eq:published-Macdonald-word}
        \Psi_{\lambda,\mu}(u)
        :=
        \begin{cases}
        \operatorname{dst}_\lambda(u),&\mu_1\le2,\\
        \phi_\mu(u),&\mu_1\ge3.
        \end{cases}
\end{equation}
For the empty partition, \(\Psi_{\emptyset,\emptyset}\) is the identity on
the empty word.

The two published Schur-coefficient formulas therefore take the following
common form, which will be the ordinary input to the spin construction.

\begin{proposition}[Assaf; Haglund--Haiman--Loehr]
\label{prop:published-Schur-coefficient-formula}
Let \(\mu\vdash n\) satisfy \(\mu_2\le2\).  Then, for every
\(\lambda\vdash n\),
\begin{equation}\label{eq:published-modified-Macdonald-Schur-formula}
        \widetilde K_{\lambda\mu}(q,t)
        =
        \sum_{u\in SS(\lambda)}
        q^{\operatorname{inv}_\mu(\Psi_{\lambda,\mu}(u))}
        t^{\operatorname{maj}_\mu(\Psi_{\lambda,\mu}(u))}.
\end{equation}
\end{proposition}

\begin{proof}
The empty case is immediate.  If \(\mu_1\ge3\), the formula is
\cite[Corollary~23]{Ass18}, with the composite
\eqref{eq:Assaf-composite-away-boundary}; Lemma~\ref{lem:Macdonald-English-translation}
converts its statistics to the English convention used here.

Suppose that \(\mu_1\le2\).  By \cite[Proposition~9.2]{HHL05},
\(\widetilde K_{\lambda\mu}(q,t)\) is the sum of
\(q^{\operatorname{inv}(\sigma)}t^{\operatorname{maj}(\sigma)}\) over the
fillings \(\sigma\) of the French diagram of \(\mu\) whose reading words are
Yamanouchi of content \(\lambda\).  A reading word determines its filling
uniquely, and \eqref{eq:Yamanouchi-superstandard-bijection} reindexes these
fillings by \(u\in SS(\lambda)\), with reading word
\(v:=\operatorname{dst}_\lambda(u)\).  For the French filling \(\sigma\)
indexed by \(u\), reflection across a horizontal axis and
Lemma~\ref{lem:Macdonald-English-translation} give
\[
        \operatorname{inv}(\sigma)=\operatorname{inv}_\mu(v),
        \qquad
        \operatorname{maj}(\sigma)=\operatorname{maj}_\mu(v).
\]
This proves \eqref{eq:published-modified-Macdonald-Schur-formula} when
\(\mu_1\le2\).
\end{proof}

Applying \eqref{eq:WW-modified-Kostka-relation} to
Proposition~\ref{prop:published-Schur-coefficient-formula} gives
\begin{equation}\label{eq:special-Macdonald-Schur}
        K_{\lambda\mu}(q,t)
        =
        \sum_{u\in SS(\lambda)}
        q^{\operatorname{inv}_\mu(\Psi_{\lambda,\mu}(u))}
        t^{\,n(\mu)-\operatorname{maj}_\mu(\Psi_{\lambda,\mu}(u))}.
\end{equation}

\begin{example}[The HHL branch]
\label{ex:HHL-ordinary-coefficient}
Recall Example~\ref{ex:HHL-running-example}.  Substituting its two
\((\operatorname{inv},\operatorname{maj})\)-values, \((2,0)\) and \((0,2)\),
into \eqref{eq:published-modified-Macdonald-Schur-formula} gives
\[
        \widetilde K_{(2,2),(2,2)}(q,t)=q^2+t^2.
\]
Since \(n((2,2))=2\), either
\eqref{eq:WW-modified-Kostka-relation} or the ordinary formula
\eqref{eq:special-Macdonald-Schur} now gives
\[
        K_{(2,2),(2,2)}(q,t)=1+q^2t^2.
\]
\end{example}

\begin{example}[The Assaf branch]
\label{ex:Assaf-ordinary-coefficient}
Take \(\mu=(3,1)\) and \(\lambda=(2,2)\).  Then
\[
        SS((2,2))=\{3142,3412\},
        \qquad
        \phi_{(3,1)}=\phi_2\circ\phi_3,
\]
and both permutations are fixed by \(\phi_{(3,1)}\).  Under the English
bottom-to-top filling convention,
\[
        3142\longmapsto
        \begin{array}{ccc}1&4&2\\3&&\end{array},
        \qquad
        3412\longmapsto
        \begin{array}{ccc}4&1&2\\3&&\end{array}.
\]
Their respective
\((\operatorname{inv}_{(3,1)},\operatorname{maj}_{(3,1)})\)-values are
\((1,1)\) and \((2,0)\).  Hence their contribution is
\[
        \widetilde K_{(2,2),(3,1)}(q,t)
        =
        qt+q^2.
\]
Since \(n((3,1))=1\), relation
\eqref{eq:WW-modified-Kostka-relation} gives
\[
        K_{(2,2),(3,1)}(q,t)
        =
        q+q^2t.
\]
\end{example}

For \(A\in\ShTab^Q(\xi,(1^n))\), choose any
\(U_\xi\in\ShSYT(\xi)\), set
\[
        w_A:=\MI^{-1}(A^\flat,U_\xi),
        \qquad
        P_A:=P_{\mathrm{RSK}}(w_A).
\]
As in Lemma~\ref{lem:plactic-spincharge}, \(P_A\) is independent of the choice
of \(U_\xi\).  Put \(\lambda_A=\operatorname{shape}(P_A)\), and let
\(u_{P_A}\in SS(\lambda_A)\) be the permutation defined above with
\(T=P_A\).  Define
\begin{equation}\label{eq:spin-Macdonald-special-statistics}
        \operatorname{sinv}_\mu(A)
        :=
        \operatorname{inv}_\mu
        \bigl(\Psi_{\lambda_A,\mu}(u_{P_A})\bigr),
        \qquad
        \operatorname{smaj}_\mu(A)
        :=
        \operatorname{maj}_\mu
        \bigl(\Psi_{\lambda_A,\mu}(u_{P_A})\bigr).
\end{equation}

\begin{corollary}[A two-parameter shifted-tableau model]
\label{cor:two-parameter-shifted-model}
Let \(\mu\vdash n\) with \(\mu_2\le2\), and let \(\xi\in\SP_n\).  Then
\begin{equation}\label{eq:two-parameter-shifted-model}
        K^-_{\xi\mu}(q,t)
        =
        \sum_{A\in\ShTab^Q(\xi,(1^n))}
        q^{\operatorname{sinv}_\mu(A)}
        t^{\,n(\mu)-\operatorname{smaj}_\mu(A)}.
\end{equation}
\end{corollary}

\begin{proof}
Put \(n=|\xi|=|\mu|\), and keep the fixed tableau
\(U_\xi\in\ShSYT(\xi)\) used in \eqref{eq:rectification-class}.  Substituting
the English-convention formula \eqref{eq:special-Macdonald-Schur} into
\eqref{eq:spin-Macdonald-transfer}, and using the parametrization
\(T\mapsto u_T\) of \(SS(\lambda)\), gives
\begin{equation}\label{eq:two-parameter-triple-sum}
\begin{aligned}
        K^-_{\xi\mu}(q,t)
        &=
        \sum_{\lambda\vdash n}
        \sum_{T\in\SYT(\lambda)}
        \sum_{V\in\mathcal R_{\xi\lambda}}
        \sum_{\varepsilon\in\{\pm\}^{D(\xi)}}
        q^{\operatorname{inv}_\mu(\Psi_{\lambda,\mu}(u_T))}
        t^{\,n(\mu)-\operatorname{maj}_\mu(\Psi_{\lambda,\mu}(u_T))}.
\end{aligned}
\end{equation}
Thus the indexing set on the right is the disjoint union of triples
\[
        (T,V,\varepsilon),
        \qquad
        T\in\SYT(\lambda),\quad
        V\in\mathcal R_{\xi\lambda},\quad
        \varepsilon\in\{\pm\}^{D(\xi)}.
\]
We now identify this set with \(\ShTab^Q(\xi,(1^n))\) and check the exponents.

Given a triple \((T,V,\varepsilon)\) of shape \(\lambda\), let
\[
        w=\RSK^{-1}(T,V).
\]
Since \(T\) and \(V\) are standard tableaux of shape \(\lambda\), \(w\) is a
permutation of \(1,\ldots,n\).  Apply mixed insertion:
\[
        \MI(w)=(S,U).
\]
By Serrano's comparison theorem, the shifted rectification of
\(Q_{\mathrm{RSK}}(w)=V\) is \(Q_{\mathrm{mix}}(w)=U\).  Since
\(V\in\mathcal R_{\xi\lambda}\), this rectification is the fixed tableau
\(U_\xi\).  Hence \(U=U_\xi\), so \(S=P_{\mathrm{mix}}(w)\) has shifted shape
\(\xi\).  Because \(w\) is a permutation, \(S\) has weight \((1^n)\).  Therefore
\[
        \varepsilon\cdot S
        =
        \varepsilon\cdot P_{\mathrm{mix}}
        \bigl(\RSK^{-1}(T,V)\bigr)
        \in\ShTab^Q(\xi,(1^n)).
\]
This defines a map from the triple set in
\eqref{eq:two-parameter-triple-sum} to \(\ShTab^Q(\xi,(1^n))\).

Conversely, let \(A\in\ShTab^Q(\xi,(1^n))\).  Recover the diagonal sign vector
\(\varepsilon\) from the priming pattern on the diagonal, and put
\(S=A^\flat\).  The inverse mixed-insertion correspondence applied to
\((S,U_\xi)\) gives a unique permutation
\[
        w=\MI^{-1}(A^\flat,U_\xi).
\]
Write
\[
        \RSK(w)=(P_A,V_A).
\]
Then \(P_A,V_A\in\SYT(\lambda)\), where
\(\lambda=\operatorname{shape}(P_A)\).  Again by Serrano's comparison theorem,
the shifted rectification of \(V_A=Q_{\mathrm{RSK}}(w)\) is
\(Q_{\mathrm{mix}}(w)=U_\xi\).  Hence \(V_A\in\mathcal R_{\xi\lambda}\), and
\[
        (P_A,V_A,\varepsilon)
\]
is one of the triples in \eqref{eq:two-parameter-triple-sum}.  The two
constructions are inverse to each other because ordinary RSK, mixed insertion,
and the diagonal marking map are all bijections.

It remains to check that the weight attached to a triple is the weight attached
to the corresponding shifted tableau.  If
\[
        A=\varepsilon\cdot P_{\mathrm{mix}}\bigl(\RSK^{-1}(T,V)\bigr),
\]
then the inverse construction gives
\[
        P_A=P_{\mathrm{RSK}}\bigl(\MI^{-1}(A^\flat,U_\xi)\bigr)=T.
\]
Therefore \(u_{P_A}=u_T\).  By the definitions
\eqref{eq:spin-Macdonald-special-statistics},
\[
        \operatorname{sinv}_\mu(A)
        =
        \operatorname{inv}_\mu(\Psi_{\lambda,\mu}(u_T)),
        \qquad
        \operatorname{smaj}_\mu(A)
        =
        \operatorname{maj}_\mu(\Psi_{\lambda,\mu}(u_T)).
\]
Thus the monomial in \eqref{eq:two-parameter-triple-sum} is preserved under the
bijection, and \eqref{eq:two-parameter-shifted-model} follows.
\end{proof}

\begin{example}[Two-parameter spin Kostka polynomials]
\label{ex:two-parameter-spin-Kostka}
Take \(\xi=(3,1)\).  The Schur \(P\)-function \(P_{(3,1)}(X)\) has the
Schur expansion
\[
        P_{(3,1)}(X)
        =s_{(3,1)}(X)+s_{(2,2)}(X)+s_{(2,1,1)}(X).
\]
By \eqref{eq:stembridge-P-expansion}, for \(\lambda\vdash4\) this means
\[
        \mathcal R_{(3,1),\lambda}\ne\varnothing
        \quad\Longleftrightarrow\quad
        \lambda\in\{(3,1),(2,2),(2,1,1)\},
\]
and each of these three sets \(\mathcal R_{(3,1),\lambda}\) has cardinality
one.  Hence the sum over \(\lambda\) in
\eqref{eq:two-parameter-triple-sum} ranges precisely over these three
partitions.  The relevant super-standard sets are
\[
\begin{aligned}
        SS((3,1))&=\{1243,1423,4123\},\\
        SS((2,2))&=\{3142,3412\},\\
        SS((2,1,1))&=\{1432,4132,4312\}.
\end{aligned}
\]
For each \(u_T\in SS(\lambda)\), let \(V_\lambda\) be the unique element of
\(\mathcal R_{(3,1),\lambda}\).  For every diagonal marking
\(\varepsilon\in\{\pm\}^{D(\xi)}\), form the shifted tableau
\[
        A_{T,\varepsilon}
        :=
        \varepsilon\cdot P_{\mathrm{mix}}
        \bigl(\RSK^{-1}(T,V_\lambda)\bigr).
\]
The bijection in the proof of
Corollary~\ref{cor:two-parameter-shifted-model} shows that these are precisely
the tableaux in \(\ShTab^Q((3,1),(1^4))\).  Moreover,
\eqref{eq:spin-Macdonald-special-statistics} gives
\[
\begin{aligned}
\operatorname{sinv}_\mu(A_{T,\varepsilon})
&=\operatorname{inv}_\mu(\Psi_{\lambda,\mu}(u_T)),\\
\operatorname{smaj}_\mu(A_{T,\varepsilon})
&=\operatorname{maj}_\mu(\Psi_{\lambda,\mu}(u_T)).
\end{aligned}
\]
These values do not depend on \(\varepsilon\).  Since \(\ell(\xi)=2\), the
pair attached to each fixed \(T\) occurs once for each of the four diagonal
markings.  In the order displayed within each super-standard set, the resulting
\((\operatorname{sinv}_\mu,\operatorname{smaj}_\mu)\)-values are
\[
\begin{array}{c|c|c}
\lambda
&\mu=(2,2)&\mu=(3,1)\\ \hline
(3,1)
&(1,0),(1,1),(0,1)
&(1,0),(2,0),(0,1)\\
(2,2)
&(2,0),(0,2)
&(1,1),(2,0)\\
(2,1,1)
&(2,1),(1,1),(1,2)
&(3,0),(1,1),(2,1)
\end{array}
\]
The middle row recalls Examples~\ref{ex:HHL-ordinary-coefficient} and
\ref{ex:Assaf-ordinary-coefficient}.  Applying the same definitions of
\(\Psi_{\lambda,\mu}\), \(\operatorname{inv}_\mu\), and
\(\operatorname{maj}_\mu\) to the other displayed words gives the remaining
two rows.

Thus, in the sum of
Corollary~\ref{cor:two-parameter-shifted-model}, each displayed pair \((a,b)\)
contributes \(4q^a t^{n(\mu)-b}\).  Since \(n((2,2))=2\), the first column
gives
\begin{align*}
K^-_{(3,1),(2,2)}(q,t)
&=4\bigl[(t+qt+qt^2)+(1+q^2t^2)+(q+qt+q^2t)\bigr]\\
&=4\bigl(1+q+t+2qt+qt^2+q^2t+q^2t^2\bigr).
\end{align*}
Likewise, since \(n((3,1))=1\), the second column gives
\begin{align*}
K^-_{(3,1),(3,1)}(q,t)
&=4\bigl[(1+qt+q^2t)+(q+q^2t)+(q+q^2+q^3t)\bigr]\\
&=4\bigl(1+2q+q^2+qt+2q^2t+q^3t\bigr).
\end{align*}
At \(q=t=1\), both polynomials specialize to
\(32=4(3+2+3)\), the number of tableaux in the shifted-tableau sum above.
\end{example}

\begin{remark}
The restriction \(\mu_2\le2\) in Corollary~\ref{cor:two-parameter-shifted-model}
comes only from the currently used Schur-coefficient formula on the ordinary
Macdonald side.  Whenever a Schur-positive combinatorial formula for
\(K_{\lambda\mu}(q,t)\) is available, Proposition~\ref{prop:two-parameter-shiftification}
transfers it to a spin \(Q\)-model by adjoining a shifted rectification datum
and diagonal markings.
\end{remark}

\section{Green polynomials on odd classes and induced Springer modules}
\label{sec:odd-green-polynomials}

Applying \(\sh\) to the power-sum expansion of \(Q'_\mu(X;t)\) retains exactly
the terms indexed by odd partitions.  Accordingly, this section studies
\(X^\mu_\rho(t)\) for \(\rho\in\OP_n\), which we call the odd Green
polynomials.  We identify them with normalized graded spin class values of the
modules obtained by inducing Springer cohomology from
\(\mathbb C\mathfrak S_n\) to \(\mathcal H_n\).  We then combine this
interpretation with the spin charge formula and derive a recursion closed on
odd classes.

We first recall the convention for the Green polynomials
\(X^{\mu}_{\alpha}(t)\).  In the transformed Hall--Littlewood normalization
\cite[Chapter~III, Section~7]{Mac95},
\begin{equation}\label{eq:ordinary-green-definition}
        Q'_\mu(X;t)
        =
        \sum_{\alpha\vdash n}
        z_\alpha^{-1}X^\mu_\alpha(t)p_\alpha(X),
        \qquad \mu\vdash n.
\end{equation}
Indeed, the factors \(\prod_i(1-t^{\alpha_i})\) in Macdonald's untransformed
power-sum formula cancel against the factors introduced by the plethystic
substitution \(X\mapsto X/(1-t)\).
Equivalently,
\[
        X^\mu_\alpha(t)
        =
        \langle Q'_\mu(X;t),p_\alpha(X)\rangle,
\]
where the inner product is the Hall inner product.  When \(\rho\) has only odd
parts, we call \(X^\mu_\rho(t)\) the \emph{odd Green polynomial}.

\begin{proposition}[Odd Green polynomials from spin Hall--Littlewood functions]
\label{prop:odd-green-spin-HL}
Let \(\mu\vdash n\).  Then
\begin{equation}\label{eq:spin-HL-odd-green-expansion}
        Q^-_\mu(X;t)
        =
        \sum_{\rho\in\OP_n}
        2^{\ell(\rho)}z_\rho^{-1}
        X^\mu_\rho(t)p_\rho(X).
\end{equation}
Consequently, for every \(\rho\in\OP_n\),
\begin{equation}\label{eq:odd-green-inner-product}
        X^\mu_\rho(t)
        =
        \langle Q^-_\mu(X;t),p_\rho(X)\rangle_{\mathrm{sp}}.
\end{equation}
\end{proposition}

\begin{proof}
By \eqref{eq:spin-HL-as-sh-image},
\[
        Q^-_\mu(X;t)=\sh\bigl(Q'_\mu(X;t)\bigr).
\]
Applying \(\sh\) to \eqref{eq:ordinary-green-definition} gives
\[
\begin{aligned}
        Q^-_\mu(X;t)
        &=
        \sum_{\alpha\vdash n}
        z_\alpha^{-1}X^\mu_\alpha(t)\sh(p_\alpha(X)).
\end{aligned}
\]
Since \(\sh(p_r)=0\) for even \(r\) and \(\sh(p_r)=2p_r\) for odd \(r\), the
only surviving terms are indexed by odd partitions \(\rho\).  For such a
\(\rho\),
\[
        \sh(p_\rho)=2^{\ell(\rho)}p_\rho.
\]
This proves \eqref{eq:spin-HL-odd-green-expansion}.  Taking the spin inner
product with \(p_\rho\), and using
\[
        \langle p_\rho,p_\rho\rangle_{\mathrm{sp}}
        =
        2^{-\ell(\rho)}z_\rho,
\]
gives \eqref{eq:odd-green-inner-product}.
\end{proof}

We next record the representation-theoretic interpretation of these odd Green
polynomials.  Recall that \(\mathcal H_n=C_n\rtimes \mathbb C\mathfrak S_n\)
is the Sergeev algebra.  If \(M\) is an
\(\mathfrak S_n\)-module, then \(C_n\otimes M\) is naturally an \(\mathcal H_n\)-module,
equivalently the module induced from \(M\) along
\(\mathbb C\mathfrak S_n\subseteq \mathcal H_n\).  Write \(\Frobch\) and
\(\SpinFrobch\) for the ordinary and spin Frobenius characteristic maps, in
the normalization compatible with the spin homomorphism:
\begin{equation}\label{eq:spin-frobenius-compatibility}
        \SpinFrobch(C_n\otimes M)
        =
        \sh(\Frobch M).
\end{equation}
This is the compatibility between the ordinary and spin characteristic maps
proved by Wan--Wang \cite[Proposition~4.2]{WW13}; see also the Frobenius
character formula for Hecke--Clifford algebras \cite{WW13b}.  For an
\(\mathcal H_n\)-module \(N\) and \(\rho\in\OP_n\), define the
\emph{normalized spin class value}
\[
        \chi^-_N(\rho)
        :=
        \langle \SpinFrobch(N),p_\rho\rangle_{\mathrm{sp}}.
\]
This normalization can be stated directly in terms of the ordinary trace on
the underlying \(\mathfrak S_n\)-module.  By \cite[(3.6)]{WW13},
\(\SpinFrobch(N)=\Frobch(\operatorname{Res}^{\mathcal H_n}_{\mathbb C
\mathfrak S_n}N)\).  If \(\sigma_\rho\in\mathfrak S_n\) has cycle type
\(\rho\), applying this identity and the ordinary Frobenius formula gives
\begin{equation}
        [p_\rho]\SpinFrobch(N)
        =[p_\rho]\Frobch\!\left(
          \operatorname{Res}^{\mathcal H_n}_{\mathbb C\mathfrak S_n}N
          \right)=z_\rho^{-1}\operatorname{Tr}_N(\sigma_\rho).
\end{equation}
Since the power sums are orthogonal for the spin inner product,
\eqref{eq:spin-inner-product} now gives
\begin{equation}\label{eq:normalized-spin-value-as-trace}
\begin{aligned}
        \chi^-_N(\rho)
        &=z_\rho^{-1}\operatorname{Tr}_N(\sigma_\rho)
          \langle p_\rho,p_\rho\rangle_{\mathrm{sp}}\\
        &=z_\rho^{-1}\operatorname{Tr}_N(\sigma_\rho)
          \bigl(2^{-\ell(\rho)}z_\rho\bigr)
          =2^{-\ell(\rho)}\operatorname{Tr}_N(\sigma_\rho).
\end{aligned}
\end{equation}
For \(N=C_n\otimes M\), the restriction action is diagonal and
\(C_n\cong\bigwedge(\mathbb C^n)\) as \(\mathfrak S_n\)-modules
\cite[p.~133]{WW13}.  Therefore
\[
\begin{aligned}
        \operatorname{Tr}_{C_n\otimes M}(\sigma_\rho)
        &=\det(I+\sigma_\rho\mid\mathbb C^n)\,\chi_M(\rho)\\
        &=\prod_i\bigl(1-(-1)^{\rho_i}\bigr)\chi_M(\rho)
          =2^{\ell(\rho)}\chi_M(\rho),
\end{aligned}
\]
where the last equality uses \(\rho\in\OP_n\).  Substitution in
\eqref{eq:normalized-spin-value-as-trace} gives
\begin{equation}\label{eq:spin-character-ordinary-character-odd}
        \chi^-_{C_n\otimes M}(\rho)
        =
        \chi_M(\rho),
\end{equation}
where \(\chi_M(\rho)\) is the ordinary \(\mathfrak S_n\)-character value of \(M\) at cycle
type \(\rho\).

Let \(\mathcal B_\mu\) be the {\em Springer fiber} corresponding to a nilpotent
element of Jordan type \(\mu\).  We use the usual Springer action on
\(H^{2i}(\mathcal B_\mu)\), with the convention that its graded Frobenius
characteristic is
\begin{equation}\label{eq:ordinary-springer-green-character}
        \sum_{i\ge0}u^i\Frobch
        H^{2i}(\mathcal B_\mu)
        =
        u^{n(\mu)}Q'_\mu(X;u^{-1}).
\end{equation}
This is the convention in which the top cohomology has Frobenius characteristic
\(s_\mu\).  With this convention, \eqref{eq:ordinary-springer-green-character}
is the standard Springer interpretation of the Green polynomials in the
Hall--Littlewood normalization; see, for example, \cite{GP92,JL22Green}.

\begin{theorem}[Odd Green polynomials as normalized spin class values]
\label{thm:sergeev-springer-odd-green}
Let \(\mu\vdash n\).  Then
\begin{equation}\label{eq:sergeev-springer-characteristic}
        \sum_{i\ge0}u^i\SpinFrobch
        \bigl(C_n\otimes H^{2i}(\mathcal B_\mu)\bigr)
        =
        u^{n(\mu)}Q^-_\mu(X;u^{-1}).
\end{equation}
Consequently, for every \(\rho\in\OP_n\),
\begin{equation}\label{eq:odd-green-sergeev-springer-character}
        u^{n(\mu)}X^\mu_\rho(u^{-1})
        =
        \sum_{i\ge0}u^i
        \chi^-_{C_n\otimes H^{2i}(\mathcal B_\mu)}(\rho).
\end{equation}
Thus, in the reversed cohomological grading, the ordinary Green polynomial on an
odd class is the normalized graded spin class value of the \(\mathcal H_n\)-module
\(
        C_n\otimes H^\bullet(\mathcal B_\mu).
\)
\end{theorem}

\begin{proof}
Apply \(\sh\) to the ordinary Springer identity
\eqref{eq:ordinary-springer-green-character}.  Using
\eqref{eq:spin-frobenius-compatibility} on the left-hand side and
\eqref{eq:spin-HL-as-sh-image} on the right-hand side gives
\[
\begin{aligned}
        \sum_{i\ge0}u^i\SpinFrobch
        \bigl(C_n\otimes H^{2i}(\mathcal B_\mu)\bigr)
        &=
        \sh\left(
        \sum_{i\ge0}u^i
        \Frobch H^{2i}(\mathcal B_\mu)
        \right)\\
        &=
        u^{n(\mu)}\sh\bigl(Q'_\mu(X;u^{-1})\bigr)=
        u^{n(\mu)}Q^-_\mu(X;u^{-1}).
\end{aligned}
\]
This proves \eqref{eq:sergeev-springer-characteristic}.  Taking the spin inner
product with \(p_\rho\) and using Proposition~\ref{prop:odd-green-spin-HL} gives
\eqref{eq:odd-green-sergeev-springer-character}.
\end{proof}

We now combine the preceding interpretation with the spin Kostka expansion and
the spin charge formula.  Let \(\zeta^\xi_\rho\) be the irreducible negative, or
spin, character of the double cover of \(\mathfrak S_n\) indexed by
\(\xi\in\SP_n\) and evaluated on the odd conjugacy class \(\rho\in\OP_n\).
We use the normalization determined by Schur's Frobenius formula below; in the
associate-pair case this gives the common normalized value on odd classes.
All spin character values in this subsection are normalized so that Schur's
Frobenius formula takes the form \eqref{eq:schur-Q-spin-character-expansion}.
Schur's Frobenius formula \cite{Sch11,WW13b} says that
\begin{equation}\label{eq:schur-Q-spin-character-expansion}
        Q_\xi(X)
        =
        \sum_{\rho\in\OP_n}
        2^{(\ell(\xi)+\ell(\rho)+\delta(\xi))/2}
        z_\rho^{-1}\zeta^\xi_\rho p_\rho(X),
\end{equation}
where \(\delta(\xi)=0\) if \(n-\ell(\xi)\) is even and
\(\delta(\xi)=1\) otherwise.  Thus the spin character table is exactly the
power-sum expansion of Schur \(Q\)-functions, up to this standard power of \(2\).

\begin{corollary}[Spin charge expansion of odd Green polynomials]
\label{cor:odd-green-spin-charge-expansion}
For \(\mu\vdash n\) and \(\rho\in\OP_n\), one has
\begin{equation}\label{eq:odd-green-spin-kostka-expansion}
        X^\mu_\rho(t)
        =
        \sum_{\xi\in\SP_n}
        2^{(-\ell(\xi)-\ell(\rho)+\delta(\xi))/2}
        K^-_{\xi\mu}(t)\,
        \zeta^\xi_\rho.
\end{equation}
Equivalently, using Theorem~\ref{thm:spin-charge-formula},
\begin{equation}\label{eq:odd-green-spin-charge-expansion}
        X^\mu_\rho(t)
        =
        \sum_{\xi\in\SP_n}
        2^{(-\ell(\xi)-\ell(\rho)+\delta(\xi))/2}
        \left(
        \sum_{A\in\ShTab^Q(\xi,\mu)}
        t^{\spincharge(A)}
        \right)
        \zeta^\xi_\rho.
\end{equation}
\end{corollary}

\begin{proof}
Substitute Schur's Frobenius formula
\eqref{eq:schur-Q-spin-character-expansion} into the defining expansion of
\(Q^-_\mu(X;t)\):
\[
\begin{aligned}
        Q^-_\mu(X;t)
        &=
        \sum_{\xi\in\SP_n}
        2^{-\ell(\xi)}K^-_{\xi\mu}(t)Q_\xi(X)\\
        &=
        \sum_{\rho\in\OP_n}
        z_\rho^{-1}
        \left(
        \sum_{\xi\in\SP_n}
        2^{(-\ell(\xi)+\ell(\rho)+\delta(\xi))/2}
        K^-_{\xi\mu}(t)\zeta^\xi_\rho
        \right)
        p_\rho(X).
\end{aligned}
\]
Comparing this with \eqref{eq:spin-HL-odd-green-expansion} gives
\eqref{eq:odd-green-spin-kostka-expansion}.  Substituting
\[
        K^-_{\xi\mu}(t)
        =
        \sum_{A\in\ShTab^Q(\xi,\mu)}
        t^{\spincharge(A)}
\]
from Theorem~\ref{thm:spin-charge-formula} gives
\eqref{eq:odd-green-spin-charge-expansion}.
\end{proof}

\begin{remark}
The spin character values in Corollary~\ref{cor:odd-green-spin-charge-expansion}
also admit a tableau calculation.  Morris's spin Murnaghan--Nakayama rule
\cite[Theorem~2]{Mor65}, in Stembridge's shifted-rim-hook tableau formulation
\cite{Ste89}, expresses \(\zeta^\xi_\rho\) as a signed weight sum over shifted
rim-hook tableaux of shape \(\xi\) and content \(\rho\); see also
\cite{JL23MN} for the \(q\)-deformed Hecke--Clifford version.  Substitution in
\eqref{eq:odd-green-spin-charge-expansion} therefore gives a completely
combinatorial, generally signed, formula for \(X^\mu_\rho(t)\), indexed by pairs
consisting of a \(Q\)-marked shifted tableau carrying the spin-charge weight and
a shifted rim-hook tableau of the same strict shape carrying the
Murnaghan--Nakayama weight.
\end{remark}

The last result in this section is a closed recursion for the odd Green polynomials.
It is obtained from the inverse Pieri rule
\eqref{eq:spin-HL-inverse-pieri}.  We need one more notation.  For
\(\rho\in\OP_n\) and \(\tau\in\OP\), write
\(\tau\preccurlyeq\rho\) if
\[
        m_a(\tau)\le m_a(\rho)
        \qquad\text{for every odd }a,
\]
where \(m_a(\rho)\) is the multiplicity of the part \(a\) in \(\rho\).
Equivalently, \(\tau\) is obtained from \(\rho\) by deleting a sub-multiset of
its parts.  In that case set
\begin{equation}\label{eq:odd-subpartition-multiplicity}
        m_{\rho\tau}
        :=
        \prod_{\substack{a\ge1\\ a\ {\rm odd}}}
        \binom{m_a(\rho)}{m_a(\tau)}.
\end{equation}
Thus \(m_{\rho\tau}\) is the number of choices of occurrences of parts to
delete from \(\rho\) so that the undeleted partition is \(\tau\).  We use the
conventions
\[
        \emptyset\in\OP,
        \qquad
        m_a(\emptyset)=0,
        \qquad
        p_\emptyset=1.
\]
In particular, \(\emptyset\preccurlyeq\rho\) and
\(m_{\rho\emptyset}=1\).

Recall that \(q_r^{\perp_{\mathrm{sp}}}\) denotes the adjoint of multiplication by
\(q_r=Q_{(r)}\) with respect to the spin inner product \(\langle\cdot,\cdot\rangle_{{\rm sp}}\).

\begin{lemma}\label{lem:q-adjoint-on-odd-powers}
For \(\rho\in\OP_n\) and \(r\ge0\),
\begin{equation}\label{eq:q-adjoint-on-odd-powers}
        q_r^{\perp_{\mathrm{sp}}} p_\rho
        =
        \sum_{\substack{\tau\in\OP,\ \tau\preccurlyeq\rho\\
                        |\tau|=n-r}}
        m_{\rho\tau}p_\tau.
\end{equation}
Here the sum is understood to be zero if \(r>n\).
\end{lemma}

\begin{proof}
The generating function \(q(z)=\sum_{r\ge0}q_rz^r\) is
\[
        q(z)=
        \exp\left(
        2\sum_{\substack{a\ge1\\ a\ {\rm odd}}}
        \frac{p_a z^a}{a}
        \right).
\]
Since the adjoint of multiplication by \(p_a\) is
\[
        p_a^{\perp_{\mathrm{sp}}}=\frac a2\frac{\partial}{\partial p_a}
        \qquad(a\ {\rm odd}),
\]
the adjoint generating function is
\[
        q^{\perp_{\mathrm{sp}}}(z)
        =
        \sum_{r\ge0}q_r^{\perp_{\mathrm{sp}}} z^r
        =
        \exp\left(
        \sum_{\substack{a\ge1\\ a\ {\rm odd}}}
        z^a\frac{\partial}{\partial p_a}
        \right).
\]
Therefore, since \(|\rho|=n\),
\[
        q^{\perp_{\mathrm{sp}}}(z)p_\rho
        =
        \prod_{j=1}^{\ell(\rho)}(p_{\rho_j}+z^{\rho_j})
        =
        \sum_{\substack{\tau\in\OP\\ \tau\preccurlyeq\rho}}
        m_{\rho\tau}p_\tau z^{\,n-|\tau|}.
\]
Indeed, choosing \(p_{\rho_j}\) retains the corresponding occurrence of the
part \(\rho_j\), while choosing \(z^{\rho_j}\) deletes it.  Since every part of
\(\rho\) is odd, every retained partition \(\tau\) belongs to \(\OP\).
Extracting the coefficient of \(z^r\) proves
\eqref{eq:q-adjoint-on-odd-powers}.  For \(r=0\) only \(\tau=\rho\) occurs; for
\(r=n\) only \(\tau=\emptyset\) occurs; and for \(r>n\) the sum is empty.  In
particular, the formula also gives
\(q_1^{\perp_{\mathrm{sp}}}p_{(3)}=0\).
\end{proof}

We now combine the two coefficients which appear in the recursion.  We continue
to use the coefficient \(\mathcal C_{\lambda/\nu}(t)\) from
\eqref{eq:HL-skew-minus-one-coefficient}; it is explicitly computable by the
compact product formula \eqref{eq:compact-HL-skew-minus-one}.  For a nonempty
partition \(\mu\), \(\rho\in\OP_{|\mu|}\),
\(\nu\subseteq\mu^{[1]}\), and \(\tau\in\OP\) with
\(\tau\preccurlyeq\rho\), set
\begin{equation}\label{eq:odd-green-transition-coefficient}
        \mathcal T_{\mu,\rho}^{\nu,\tau}(t)
        :=
        \mathcal C_{\mu^{[1]}/\nu}(t)m_{\rho\tau}.
\end{equation}
Using \eqref{eq:compact-HL-skew-minus-one} and
\eqref{eq:odd-subpartition-multiplicity}, this coefficient has the compact
factorized form
\begin{equation}\label{eq:odd-green-transition-compact}
\begin{aligned}
        \mathcal T_{\mu,\rho}^{\nu,\tau}(t)
        &=
        t^{|\mu^{[1]}|-|\nu|}
        \prod_{j\ge1}
        \left(
        \sum_{k=0}^{a_j(\mu^{[1]},\nu)}
        (-t)^{-k}
        t^{\binom{(\mu^{[1]})'_j-\nu'_j-k}{2}}
        \qbinomial{m_j(\mu^{[1]})}{k}_{t}
        \qbinomial{(\mu^{[1]})'_j-\nu'_{j+1}-k}{m_j(\nu)}_{t}
        \right)                                                     \\
        &\qquad{}\times
        \prod_{\substack{a\ge1\\ a\ {\rm odd}}}
        \binom{m_a(\rho)}{m_a(\tau)}.
\end{aligned}
\end{equation}

\begin{theorem}[Closed recursion on odd classes]
\label{thm:closed-odd-green-recursion}
Let \(\mu\ne\emptyset\) be a partition and let
\(\rho\in\OP_{|\mu|}\).  Then
\begin{equation}\label{eq:closed-odd-green-recursion}
        X^\mu_\rho(t)
        =
        \sum_{\substack{
        \nu\subseteq\mu^{[1]},\ \tau\in\OP,\
        \tau\preccurlyeq\rho\\ |\tau|=|\nu|}}
        \mathcal T_{\mu,\rho}^{\nu,\tau}(t)X^\nu_\tau(t).
\end{equation}
The initial condition is
\(
        X^\emptyset_\emptyset(t)=1.
\)
\end{theorem}

\begin{proof}
By Proposition~\ref{prop:odd-green-spin-HL} and the inverse Pieri rule
\eqref{eq:spin-HL-inverse-pieri},
\[
\begin{aligned}
        X^\mu_\rho(t)
        &=
        \langle Q^-_\mu(X;t),p_\rho\rangle_{\mathrm{sp}}=
        \sum_{\nu\subseteq\mu^{[1]}}
        \mathcal C_{\mu^{[1]}/\nu}(t)\,
        \langle q_{|\mu|-|\nu|}Q^-_\nu(X;t),p_\rho\rangle_{\mathrm{sp}}.
\end{aligned}
\]
Move \(q_{|\mu|-|\nu|}\) to the second factor by adjunction:
\[
        \langle q_{|\mu|-|\nu|}Q^-_\nu,p_\rho\rangle_{\mathrm{sp}}
        =
        \langle Q^-_\nu,
        q_{|\mu|-|\nu|}^{\perp_{\rm sp}} p_\rho\rangle_{\mathrm{sp}}.
\]
Since \(|\rho|=|\mu|\), Lemma~\ref{lem:q-adjoint-on-odd-powers} gives
\[
        q_{|\mu|-|\nu|}^{\perp_{\rm sp}} p_\rho
        =
        \sum_{\substack{\tau\in\OP,\ \tau\preccurlyeq\rho\\
                        |\tau|=|\nu|}}
        m_{\rho\tau}p_\tau.
\]
Therefore
\[
\begin{aligned}
        X^\mu_\rho(t)
        &=
        \sum_{\substack{
        \nu\subseteq\mu^{[1]},\ \tau\in\OP,\
        \tau\preccurlyeq\rho\\ |\tau|=|\nu|}}
        \mathcal T_{\mu,\rho}^{\nu,\tau}(t)
        \langle Q^-_\nu(X;t),p_\tau\rangle_{\mathrm{sp}}.
\end{aligned}
\]
Every \(\tau\) in this sum belongs to \(\OP\), so
Proposition~\ref{prop:odd-green-spin-HL} applies and gives
\[
        \langle Q^-_\nu(X;t),p_\tau\rangle_{\mathrm{sp}}
        =X^\nu_\tau(t).
\]
Substitution gives \eqref{eq:closed-odd-green-recursion} and proves the result.
\end{proof}

\begin{remark}
The recursion \eqref{eq:closed-odd-green-recursion} is closed on odd conjugacy
classes: by definition, every \(\tau\preccurlyeq\rho\) occurring in the sum
belongs to \(\OP\).  Moreover,
\(|\tau|=|\nu|\le|\mu^{[1]}|<|\mu|\), so the recursion terminates at
\(X^\emptyset_\emptyset(t)=1\).  Compared with the general vertex operator
recursion for Green polynomials \cite{JL22Green}, the present recurrence
involves only odd partitions.
\end{remark}

\section*{Acknowledgments}
We thank Weiqiang Wang and Jinkui Wan for stimulative discussions. This research is partially supported by the Simons Foundation
(No.~\mbox{MP-TSM-00002518}), the National Natural Science Foundation of China (No.~12626701), the Beijing Natural Science Foundation
(No.~1264053) and the Fundamental Research Funds for the Central Universities
(No.~JZ2026HGTS0237).

\appendix

\section{Technical properties of Haiman's deletion procedure}
\label{app:deletion-procedure}

This appendix proves the two technical lemmas used in the direct double-reading
formula.  Fix \(S\in\ShTab^0(\xi,\mu)\), set
\[
R=\operatorname{std}_{\mathrm{mix}}(S),
\]
and use the value map \(\operatorname{val}_{\mu}\) from
Subsection~\ref{subsec:computation-spin-charge}.  We keep the shifted and
doubled objects separate by writing
\[
 D_R:=\operatorname{dbl}_{\mathrm H}(R),\qquad
 B_R:=B_{\mathrm H}(R),
 \qquad
 B_S:=B_{\mathrm H}(S).
\]
Here \(S\) and \(R\) are shifted tableaux.  The filling \(D_R\) occupies
the full ordinary diagram \(\mathcal D_{\mathrm H}(\xi)\) and contains both
copies of every entry of \(R\).  The partial fillings \(B_R\) and \(B_S\)
retain only the unprimed doubled entries and replace the primed doubled
entries with holes.
The deletion procedure is performed on \(B_R\), not on \(R\) or \(D_R\).
Whenever the \(k'\)-hole is active, after all holes with larger labels have
exited and before its final outer-corner removal, we write \(\mathcal F\)
for the current standardized partial filling.  Its occupied cells carry the
distinct integer labels \(1,\ldots,|\xi|\).  We write
\[
        \overline{\mathcal F}
        :=\operatorname{val}_{\mu}(\mathcal F)
\]
for the partial filling obtained by destandardizing its occupied entries and
leaving its holes unchanged; the labels carried by the holes only prescribe
their deletion order and are not entries of the partial filling.  Thus
initially
\[
        \mathcal F=B_R,\qquad
        \overline{\mathcal F}=B_S,
\]
whereas after the slides have begun, \(\mathcal F\) and
\(\overline{\mathcal F}\) denote the corresponding current fillings.

We use ordinary English coordinates on \(\mathcal D_{\mathrm H}(\xi)\), with
row numbers increasing downward and column numbers increasing to the right.
In the full doubled tableau \(D_R\), the two copies of a standardized label
\(t\) are denoted by \(t'\) and \(t\).  This notation describes the entries
of \(D_R\): the source occurrence carrying \(t\) in \(R\) may itself be
primed or unprimed.  In \(B_R\) and during the deletion procedure, the
notation ``the \(t'\)-hole'' refers to
the labelled hole created by removing that entry from \(D_R\).

\begin{lemma}[Order of copies in the full double]
\label{lem:copy-order}
Let \(h\) and \(k\) be labels carried by entries of \(R\), where an entry
\(t\) or \(t'\) is regarded as carrying the label \(t\).  If \(h<k\) and
\(\operatorname{val}_{\mu}(h)=\operatorname{val}_{\mu}(k)\), then
\begin{equation}\label{eq:copy-occurrence-order}
 \operatorname{row}_{D_R}(h')<\operatorname{row}_{D_R}(k'),
 \qquad
 \operatorname{col}_{D_R}(h)<\operatorname{col}_{D_R}(k).
\end{equation}
\end{lemma}

\begin{proof}
By the definition of \(\operatorname{dbl}_{\mathrm H}\), an entry
of \(R\) in a shifted cell \((u,v)\) is copied into the two ordinary cells
\((u,v+1)\) and \((v,u)\) of \(D_R\), with the prime toggled in the second
copy:
\[
\begin{array}{c|cc}
\text{entry of \(R\) at }(u,v)
& \text{entry of \(D_R\) at }(u,v+1)
& \text{entry of \(D_R\) at }(v,u)\\ \hline
t'&t'&t\\
t&t&t'
\end{array}
\]
Thus, if the source occurrence carrying \(t\) in \(R\) is primed, the doubled
entry \(t'\) lies in row \(u\) and the doubled entry \(t\) lies in column
\(u\) of \(D_R\); if that source occurrence is unprimed, the doubled entry
\(t'\) lies in row \(v\) and the doubled entry \(t\) lies in column \(v+1\)
of \(D_R\).

First suppose that the entries of \(R\) carrying the labels \(h\) and \(k\)
have the same prime status.  If both are primed, let \(u_h\) and \(u_k\) be
their rows in the shifted tableau \(R\).  Standardization from top to bottom
gives \(u_h<u_k\); the preceding coordinate description gives both
inequalities in \eqref{eq:copy-occurrence-order}.  If both are unprimed,
let \(v_h\) and \(v_k\) be their columns in \(R\).  Standardization from
left to right gives \(v_h<v_k\); the two required inequalities are then
\(v_h<v_k\) and \(v_h+1<v_k+1\), respectively.  Thus
\eqref{eq:copy-occurrence-order} holds in both cases.

In the mixed case, put
\(i=\operatorname{val}_{\mu}(h)=\operatorname{val}_{\mu}(k)\).
The label \(h\) is assigned to a primed entry \(i'\) of \(S\) in the
shifted cell \((u,s)\), whereas \(k\) is assigned to an unprimed entry
\(i\) of \(S\) in the shifted cell \((r,v)\).  If \(u\ge v\), then
\(r\le v\le u\le s\), so the unprimed \(i\) lies weakly northwest of the
primed \(i'\) in \(S\), contrary to \(i'<i\) and the weak increase along
rows and columns of \(S\).  Hence \(u<v\).  Reading the positions of the
four copies in \(D_R\) gives
\(\operatorname{row}_{D_R}(h')=u<v=
\operatorname{row}_{D_R}(k')\) and
\(\operatorname{col}_{D_R}(h)=u<v+1=
\operatorname{col}_{D_R}(k)\).  This proves
\eqref{eq:copy-occurrence-order}.

\end{proof}

\begin{observation}[The fixed northwest region]
\label{obs:fixed-deletion-region}
For \(j\ge0\), let \(\Xi_j\) be the set of cells of \(D_R\) occupied by
\[
        1',1,\ldots,j',j.
\]
Then \(\Xi_j\) is a Young subdiagram.  While the \(k'\)-hole is
active,
\[
        \mathcal F|_{\Xi_{k-1}}
        =
        B_R|_{\Xi_{k-1}}.
\]
Moreover, the active hole lies outside \(\Xi_{k-1}\), and every other
cell of the current Young diagram outside
\(\Xi_{k-1}\) is occupied by an entry \(h\) with \(h\ge k\).
\end{observation}

\begin{proof}
The entries \(1',1,\ldots,j',j\) are the first \(2j\) entries of the
ordinary standard tableau \(D_R\), so their cells form a Young subdiagram
\(\Xi_j\).

For the remaining assertions, we use descending induction on the active
label \(k\), proving all three assertions throughout the motion of the
\(k'\)-hole.  For the base case \(k=n\), no hole has yet moved.  The
\(n'\)-hole starts outside \(\Xi_{n-1}\), while, for \(h<n\), both the
\(h'\)-hole and the occupied entry \(h\) lie inside \(\Xi_{n-1}\).  Thus
the complement of \(\Xi_{n-1}\) consists of the active \(n'\)-hole and the
occupied entry \(n\).  Since \(\Xi_{n-1}\) is a Young subdiagram, every
exchange swaps these two cells entirely outside \(\Xi_{n-1}\); hence all
three assertions remain true until the \(n'\)-hole exits.

Now fix \(k<n\) and assume that the assertions hold for every active label
\(\ell>k\).  By the induction hypothesis, the path of each earlier
\(\ell'\)-hole stayed outside \(\Xi_{\ell-1}\), and hence outside
\(\Xi_{k-1}\subseteq\Xi_{\ell-1}\).  Moreover, the original cell of \(k'\)
lies in \(\Xi_{\ell-1}\), so none of these earlier paths touched the
unprocessed \(k'\)-hole.  Thus the earlier paths did not alter
\(\Xi_{k-1}\), and the \(k'\)-hole remains in its original cell outside
\(\Xi_{k-1}\).  When it becomes active, the holes with larger labels have
exited, whereas the \(h'\)-holes and the occupied entries \(h\), for
\(h<k\), lie inside \(\Xi_{k-1}\).  Consequently,
\[
        \mathcal F|_{\Xi_{k-1}}=B_R|_{\Xi_{k-1}},
\]
and every other current cell outside \(\Xi_{k-1}\) is occupied by an entry
with label at least \(k\).  During the motion of the \(k'\)-hole, it stays
outside \(\Xi_{k-1}\) because it moves only south or east.  Each exchange
therefore swaps the active hole with an occupied entry of label at least
\(k\), entirely outside \(\Xi_{k-1}\), and hence preserves all three
assertions.  The outer-corner cell removed at the end also lies outside
\(\Xi_{k-1}\).  This completes the descending induction.
\end{proof}

\begin{proof}[Proof of Lemma~\ref{lem:deletion-order-invariants}]
We prove \eqref{eq:occupied-northwest-order} and
\eqref{eq:equal-occupied-position-order} simultaneously by induction on the
number of elementary operations already completed in the deletion
procedure.  Here an elementary operation is a horizontal exchange, a
vertical exchange, or the removal of the active hole when it reaches an
outer corner.

For the base case, no operation has yet been performed, so
\(\mathcal F=B_R\).  By Lemma~\ref{lem:doubled-filling-semistandard}, the
full doubled tableau \(D_R\) is an ordinary standard tableau for
\[
        1'<1<2'<2<\cdots.
\]
Passing from \(D_R\) to \(B_R\) replaces the primed entries \(t'\) with
holes but does not change the cells of the occupied entries \(t\).  Hence
\eqref{eq:occupied-northwest-order} holds in the initial partial filling
\(B_R\), and the column inequality in
\eqref{eq:equal-occupied-position-order} follows from
Lemma~\ref{lem:copy-order}.
For the row inequality, suppose that \(p<s\) and
\(\operatorname{val}_{\mu}(p)=\operatorname{val}_{\mu}(s)=x\).  We compare
the two source occurrences in \(S\) that receive the labels \(p\) and \(s\)
under shifted standardization.  We use the
elementary fact that, for a strict shifted diagram,
\begin{equation}\label{eq:shifted-diagram-northwest-closure}
        u<r,\quad (r,v)\in\xi^*
        \quad\Longrightarrow\quad
        (u,v)\in\xi^*.
\end{equation}
Indeed, strictness gives \(\xi_u\ge\xi_r+r-u\).

Suppose first that both occurrences are primed, in cells
\((u_p,v_p)\) and \((u_s,v_s)\).  Standardization from top to bottom gives
\(u_p<u_s\).  If \(v_p<v_s\), then
\eqref{eq:shifted-diagram-northwest-closure} and weak increase in \(S\) give
\[
        x'=S(u_p,v_p)
        \le S(u_p,v_s)
        \le S(u_s,v_s)=x'.
\]
This repeats \(x'\) in row \(u_p\), which is impossible.  Hence
\(v_p\ge v_s\).  By the definition of
\(\operatorname{dbl}_{\mathrm H}\), a primed source occurrence in
\((u,v)\) contributes its primed copy to \((u,v+1)\) and its unprimed
occupied copy to \((v,u)\).  Hence the occupied copies of \(p\) and \(s\)
lie in \((v_p,u_p)\) and \((v_s,u_s)\), respectively, so
\(r_{B_R}(p)\ge r_{B_R}(s)\).

If both occurrences are unprimed, write their cells as
\((u_p,v_p)\) and \((u_s,v_s)\).  Standardization from left to right gives
\(v_p<v_s\).  If \(u_p<u_s\), the same argument gives
\[
        x=S(u_p,v_p)
        \le S(u_p,v_s)
        \le S(u_s,v_s)=x,
\]
contrary to the column restriction on unprimed entries.  Thus
\(u_p\ge u_s\).  Here the occupied copies lie in
\((u_p,v_p+1)\) and \((u_s,v_s+1)\), and again
\(r_{B_R}(p)\ge r_{B_R}(s)\).

In the remaining case, \(p\) comes from a primed \(x'\) in a cell
\((u,w)\), and \(s\) comes from an unprimed \(x\) in a cell \((r,v)\).
If \(w<r\), then \(u\le w<r\).  Since \((r,v)\in\xi^*\),
relation~\eqref{eq:shifted-diagram-northwest-closure} gives
\((u,v)\in\xi^*\), and
\[
        x'=S(u,w)\le S(u,v)\le S(r,v)=x.
\]
Since \(x'\) and \(x\) are consecutive in the marked alphabet, the middle
entry repeats either \(x'\) in row \(u\) or \(x\) in column \(v\), a
contradiction.  Therefore \(w\ge r\).  The two occupied copies lie in
\((w,u)\) and \((r,v+1)\), so
\(r_{B_R}(p)\ge r_{B_R}(s)\).  This proves the row
inequality in \eqref{eq:equal-occupied-position-order} and completes the base
case.

For the induction step, let \(\mathcal F^-\) and \(\mathcal F^+\) be the
partial fillings immediately before and immediately after the next
elementary operation, and assume that both relations hold in
\(\mathcal F^-\).  Removing an outer-corner hole changes neither an occupied
label nor its position, so both relations hold in \(\mathcal F^+\) in that
case.  It remains to consider an exchange.  Let the \(k'\)-hole be active at
\((r,c)\) in \(\mathcal F^-\).  Observation~\ref{obs:fixed-deletion-region}
shows that each existing cell immediately east or south of this hole lies
outside \(\Xi_{k-1}\) and is occupied by an unprimed entry of
\(\mathcal F^-\).  One such label moves in the exchange; every other
occupied label has the same position in \(\mathcal F^-\) and
\(\mathcal F^+\).

Suppose first that the exchange is horizontal, moving the label \(p\), so
that
\[
 \bigl(r_{\mathcal F^-}(p),c_{\mathcal F^-}(p)\bigr)=(r,c+1),
 \qquad
 \bigl(r_{\mathcal F^+}(p),c_{\mathcal F^+}(p)\bigr)=(r,c).
\]
Any northwest relation involving \(p\) that holds in both states is covered
by the induction hypothesis.  Moving \(p\) to the left cannot create a
relation in which another occupied label is northwest of \(p\).  Thus a new
relation must have \(p\) northwest of some label \(q\) in \(\mathcal F^+\),
but not in \(\mathcal F^-\).  Since only the column of \(p\) changes, this
forces
\[
 c_{\mathcal F^-}(q)=c_{\mathcal F^+}(q)=c,
 \qquad
 r_{\mathcal F^-}(q)=r_{\mathcal F^+}(q)>r.
\]
The current shape is a Young diagram and contains the cell carrying \(q\),
so its cell \(D=(r+1,c)\) also exists.  Write \(d\) for the label occupying
\(D\) in \(\mathcal F^-\).  The relative positions in the case \(d\ne q\)
are shown schematically below:
\[
\mathcal F^-:\quad
\begin{ytableau}
  \ast & p \\
  d \\
  \none[\vdots] \\
  q
\end{ytableau}
\quad\xrightarrow{\ \text{horizontal exchange}\ }\quad
\mathcal F^+:\quad
\begin{ytableau}
  p & \ast \\
  d \\
  \none[\vdots] \\
  q
\end{ytableau}.
\]
If \(d=q\), then \(D\) itself carries \(q\), so the separate \(q\)-cell in
the schematic is absent; since jeu de taquin moves \(p\) rather than \(d\),
we have \(p<d=q\).  If \(d\ne q\), the same choice gives \(p<d\), while
\(d\) is northwest of \(q\) in \(\mathcal F^-\), so the induction
hypothesis gives \(d<q\).  Thus
\(p<q\) in either case, proving
\eqref{eq:occupied-northwest-order} in \(\mathcal F^+\).

To verify \eqref{eq:equal-occupied-position-order} in \(\mathcal F^+\) for
pairs involving \(p\), fix \(s\ne p\) with
\(\operatorname{val}_{\mu}(s)=\operatorname{val}_{\mu}(p)\).  If \(s<p\),
apply the induction hypothesis in \(\mathcal F^-\) to the ordered pair
\((s,p)\).  It gives
\[
 r_{\mathcal F^-}(s)\ge r,
 \qquad
 c_{\mathcal F^-}(s)<c+1.
\]
If \(c_{\mathcal F^-}(s)=c\), then the hole at \((r,c)\) forces
\(r_{\mathcal F^-}(s)>r\), and the same south entry gives
\[
        p<d\le s<p,
\]
a contradiction.  Hence
\(c_{\mathcal F^+}(s)=c_{\mathcal F^-}(s)<c=c_{\mathcal F^+}(p)\), while
\(r_{\mathcal F^+}(s)=r_{\mathcal F^-}(s)\ge r=r_{\mathcal F^+}(p)\).
If \(p<s\), applying the induction hypothesis in \(\mathcal F^-\) to
\((p,s)\) gives
\[
 c_{\mathcal F^-}(s)>c+1,
 \qquad
 r_{\mathcal F^-}(s)\le r,
\]
which is stronger than the required inequalities in \(\mathcal F^+\).
Thus \eqref{eq:equal-occupied-position-order} holds in \(\mathcal F^+\)
after a horizontal exchange.

Suppose next that the exchange is vertical, moving the label \(p\), so that
\[
 \bigl(r_{\mathcal F^-}(p),c_{\mathcal F^-}(p)\bigr)=(r+1,c),
 \qquad
 \bigl(r_{\mathcal F^+}(p),c_{\mathcal F^+}(p)\bigr)=(r,c).
\]
Any northwest relation involving \(p\) that holds in both states is covered
by the induction hypothesis.  Moving \(p\) upward cannot create a relation
in which another occupied label is northwest of \(p\).  Thus a new relation
must have \(p\) northwest of some label \(q\) in \(\mathcal F^+\), but not
in \(\mathcal F^-\).  Since only the row of \(p\) changes, this forces
\[
 r_{\mathcal F^-}(q)=r_{\mathcal F^+}(q)=r,
 \qquad
 c_{\mathcal F^-}(q)=c_{\mathcal F^+}(q)>c.
\]
The current shape is a Young diagram and contains the cell carrying \(q\),
so its cell \(E=(r,c+1)\) also exists.  Write \(e\) for the label occupying
\(E\) in \(\mathcal F^-\).  The relative positions in the case \(e\ne q\)
are shown schematically below:
\[
\mathcal F^-:\quad
\begin{ytableau}
  \ast & e & \none[\cdots] & q \\
  p
\end{ytableau}
\quad\xrightarrow{\ \text{vertical exchange}\ }\quad
\mathcal F^+:\quad
\begin{ytableau}
  p & e & \none[\cdots] & q \\
  \ast
\end{ytableau}.
\]
If \(e=q\), then \(E\) itself carries \(q\), so the separate \(q\)-cell in
the schematic is absent; since jeu de taquin moves \(p\) rather than \(e\),
we have \(p<e=q\).  If \(e\ne q\), the same choice gives \(p<e\), while
\(e\) is northwest of \(q\) in \(\mathcal F^-\), so the induction
hypothesis gives \(e<q\).  Thus
\(p<q\) in either case, proving
\eqref{eq:occupied-northwest-order} in \(\mathcal F^+\).

To verify \eqref{eq:equal-occupied-position-order} in \(\mathcal F^+\),
fix \(s\ne p\) with
\(\operatorname{val}_{\mu}(s)=\operatorname{val}_{\mu}(p)\).  If \(s<p\),
the induction hypothesis in \(\mathcal F^-\), applied to \((s,p)\), gives
\[
 c_{\mathcal F^-}(s)<c,
 \qquad
 r_{\mathcal F^-}(s)\ge r+1,
\]
which is stronger than the required inequalities in \(\mathcal F^+\).  If
\(p<s\), the induction hypothesis in \(\mathcal F^-\), applied to
\((p,s)\), gives
\[
 c_{\mathcal F^-}(s)>c,
 \qquad
 r_{\mathcal F^-}(s)\le r+1.
\]
If \(r_{\mathcal F^-}(s)=r+1\), then the east cell \(E\) contains a label
\(e\) satisfying
\[
        p<e<s.
\]
Indeed, the vertical exchange chooses \(p\) rather than \(e\), and \(e\)
is northwest of \(s\) in \(\mathcal F^-\).  Since each block \(I_i^\mu\)
is an interval of labels,
\(\operatorname{val}_{\mu}(e)=\operatorname{val}_{\mu}(p)
=\operatorname{val}_{\mu}(s)\).  Applying the induction hypothesis in
\(\mathcal F^-\) to \(e<s\) gives
\[
 r_{\mathcal F^-}(e)\ge r_{\mathcal F^-}(s),
 \qquad\text{that is,}\qquad r\ge r+1,
\]
a contradiction.  Hence
\(r_{\mathcal F^+}(s)=r_{\mathcal F^-}(s)\le r=r_{\mathcal F^+}(p)\),
while
\(c_{\mathcal F^+}(s)=c_{\mathcal F^-}(s)>c=c_{\mathcal F^+}(p)\).
Thus \eqref{eq:equal-occupied-position-order} holds in \(\mathcal F^+\)
after a vertical exchange.

We have now treated every possible elementary operation.  Induction proves
\eqref{eq:occupied-northwest-order} and
\eqref{eq:equal-occupied-position-order} in every standardized partial filling
\(\mathcal F\) occurring during the procedure.  In
\(\overline{\mathcal F}=\operatorname{val}_{\mu}(\mathcal F)\), the first
invariant gives weak increase along occupied rows and columns, while the
second excludes equal values in a column.  Thus the occupied entries of
\(\overline{\mathcal F}\) are weakly increasing along rows and strictly
increasing down columns; omitting its holes gives a weakly increasing word
in every row.
\end{proof}

The next lemma rules out a four-cell configuration involving an active hole
and a smaller-labelled fixed hole.

\begin{lemma}
\label{lem:forbidden-fixed-hole-configuration}
At no stage of the deletion procedure can the current partial filling contain
the following four cells at the corners of a rectangle:
\[
\begin{ytableau}
  a & \none[\cdots] & \ast_k \\
  \ast_h & \none[\cdots] & m
\end{ytableau}.
\]
Here the two rows are \(r,r+1\), the displayed columns are \(j<c\), and
\(a,m\) are occupied labels.  The hole \(\ast_k\) is the active
\(k'\)-hole, and \(\ast_h\) is the fixed \(h'\)-hole.  The labels satisfy
\[
        a<h<k,
        \qquad
        \operatorname{val}_{\mu}(a)
        =\operatorname{val}_{\mu}(h)
        =\operatorname{val}_{\mu}(m)-1,
\]
\end{lemma}

\begin{proof}
Assume, for a contradiction, that such a configuration occurs.
Put \(y=\operatorname{val}_{\mu}(a)=
\operatorname{val}_{\mu}(h)\) and
\(x=\operatorname{val}_{\mu}(m)=y+1\).  Observation~\ref{obs:fixed-deletion-region}
gives \(k\le m\).  Since the value map is weakly increasing and
\(h<k\le m\), we have
\(y=\operatorname{val}_{\mu}(h)\le
\operatorname{val}_{\mu}(k)\le
\operatorname{val}_{\mu}(m)=x=y+1\).  Hence
\(\operatorname{val}_{\mu}(k)\in\{y,x\}\).
Suppose that \(\operatorname{val}_{\mu}(k)=y\).  Then
\(\operatorname{val}_{\mu}(h)=\operatorname{val}_{\mu}(k)\), so
Lemma~\ref{lem:copy-order}, applied to \(h<k\), gives
\(\operatorname{row}_{D_R}(h')<\operatorname{row}_{D_R}(k')\).
The fixed hole \(\ast_h\) still occupies its starting cell
\((r+1,j)\), namely the cell occupied by \(h'\) in \(D_R\); hence
\(\operatorname{row}_{D_R}(h')=r+1\).  The active hole \(\ast_k\) started
in the cell occupied by \(k'\) in \(D_R\) and has moved only south or east
to its present cell \((r,c)\); hence
\(\operatorname{row}_{D_R}(k')\le r\).  Therefore
\[
        r+1=\operatorname{row}_{D_R}(h')
        <\operatorname{row}_{D_R}(k')
        \le r.
\]
This is impossible.  Since \(\operatorname{val}_{\mu}(k)\in\{y,x\}\), we
conclude that
\begin{equation}\label{eq:fixed-hole-km-same-value}
        \operatorname{val}_{\mu}(k)
        =\operatorname{val}_{\mu}(m)=x.
\end{equation}

We first show that the active \(k'\)-hole has not moved before the present
stage.  Otherwise, let \(e\) be the entry moved in the most recent exchange
of this hole.  That exchange places \(e\) immediately north or west of the
hole's present cell \((r,c)\), so \(e\) is weakly northwest of the current
cell \((r+1,c)\) of \(m\).  Hence
\eqref{eq:occupied-northwest-order} gives \(e<m\), while
Observation~\ref{obs:fixed-deletion-region} gives \(e\ge k\).  Hence
\(k\le e<m\).  Since the value map is weakly increasing,
\eqref{eq:fixed-hole-km-same-value} gives
\(x=\operatorname{val}_{\mu}(k)\le
\operatorname{val}_{\mu}(e)\le
\operatorname{val}_{\mu}(m)=x\), and therefore
\(\operatorname{val}_{\mu}(e)=x\).
The entry \(e\) lies in a row weakly above row \(r\).  On the
other hand, \eqref{eq:equal-occupied-position-order}, applied to \(e<m\),
requires its row to be weakly below the current row \(r+1\) of \(m\), a
contradiction.  Thus the active hole has not moved, and \((r,c)\) is the
initial cell formerly occupied by the doubled entry \(k'\).

Because \(a,h<k\), Observation~\ref{obs:fixed-deletion-region} shows that
the occupied \(a\)-cell and the hole \(\ast_h\) lie in the fixed region
\(\Xi_{k-1}\).  Thus their current cells \((r,j)\) and \((r+1,j)\) are also
their cells in the initial filling \(B_R\).  We now trace these two cells
back through \(\operatorname{dbl}_{\mathrm H}\) to
\(R=\operatorname{std}_{\mathrm{mix}}(S)\).  We claim that the entry of
\(R\) carrying \(a\) is primed and lies in \((j,r)\), whereas the entry
carrying \(h\) is unprimed and lies in \((j,r+1)\), and that \(j<r\).
Since
\(\operatorname{val}_{\mu}(a)=\operatorname{val}_{\mu}(h)=y\),
destandardizing these two entries gives
\begin{equation}\label{eq:fixed-hole-source-pair}
        S(j,r)=y',
        \qquad
        S(j,r+1)=y,
        \qquad j<r.
\end{equation}
To prove the claim, we first rule out \(j\ge r+1\).  If \(j\ge r+2\), the
two doubled entries come from an unprimed entry in \((r,j-1)\) and a primed
entry in
\((r+1,j-1)\), respectively.  Both source entries have value \(y\); the
entry carrying \(h\) is primed, whereas the entry carrying \(a\) is
unprimed.  Since shifted standardization assigns labels to all primed
\(y'\)-occurrences before any unprimed \(y\)-occurrence, it gives \(h<a\),
contrary to \(a<h\).  If \(j=r+1\), the two doubled entries come from
two unprimed diagonal entries in \((r,r)\) and \((r+1,r+1)\).
Weak increase forces the intervening cell \((r,r+1)\) to contain another
unprimed \(y\), contrary to the column restriction.  Hence \(j\le r\).

In this range, the copy-coordinate rule for
\(\operatorname{dbl}_{\mathrm H}\) shows that the occupied \(a\) in
\((r,j)\) comes from a primed entry of \(R\) in \((j,r)\), while the
primed copy \(h'\) in \((r+1,j)\) comes from an unprimed entry of \(R\) in
\((j,r+1)\).  If \(j=r\), the former would be a primed entry on the main
diagonal of \(R\), which is impossible.  Thus \(j<r\), and destandardizing
the two source entries proves \eqref{eq:fixed-hole-source-pair}.

As proved above, the active hole \(\ast_k\) has not yet moved, so
its current cell \((r,c)\) is its initial cell, namely the cell occupied by
\(k'\) in \(D_R\).  Let \((u,v)\) be the source cell carrying \(k\).  If its
source occurrence were unprimed, then the initial cell of the doubled entry
\(k'\) would be
\((v,u)=(r,c)\), while the doubled entry \(k\) would start in row
\(u\le v=r\) and could subsequently move only north or west.
If \(k<m\), this contradicts \eqref{eq:equal-occupied-position-order}, since
\(m\) is currently in row \(r+1\); if \(k=m\), it directly contradicts
the current position of the same occupied entry.  Therefore the source
occurrence carrying \(k\) is primed, and
\begin{equation}\label{eq:fixed-hole-k-source}
        u=r,
        \qquad
        c=v+1.
\end{equation}
Here \(m>k\).  Indeed, if \(m=k\), then the doubled entry \(k\) would have
to move from its initial cell \((v,u)\) to the current cell
\((u+1,v+1)\).  The source occurrence carrying \(k\) is primed and lies in
the cell \((u,v)\) of \(R\).  Since \(R\) has no primed entries on its main
diagonal, \(u<v\), and hence the column has increased from \(u\) to
\(v+1\).  This is impossible because occupied entries move only north or
west.

Let \((s,t)\) be the source cell carrying \(m\).  Its unprimed doubled entry
is currently in \((u+1,v+1)\), and occupied entries move only north or west
during the deletion procedure.  If the source occurrence carrying \(m\)
were primed, this doubled entry would initially be in \((t,s)\), so \(s\ge v+1\)
and \(t\ge s\).  Since \(u<v\), we have
\(u<v<v+1\le s\le t\), and in particular \(u<s\) and \(v<t\).
As \((s,t)\in\xi^*\),
relation~\eqref{eq:shifted-diagram-northwest-closure} now shows that
\((u,t)\in\xi^*\).  Weak increase along row \(u\) and column \(t\) would
then give
\[
        x'=S(u,v)\le S(u,t)\le S(s,t)=x',
\]
repeating \(x'\) in row \(u\).  Thus the source occurrence carrying \(m\)
is unprimed.  Its unprimed doubled entry is initially in \((s,t+1)\), whence
\[
        s\ge u+1,
        \qquad
        t\ge v.
\]
In particular, \(u<s\).  Since \((s,t)\in\xi^*\),
relation~\eqref{eq:shifted-diagram-northwest-closure} gives
\((u,t)\in\xi^*\).  If \(t>v\), weak increase along row \(u\) and column
\(t\) gives
\[
        x'=S(u,v)\le S(u,t)\le S(s,t)=x.
\]
The middle entry is either \(x'\), contradicting the row restriction on
primed entries, or \(x\), contradicting the column restriction on unprimed
entries.  Hence \(t=v\).

Equations \eqref{eq:fixed-hole-source-pair} and
\eqref{eq:fixed-hole-k-source} give \(S(j,u+1)=y\) with \(j<u\).
The source entry carrying \(k\) is primed and lies in \((u,v)\), so \(u<v\).
Hence \(u+1\le v\), and the cell \((u,u+1)\) belongs to \(\xi^*\).
Weak increase down column \(u+1\) and along row \(u\) now gives
\[
        y\le S(u,u+1)\le S(u,v)=x'.
\]
The middle entry cannot be \(y\), by the column restriction on unprimed
entries, and hence it is \(x'\).  The row restriction on primed entries
then forces \(v=u+1\).  Since \(t=v\), \(s\ge u+1\), and \(s\le t\), we obtain
\[
        s=t=u+1.
\]
Thus the source occurrence carrying \(m\) is the unprimed entry in the
diagonal cell \((u+1,u+1)\), and its two doubled entries initially occupy
\[
        m':(u+1,u+1),
        \qquad
        m:(u+1,u+2).
\]
Before the \(m'\)-hole becomes active, only holes \(\ell'\) with \(\ell>m\)
have been processed.  For every such \(\ell\), the initial cell of the
occupied entry \(m\) lies in the fixed region \(\Xi_{\ell-1}\), so
Observation~\ref{obs:fixed-deletion-region} shows that \(m\) remains in
\((u+1,u+2)\) throughout these earlier stages.  Hence, when the \(m'\)-hole
is activated in \((u+1,u+1)\), its east neighbor is still \(m\).  Every
other candidate has label at least \(m\) by the same observation, and equality
is impossible because this entry is unique.  Thus \(m\) moves first into the
hole.  Thereafter it can move only north or west, so it can never return to
\((u+1,u+2)\).  On the other hand,
\eqref{eq:fixed-hole-k-source} and \(v=u+1\) identify its present
cell as
\[
        (r+1,c)=(u+1,v+1)=(u+1,u+2),
\]
a contradiction.
\end{proof}

\begin{proof}[Proof of Lemma~\ref{lem:deletion-ladder}]
At the stage in the statement, \(\mathcal F\) is the current standardized
partial filling and
\(\overline{\mathcal F}=\operatorname{val}_{\mu}(\mathcal F)\) is its
destandardization.  The vertical exchange is performed in \(\mathcal F\):
it moves \(m\) from \((r+1,c)\) to \((r,c)\), where
\(\operatorname{val}_{\mu}(m)=x\).  The neighboring values in the two
conclusions are read in \(\overline{\mathcal F}\).

For part \textup{(i)}, fix \(j<c\), and put \(C=(r,j)\) and
\(D=(r+1,j)\).  The hypothesis says that \(C\) contains \(x-1\) in
\(\overline{\mathcal F}\); equivalently, \(C\) contains some \(a\) in
\(\mathcal F\), where \(\operatorname{val}_{\mu}(a)=x-1\).  The cell \(D\)
exists because the current shape is a Young diagram and its \((r+1)\)-st
row contains the pre-exchange cell \((r+1,c)\) of \(m\).

We first show that \(D\) is not a labelled hole.  Suppose, for
contradiction, that \(D\) is the labelled \(h'\)-hole of \(\mathcal F\)
for some label \(h\).
The holes with larger labels have already exited, so \(h<k\) and
\(D\in\Xi_{k-1}\).  The cell \(C\) immediately above it also belongs to
\(\Xi_{k-1}\), and both cells are fixed in their initial positions.
Therefore the full doubled tableau \(D_R\) has \(a\) in \(C\) and
\(h'\) in \(D\).  By Lemma~\ref{lem:doubled-filling-semistandard}, \(D_R\)
is standard, so strict increase down column \(j\) gives \(a<h'\), which
forces \(a<h\).
The pre-exchange cell \((r+1,c)\) lies outside \(\Xi_{k-1}\) and contains
\(m\), so \(k\le m\).  Thus
\begin{equation}\label{eq:hole-label-chain}
        a<h<k\le m.
\end{equation}
Since the blocks \(I_i^\mu\) are intervals of labels,
\[
        \operatorname{val}_{\mu}(h)\in\{x-1,x\}.
\]
If \(\operatorname{val}_{\mu}(h)=x-1\), then
Lemma~\ref{lem:forbidden-fixed-hole-configuration}, applied to the cells
\(C\) and \(D\), gives a contradiction.

If \(\operatorname{val}_{\mu}(h)=x\), then
\eqref{eq:hole-label-chain} implies
\(\operatorname{val}_{\mu}(h)=\operatorname{val}_{\mu}(k)
=\operatorname{val}_{\mu}(m)=x\), and
Lemma~\ref{lem:copy-order} gives
\[
        \operatorname{row}_{D_R}(h')<
        \operatorname{row}_{D_R}(k')
\]
in the full doubled tableau \(D_R\).  In the partial-filling procedure, the
\(h'\)-hole remains in its initial cell, whereas the active \(k'\)-hole
starts in the former cell of \(k'\) in \(D_R\) and moves only south or
east.  Since the active hole is currently in row \(r\), this gives
\(\operatorname{row}_{D_R}(k')\le r\).  On the other hand, our assumption
that the fixed \(h'\)-hole occupies \(D=(r+1,j)\) gives
\(\operatorname{row}_{D_R}(h')=r+1\).  Consequently,
\[
        r+1
        =\operatorname{row}_{D_R}(h')
        <\operatorname{row}_{D_R}(k')
        \le r,
\]
a contradiction.  Thus \(D\) is occupied; let \(d\) be its label in
\(\mathcal F\).  The row and column inequalities for
\(\overline{\mathcal F}\), established in
Lemma~\ref{lem:deletion-order-invariants}, now give
\[
        x-1=\operatorname{val}_{\mu}(a)
        <\operatorname{val}_{\mu}(d)
        \le\operatorname{val}_{\mu}(m)=x.
\]
The first inequality is column strictness in \(\overline{\mathcal F}\), and
the second is row monotonicity there because \(D\) lies to the left of the
pre-exchange cell of \(m\).  Hence \(\operatorname{val}_{\mu}(d)=x\), so
\(D\) contains \(x\) in \(\overline{\mathcal F}\), proving \textup{(i)}.

For part \textup{(ii)}, put \(D=(r+1,j)\) and \(E=(r,j)\), where \(j>c\).
The hypothesis says that \(D\) contains \(x+1\) in
\(\overline{\mathcal F}\).  Since the current shape is a Young diagram,
\(E\) exists.  By Observation~\ref{obs:fixed-deletion-region}, the active
hole \((r,c)\) lies outside \(\Xi_{k-1}\).  The cell \(E=(r,j)\) also
lies outside \(\Xi_{k-1}\): otherwise, since \(j>c\) and
\(\Xi_{k-1}\) is a Young subdiagram, the cell \((r,c)\) to its left
would belong to \(\Xi_{k-1}\) as well.  The same observation states
that the active \(k'\)-hole at \((r,c)\) is the only hole of the current
Young diagram outside \(\Xi_{k-1}\).  Since \(E\ne(r,c)\), the cell \(E\)
is therefore occupied by some label \(e\) in \(\mathcal F\).  Since \(E\)
exists and \(j>c\), the east-neighbor cell \(E_0=(r,c+1)\) of the active
hole also exists.  The same Young-subdiagram argument shows that
\(E_0\notin\Xi_{k-1}\), so \(E_0\) is occupied; let \(e_0\) be its label.
The cell \(E_0\) lies weakly to the left of \(E\), and \(E_0=E\) when
\(j=c+1\).  Because jeu de taquin in \(\mathcal F\) moves the entry carrying
\(m\) rather than the entry carrying \(e_0\), we have \(m<e_0\).  Row
monotonicity in \(\overline{\mathcal F}\), from \(E_0\) to \(E\), gives
\[
        \operatorname{val}_{\mu}(e)
        \ge\operatorname{val}_{\mu}(e_0)
        \ge\operatorname{val}_{\mu}(m)=x.
\]
Since \(E\) lies immediately above \(D\), column strictness in
\(\overline{\mathcal F}\) gives
\(\operatorname{val}_{\mu}(e)<x+1\).  Therefore \(E\) contains \(x\) in
\(\overline{\mathcal F}\), proving \textup{(ii)}.
\end{proof}


\end{document}